\documentclass[11pt,reqno]{amsart}
\usepackage[T1]{fontenc}
\usepackage{lmodern}
\usepackage{amssymb,mathtools}
\usepackage[a4paper,textwidth=157mm,textheight=228mm,centering]{geometry}
\usepackage[unicode,hidelinks]{hyperref}
\allowdisplaybreaks[1]
\newtheorem{theorem}{Theorem}[section]
\newtheorem{lemma}[theorem]{Lemma}
\newtheorem{proposition}[theorem]{Proposition}
\newtheorem{corollary}[theorem]{Corollary}
\theoremstyle{definition}
\newtheorem{definition}[theorem]{Definition}

\theoremstyle{remark}
\newtheorem{remark}[theorem]{Remark}

\numberwithin{equation}{section}

\usepackage{enumitem}

\newcommand{\diam}{\operatorname{diam}}
\newcommand{\UR}{\mathrm{UR}}
\newcommand{\VD}{\mathrm{VD}}
\newcommand{\DUE}{\mathrm{DUE}}
\newcommand{\NLE}{\mathrm{NLE}}
\newcommand{\SW}{\mathrm S}
\newcommand{\HK}{\mathrm{HK}_W}

\newcommand{\proofstep}[1]{\par\smallskip\noindent\textit{#1}\enspace\ignorespaces}
\setlist[enumerate,1]{label=(\roman*)}
\title{Chain characterizations and heat kernel estimates with position-dependent scaling}
\author{Diwen Chang}
\address{School of Mathematics and Statistics, Beijing Technology and Business University, Beijing 102488, China}
\email{dwchang@btbu.edu.cn}
\date{}
\begin{document}
\begin{abstract}
Let a connected locally compact separable metric measure space carry a strongly local regular Dirichlet form and a position-dependent scaling function. At the diameter cutoff, we prove that volume doubling, diagonal upper bounds, near-diagonal lower bounds and survival in balls are equivalent to two-sided chain heat kernel bounds together with uniform refinement of order two. In the reverse direction, refinement of any order strictly greater than one suffices. A survival estimate in balls gives a tail bound for the threshold chain distance. A second-moment estimate and a semigroup commutator give quadratic refinement in the original metric. We also prove two geometric converses. Under the properness and cost hypotheses, comparison of equal-time counts for pairs of comparable cost yields a proper geodesic metric, a radial scale and an explicit formula for the count. If the count admits a uniform profile in the ratio of the endpoint cost to the time, the radial scale is comparable to a power. Its exponent is both the largest uniform refinement exponent and the least exponent in the polynomial bound on chains. For a cost given by the scaling function it is also the least exponent in the corresponding change of metric. The examples distinguish the analytic characterization, radial reconstruction and power-law rigidity.
\end{abstract}
\maketitle
\tableofcontents

\section{Introduction}\label{sec:intro}

The estimates of Li and Yau on complete Riemannian manifolds with nonnegative Ricci curvature make the dependence on both geodesic distance and ball volume explicit \cite{LiYau}. A different relation between distance and diffusion time occurs in the work of Barlow and Perkins on the Sierpi\'nski gasket and of Barlow and Bass on the Sierpi\'nski carpet. In those examples the time needed to traverse a ball grows with a power of its radius greater than two, and the off-diagonal decay is sub-Gaussian \cite{BP,BB2}. The estimates of Hambly and Kumagai on post-critically finite fractals further show how the geometry of short links enters the decay when a single power of the original metric does not describe it \cite{HaKu99}.

Two parts of the heat kernel estimate require different information. The volume of the region reached on the time scale under consideration determines the normalizing factor. For the decay between distant points, the geometry of chains enters the estimate \cite[Section~6]{GT}. Grigor'yan and Hu use survival estimates for part semigroups to control semigroup tails and obtain off-diagonal upper bounds \cite[Section~3]{GH08}. Grigor'yan and Telcs describe matched bounds using the lengths of chains with restricted link sizes \cite[Section~6]{GT}. Murugan proves a square-root bound for these lengths under volume doubling, a Poincar\'e inequality and an upper capacity bound at a common radial scale. This establishes the chain estimate needed in the approach of Grigor'yan and Telcs under those analytic hypotheses \cite[Theorem~1.6 and Corollary~2.9]{Murugan}.

Position-dependent time scales occur in random walks on graphs with inhomogeneous resistance and volume growth \cite[Theorem~1.2]{Telcs2008}. Grigor'yan, E.~Hu and J.~Hu develop a framework in which the time scale of a ball depends on its center. Their scale comparison relates the scales at centers within a prescribed distance, leaving room for substantially different local time scales elsewhere in the space. Their near-diagonal and Dirichlet lower estimates are tied to survival in balls \cite[Section~2 and Lemma~7.14]{GHHlower}. The same scale framework is used for diagonal upper bounds and heat kernel tails \cite{GHHdue,GHHtail}. Chen and Yu use spectral and exit-time conditions to characterize a polynomial upper bound at a scale that can vary with the center \cite[Theorem~2.10]{ChenYu2026}. For strongly local forms, a further issue is to determine a common exponential rate for the upper and lower bounds. Chang and Liu use effective resistance to study sub-Gaussian heat kernel estimates and combine it with a chain argument to obtain sharp two-sided sub-Gaussian bounds for a class of fractal examples \cite[Section~2.4 and Section~4]{ChangLiu}.

Barlow and Murugan construct a metric in which a regular position-dependent scale becomes comparable to a fixed power of distance \cite[Proposition~5.7]{BM}. Murugan uses this change of metric to obtain sharp bounds at such scales from volume doubling, a Poincar\'e inequality and a cutoff Sobolev inequality \cite[Remark~2.12]{Murugan}. In a recent preprint, Baudoin gives global characterizations on proper unbounded geodesic spaces in terms of either the spectral scale of balls or a prescribed regular scale. In the prescribed-scale case the analytic conditions are volume doubling, a Poincar\'e inequality and an upper capacity bound. The proof uses parabolic Harnack inequalities in an adapted metric. The compact version gives short-time estimates \cite[Theorems~9.10--9.11, Proposition~9.34 and Corollary~9.38]{Baudoin}. His count \(N_t(x,y)\) uses the maximum of the two endpoint costs and a non-strict link threshold \cite[(9.4) and (9.30)]{Baudoin}. For the same scale, Proposition~\ref{prop:baudoin-chain} compares it with \(N_H(t;x,y)\) of Definition~\ref{def:chains}, and the two counts give the same order of decay under the hypotheses of that comparison.

Theorem~\ref{thm:heat-characterization} characterizes matched bounds in the original metric. The analytic side consists of volume doubling, a diagonal upper bound, a near-diagonal lower bound and survival in balls. The chain side consists of matching heat kernel bounds and uniform refinement. At the diameter cutoff, the time windows include all positive times on unbounded spaces.

Theorems~\ref{thm:geodesic-reconstruction} and~\ref{thm:power-law} concern the geometric information carried by the counts themselves. Kajino and Murugan relate the usual metric chain condition to the existence of a bi-Lipschitz equivalent geodesic metric when balls have compact closure \cite[Proposition~A.1]{KM20}. Gu, Lau, Qiu and Ruan construct metrics from self-similar weights and use their chain conditions in heat kernel estimates \cite{GLQR}. Liu obtains a sharp rate under a prescribed factorization of restricted chain lengths \cite[Theorem~1.3]{LiuWeakChain}. Baudoin computes the count for a given radial scale on a geodesic space \cite[Lemma~9.29]{Baudoin}. Here the input is the equal-time comparison of counts for pairs with comparable costs. Theorem~\ref{thm:geodesic-reconstruction} makes this an equivalent condition for a geodesic radial representation of the cost. Theorem~\ref{thm:power-law} identifies when the scale is a power. This happens exactly when the single ratio of cost to time determines the count up to uniform factors.

The contributions of this paper are as follows.
\begin{enumerate}[label=\textup{(\arabic*)},leftmargin=*]
\item Under volume doubling, we derive quadratic refinement directly from the near-diagonal lower bound and survival in balls. The survival bound gives a tail for the chain distance at a fixed link threshold. Its second moment controls a semigroup commutator. This yields the refinement estimate needed for matching upper and lower bounds without a geodesic assumption on the original metric.
\item We recover the geodesic metric and its radial scale from equal-time counts. A subsequential limit of normalized chain distances gives the metric. Comparing threshold distances across cost levels gives the scale on the range of realized distances. The resulting formula gives the count at every positive time, even when the comparison was imposed only at short times.
\item We show that the single-ratio description forces a power law and identifies its exponent as a common attained endpoint for refinement and the polynomial chain bound. For costs induced by a scaling function, this is also the least exponent in a metric-power representation.
\end{enumerate}

Section~\ref{sec:prelim} states the hypotheses and theorems. Section~\ref{sec:chain} gives the chain comparisons. Sections~\ref{sec:heat-proof} and~\ref{sec:reconstruction} prove the analytic and geometric results, respectively. Section~\ref{sec:examples} illustrates their scope.

\paragraph{Notation.}
The constants \(c,C\) may change from line to line. The notation \(f\asymp g\) means that each of two nonnegative quantities bounds the other up to a positive constant uniform in the indicated variables.

\section{Statement of the main results}\label{sec:prelim}

\subsection{Metric spaces and chains}

Let \((M,d)\) be a connected, locally compact, separable metric space with at least two points. Write \(D=\operatorname{diam}M\in(0,\infty]\). Let \(H\) be a finite nonnegative symmetric function on \(M\times M\) such that \(H(x,x)=0\) for every \(x\in M\). A chain of \(n\) links from \(x\) to \(y\) is a sequence \(z_0,\ldots,z_n\) with \(z_0=x\) and \(z_n=y\). A chain whose link costs are all less than \(u\) is a \(u\)-chain. Repeated vertices are allowed. A chain of zero links consists of one vertex, so its endpoints coincide. The condition on the links of a zero-link chain is vacuous.

\begin{definition}[Chain quantities]\label{def:chains}
For \(x,y\in M\), \(n\ge1\) and \(u,t>0\), define
\begin{align}
 A_n^H(x,y)&=\inf_{x=z_0,\ldots,z_n=y}\max_{1\le i\le n}H(z_{i-1},z_i),\label{eq:An-def}\\
 D_u^H(x,y)&=
 \begin{cases}
 0,&x=y,\\
 \min\{n\ge1:\text{an \(n\)-link \(u\)-chain joins \(x\) to \(y\)}\},
 &x\ne y,
 \end{cases}\label{eq:Du-def}\\
 N_H(t;x,y)&=\min\{n\ge1:nA_n^H(x,y)<t\}.\label{eq:NH-def}
\end{align}
The minimum of an empty set is \(+\infty\).
\end{definition}

The two cases of \eqref{eq:Du-def} give exactly the minimum over all \(n\ge0\) with the zero-link convention above. In particular the vanishing on the diagonal follows even in that single-minimum formulation. In \eqref{eq:An-def} we only use \(n\ge1\), so no maximum over an empty family is needed. Repeating \(x\) gives \(A_n^H(x,x)=0\), whence \(N_H(t;x,x)=1\) for \(t>0\). The strict tests in Definition~\ref{def:chains} differ from the non-strict tests in \cite[Section~9.7]{Baudoin}; see Proposition~\ref{prop:baudoin-chain}.

\begin{definition}[Uniform refinement]\label{def:UR}
Let \(q>1\). Condition \((\mathrm{UR}_q)\) is satisfied if there is \(C_q\ge1\) such that
\begin{equation}\label{eq:URq}
 A_{kn}^H(x,y)\le C_q k^{-q}A_n^H(x,y)
 \qquad(x,y\in M,\ k,n\in\mathbb N,\ k,n\ge1).
\end{equation}
If \((\mathrm{UR}_q)\) holds for some \(q>1\), then \((\mathrm{UR}_{q'})\) holds for every \(q'\in(1,q]\), with the same constant, since \(k^{-q}\le k^{-q'}\) for \(k\ge1\).
\end{definition}
Proposition~\ref{prop:URequiv} gives equivalent formulations in terms of a single link and the threshold distances. For the related control of the lengths of chains, see \cite[Theorem~1.6]{Murugan}.

\subsection{Volume doubling}

Let \(\mu\) be a Radon measure on \(M\) with full support. For \(x\in M\) and \(r>0\), write \(B(x,r)=\{y\in M:d(x,y)<r\}\) and \(V(x,r)=\mu(B(x,r))\). If \(B=B(x,r)\) and \(\lambda>0\), write \(\lambda B=B(x,\lambda r)\).

\begin{definition}[Volume doubling]\label{def:VD}
Condition \((\mathrm{VD})\) is satisfied if there is \(C_V\ge1\) such that
\begin{equation}\label{eq:vd-def}
 V(x,2r)\le C_V V(x,r) \qquad(x\in M,\ 0<r<\infty).
\end{equation}
\end{definition}

We take \((\mathrm{VD})\) at all radii as in \cite[Definition~2.1]{GHHlower}. Positivity follows from full support. Each point has a ball of finite volume by local compactness and the Radon property. Successive doublings then give \(V(x,r)<\infty\) at every finite radius. Throughout the heat kernel part we fix \(\bar R=D\). Condition \((\mathrm{VD})\) still uses all positive finite radii.

\subsection{Scaling function}

\begin{definition}[Scaling function]\label{ass:heat}
Let \(W:M\times[0,\infty]\to[0,\infty]\) be Borel in the first variable and, for each \(x\in M\), continuous and strictly increasing in the second variable with \(W(x,0)=0\) and \(W(x,\infty)=\infty\). We require constants \(C_W\ge1\) and \(0<\beta_1\le\beta_2<\infty\) such that
\begin{equation}\label{eq:W}
 C_W^{-1}\left(\frac{R}{r}\right)^{\beta_1}
 \le \frac{W(x,R)}{W(y,r)}
 \le C_W\left(\frac{R}{r}\right)^{\beta_2}
 \qquad(0<r\le R<\infty,\ d(x,y)\le R).
\end{equation}
\end{definition}

We use the scaling inequality of \cite[(2.8)]{GHHlower}. Radial continuity is stated explicitly so that \(W^{-1}(x,\cdot)\) is an ordinary inverse. The Borel assumption is used for integration with the chain quantities (see Section~\ref{sec:chain}). For \(t>0\) we use the abbreviations
\[
 r_t(x)=W^{-1}(x,t),\qquad V_t(x)=V(x,W^{-1}(x,t)).
\]
Applying \eqref{eq:W} at the same center to \(W^{-1}(x,s)\) and \(W^{-1}(x,t)\) gives
\begin{equation}\label{eq:inverse-scaling}
 C_W^{-1/\beta_2}\left(\frac{t}{s}\right)^{1/\beta_2}
 \le\frac{W^{-1}(x,t)}{W^{-1}(x,s)}
 \le C_W^{1/\beta_1}\left(\frac{t}{s}\right)^{1/\beta_1}
 \qquad(0<s\le t<\infty).
\end{equation}
For \(B=B(x,r)\) write \(W(B)=W(x,r)\) as in \cite[Section~2]{GHHlower}. The notation refers to the specified center and radius. Put \(\tau(x)=W(x,\bar R)\), allowing \(\tau(x)=\infty\) if \(D=\infty\).

\subsection{The form and its heat kernel}

Let \((\mathcal E,\mathcal F)\) be a strongly local regular symmetric Dirichlet form on \(L^2(M,\mu)\). In the Beurling--Deny decomposition both the jump and killing parts of this form vanish \cite[Section~3.2]{FOT}. Write \(L\) for the nonnegative self-adjoint operator of the form and \(P_t=e^{-tL}\), \(R_\lambda=(\lambda+L)^{-1}\) for its semigroup and resolvent, where \(t,\lambda>0\).

If \(U\subset M\) is open, \(C_c(U)\) denotes the space of continuous functions with compact support in \(U\). Define \(\mathcal F(U)\) as the closure of \(\mathcal F\cap C_c(U)\) in the norm \(\mathcal E_1(f,f)^{1/2}\), where \(\mathcal E_1(f,f)=\mathcal E(f,f)+\|f\|_2^2\), as in \cite[(2.17)]{GHHlower}. Equivalently, \(\mathcal F(U)\) consists of \(f\in\mathcal F\) whose quasi-continuous representative vanishes quasi-everywhere on \(M\setminus U\) \cite[Theorem~4.4.3]{FOT}. Denote the semigroup and resolvent of the part form by \(P_t^U\) and \(R_\lambda^U\), respectively, extended by zero off \(U\).

A heat kernel of \((\mathcal E,\mathcal F)\) is a nonnegative kernel \(p_t(x,y)\), jointly measurable in the two space variables at each \(t>0\), such that
\begin{equation}\label{eq:heat-representation}
 P_tf(x)=\int_M p_t(x,y)f(y)\,d\mu(y)
 \qquad(f\in L^2(M,\mu),\ \mu\text{-a.e. }x\in M).
\end{equation}
This is the convention of \cite[Section~2]{GHHdue}. We use \emph{pointwise heat kernel} in the sense of \cite[Definition~6.1]{GHHdue}. Its symmetry, sub-Markov inequality and semigroup identity hold for all space points and all positive times. There is one regular \(\mathcal E\)-nest \(\{F_j\}_{j\ge1}\), independent of time, such that \(p_t(x,\cdot)|_{F_j}\) is continuous for every \(t>0,x\in M,j\ge1\); the kernel is zero if either argument lies off the union of the nest. Here regularity means \(\operatorname{Cap}_1(M\setminus F_j)\to0\) for the increasing closed sets \(F_j\) and \(\mu(F_j\cap U)>0\) for every open neighborhood \(U\) of a point of \(F_j\), in the convention of \cite[Section~2]{GHHdue}. The integral in \eqref{eq:heat-representation} gives a version continuous on each \(F_j\). Symmetry and the semigroup identity give
\begin{equation}\label{eq:canonical-diagonal}
 p_t(x,x)=\int_M p_{t/2}(x,z)^2\,d\mu(z)\qquad(t>0,\ x\in M).
\end{equation}

\subsection{Survival and diagonal estimates}\label{def:analytic}

\begin{definition}[Survival estimate]\label{def:S}
Condition \((\mathrm S)\) is satisfied if there are \(\varepsilon_S,\delta_S\in(0,1)\) such that, for every ball \(B=B(x,r)\) with \(0<r<\bar R\),
\begin{equation}\label{eq:S-def}
 P_s^B\mathbf1_B\ge\varepsilon_S\quad\mu\text{-a.e. in }\tfrac14 B
 \qquad(0<s\le\delta_S W(B)).
\end{equation}
\end{definition}

This is the survival condition of \cite[Definition~7.13]{GHHlower}. When \(B\) has finite measure, \(P_s^B\mathbf1_B\in\mathcal F\cap L^\infty\) at each \(s>0\). The inequality on the open inner ball also holds for its quasi-continuous version, quasi-everywhere. Indeed, apply the quasi-continuous representative to \((\varepsilon_S\chi-\chi P_s^B\mathbf1_B)^+=0\), where \(\chi\in\mathcal F\cap C_c(\tfrac14 B)\), \(0\le\chi\le1\), equals one on a compact subset of the inner ball, and take a countable compact exhaustion \cite[Chapters~1--2]{FOT}.

\begin{definition}[On-diagonal upper estimate]\label{def:DUE}
Condition \((\mathrm{DUE})\) is satisfied if a pointwise heat kernel exists and, for every \(C_0\ge1\), there is \(C>0\) such that
\begin{equation}\label{eq:DUE-def}
 p_t(x,x)\le \frac{C}{V(x,W^{-1}(x,t))}
 \qquad(x\in M,\ 0<t<C_0W(x,\bar R)).
\end{equation}
\end{definition}

This is the on-diagonal condition of \cite[Definition~2.11]{GHHdue}.

\begin{definition}[Near-diagonal lower estimate]\label{def:NLE}
Condition \((\mathrm{NLE})\) is satisfied if a heat kernel exists and, for every \(C_0\ge1\), there are \(\delta,c>0\) such that for \((\mu\times\mu)\)-almost all \((x,y)\in M\times M\),
\begin{equation}\label{eq:NLE-def}
 p_t(x,y)\ge\frac{c}{V(x,W^{-1}(x,t))}
 \qquad(0<t<C_0W(x,\bar R),\ d(x,y)\le\delta W^{-1}(x,t)).
\end{equation}
\end{definition}

The quantifier on \(t\) in \eqref{eq:NLE-def} is inside the assertion for almost all pairs, as in \cite[Definition~2.8]{GHHlower}.

\subsection{The cost associated with the scaling function}\label{sec:cost}

For \(x,y\in M\), set
\begin{equation}\label{eq:HW-def}
 H_W(x,y)=W(x,d(x,y))+W(y,d(x,y)).
\end{equation}
Applying \eqref{eq:W} at the common radius \(d(x,y)>0\) shows that
\begin{equation}\label{eq:HW-point}
 W(x,d(x,y))\le H_W(x,y)\le(1+C_W)W(x,d(x,y)).
\end{equation}
In particular \(H_W(x,y)\to0\) if and only if \(d(x,y)\to0\) for fixed \(x\). The \(H_W\)-sublevel set at height \(u>0\) lies in \(\{y:d(x,y)\le W^{-1}(x,u)\}\). It has compact closure if \(d\) is proper. The polynomial chain bound for \(H_W\) is \eqref{eq:agg}.

\begin{definition}[Two-sided chain heat kernel estimates]\label{def:hk}
Let \(C_0\ge1\). Condition \((\mathrm{HK}_{W,C_0})\) is satisfied if there is a heat kernel \(p_t(x,y)\) and constants \(h_1,h_2,h_3,h_4>0\) such that for \((\mu\times\mu)\)-almost all \((x,y)\in M\times M\),
\begin{equation}\label{eq:hk}
 \frac{h_1 e^{-h_2N_{H_W}(t;x,y)}}{V(x,W^{-1}(x,t))}
 \le p_t(x,y)\le
 \frac{h_3 e^{-h_4N_{H_W}(t;x,y)}}{V(x,W^{-1}(x,t))}
\end{equation}
for all \(0<t<C_0(W(x,\bar R)\wedge W(y,\bar R))\). Write \((\mathrm{HK}_W)\) if this holds for every \(C_0\ge1\), allowing the constants to depend on \(C_0\).
\end{definition}

The time interval follows the two-center convention in \cite[Definition~2.12]{GHHlower}. Proposition~\ref{prop:baudoin-chain} compares the count in \eqref{eq:hk} with that in \cite[(9.30)]{Baudoin}.

\subsection{Characterization of the heat kernel estimates}

\begin{theorem}\label{thm:heat-characterization}
Under the above hypotheses on \((M,d,\mu)\), \((\mathcal E,\mathcal F)\) and \(W\), let \(\bar R=\operatorname{diam}M\) and use the cost \(H_W\) of \eqref{eq:HW-def}. The following conditions are equivalent:
\begin{enumerate}
\item \((\mathrm{VD})+(\mathrm{DUE})+(\mathrm{NLE})+(\mathrm S)\);
\item \((\mathrm{HK}_W)+(\mathrm{UR}_2)\);
\item \((\mathrm{HK}_W)+(\mathrm{UR}_q)\) for some \(q\in(1,2)\).
\end{enumerate}
In (i), it suffices to require \eqref{eq:DUE-def} and \eqref{eq:NLE-def} with \(C_0=1\). In (ii) and (iii) one may replace \((\mathrm{HK}_W)\) by \((\mathrm{HK}_{W,C_0})\) for any one \(C_0\ge1\). In (iii), the existence of some \(q\in(1,2)\) may be replaced by the existence of some \(q>1\). These equivalent conditions imply \(\beta_2\ge2\) and \((\mathrm{UR}_q)\) for every \(q\in(1,2]\).
\end{theorem}

\begin{proposition}[Mean lifetime in a ball]\label{prop:mean-lifetime}
Suppose the equivalent conditions of Theorem~\ref{thm:heat-characterization} hold. Then, for \(x\in M\) and \(0<r<D/8\),
\begin{equation}\label{eq:W-mean-life}
 W(x,r)\asymp\int_0^\infty P_s^{B(x,r)}\mathbf1_{B(x,r)}(z)\,ds
 \qquad\text{for \(\mu\)-a.e. }z\in B(x,r/4),
\end{equation}
with constants independent of \(x,r,z\). If \(D=\infty\) there is no finite upper restriction on \(r\).
\end{proposition}

The integral is the Green operator of the part form applied to \(\mathbf1_{B(x,r)}\). For the associated diffusion, it gives the mean lifetime before leaving the ball or reaching the cemetery state \cite[Section~6.1]{GHHlower}. The proof is at the end of Section~\ref{sec:heat-proof}.

\subsection{Reconstruction of a geodesic metric and a radial scale}\label{sec:proper}

In the next two theorems \(d\) is proper, meaning that its closed balls of finite radius are compact. We use the standard convention that a geodesic metric admits an isometric segment, parametrized by distance, joining any two points \cite[Chapter~2]{BBI}. These theorems concern an arbitrary \(H\) as in Definition~\ref{def:chains}. No Dirichlet form assumptions are needed.

\begin{definition}[Hypotheses on the cost]\label{def:geometric-cost}
We require the following conditions:
\begin{enumerate}
\item For every \(x\in M\) and sequence \((y_j)\) in \(M\), \(H(x,y_j)\to0\) if and only if \(d(x,y_j)\to0\).
\item For every \(x\in M\) and \(U>0\), the set \(\{y:H(x,y)\le U\}\) has compact closure in \(d\).
\item There exist \(C_A\ge1\) and \(b>1\) such that for every chain \(z_0,\ldots,z_n\) of \(n\ge1\) links,
\begin{equation}\label{eq:agg-general}
 H(z_0,z_n)\le C_A n^b\max_{1\le i\le n}H(z_{i-1},z_i).
\end{equation}
\item Condition \((\mathrm{UR}_q)\) holds for some \(q>1\).
\end{enumerate}
\end{definition}

Condition (i) gives \(H(x,y)>0\) for \(x\ne y\). Taking the infimum in \eqref{eq:agg-general} gives \(C_A^{-1}H(x,y)n^{-b}\le A_n^H(x,y)\). Together with \eqref{eq:URq} at \(n=1\), this implies \(q\le b\). When \(H=H_W\), the first two conditions follow from \eqref{eq:HW-point} and properness, and the third from \eqref{eq:agg} whenever (iv) holds.

\begin{definition}[Comparison of counts at a common time]\label{def:count-comparison}
Let \(L\ge1\), \(T\in(0,\infty]\) and \(K_L\ge1\). Write \(B_L(T,K_L)\) if
\begin{equation}\label{eq:factor-two-def}
 L^{-1}\le\frac{H(x,y)}{H(x',y')}\le L
 \quad\Longrightarrow\quad
 K_L^{-1}\le\frac{N_H(t;x,y)}{N_H(t;x',y')}\le K_L
\end{equation}
for all \(0<t<T\) and distinct-endpoint pairs \(x\ne y\), \(x'\ne y'\).
\end{definition}

\begin{theorem}\label{thm:geodesic-reconstruction}
Let \((M,d)\) be proper and let \(H\) satisfy Definition~\ref{def:geometric-cost}. The following assertions are equivalent:
\begin{enumerate}
\item There is \(T\in(0,\infty]\) such that for every \(L\ge1\) the condition \(B_L(T,K_L)\) holds with some \(K_L\ge1\).
\item There exist a proper geodesic metric \(d_*\) with the same topology as \(d\) and an increasing homeomorphism \(\Psi:[0,\infty)\to[0,\infty)\) for which \(H(x,y)\asymp\Psi(d_*(x,y))\) uniformly on \(M\times M\). In addition, some \(C_\Psi\ge1\) satisfies
\begin{equation}\label{eq:bc-scale}
 C_\Psi^{-1}\lambda^q\le \frac{\Psi(\lambda s)}{\Psi(s)}
 \le C_\Psi \lambda^b \qquad(s>0,\ \lambda\ge1).
\end{equation}
\end{enumerate}
Under either assertion, for each \(L\ge1\) there is \(\widetilde K_L\ge1\) such that \(B_L(\infty,\widetilde K_L)\) holds. The metric \(d_*\) is unique up to bi-Lipschitz equivalence among the geodesic metrics in (ii). Define \(F(0)=0\) and
\begin{equation}\label{eq:F-def}
 F(s)=\int_0^s\frac{\Psi(v)}{v^2}\,dv\qquad(s>0).
\end{equation}
Then \(F\) is an increasing homeomorphism of \([0,\infty)\) with scaling exponents \(q-1,b-1\), and
\begin{equation}\label{eq:bc-rate}
 N_H(t;x,y)\asymp 1+\frac{R}{F^{-1}(t/R)},
 \quad R=\Psi^{-1}(H(x,y)),\qquad(x\ne y,\ t>0).
\end{equation}
\end{theorem}

\subsection{Power-law characterization}

\begin{theorem}\label{thm:power-law}
Let \((M,d)\) be proper and let \(H\) satisfy Definition~\ref{def:geometric-cost}. The following assertions are equivalent:
\begin{enumerate}
\item There are \(T\in(0,\infty]\), \(K\ge1\) and \(\varphi:(0,\infty)\to(-1,\infty)\) such that
\begin{equation}\label{eq:profile-def}
 K^{-1}\bigl(1+\varphi(H(x,y)/t)\bigr)\le N_H(t;x,y)
 \le K\bigl(1+\varphi(H(x,y)/t)\bigr)
 \qquad(x\ne y,\ 0<t<T).
\end{equation}
\item There exist \(\gamma>1\) and a proper geodesic metric \(d_*\) inducing the original topology such that \(H(x,y)\asymp d_*(x,y)^\gamma\) on \(M\times M\).
\item There is \(\gamma>1\) such that \(A_n^H(x,y)\asymp H(x,y)n^{-\gamma}\) uniformly for \(x\ne y\) and integers \(n\ge1\).
\end{enumerate}
The exponent \(\gamma\) is unique and belongs to \([q,b]\). Under these conditions \(\Psi(s)\asymp s^\gamma\) on the realized positive distances of any representation in Theorem~\ref{thm:geodesic-reconstruction}\textup{(ii)}. For \(x\ne y\) and \(t>0\),
\begin{equation}\label{eq:power-count}
 N_H(t;x,y)\asymp 1+\left(\frac{H(x,y)}{t}\right)^{1/(\gamma-1)}.
\end{equation}
Every \(\varphi\) in (i) satisfies \(1+\varphi(s)\asymp 1+s^{1/(\gamma-1)}\) for all \(s>0\). Moreover,
\begin{equation}\label{eq:gamma-indices}
 \gamma=\sup\{a>1:(\mathrm{UR}_a)\text{ holds}\}
       =\inf\{a>0:\eqref{eq:agg-general}\text{ holds with exponent }a\}.
\end{equation}
Both bounds in \eqref{eq:gamma-indices} are attained.
\end{theorem}

Theorems~\ref{thm:geodesic-reconstruction} and~\ref{thm:power-law} are proved in Section~\ref{sec:reconstruction}. For \(H=H_W\) the change of metric is discussed in Proposition~\ref{prop:power-clock-metric}. On the time range of \eqref{eq:hk}, \eqref{eq:power-count} gives the corresponding Gaussian or sub-Gaussian estimates, as specified in Section~\ref{sec:rigidity}.

\section{Basic properties of chains}\label{sec:chain}

\subsection{Setting and notation}

Let \(H\) be a finite nonnegative symmetric cost with \(H(x,x)=0\) on an arbitrary set. We use the chain quantities of Definition~\ref{def:chains} and abbreviate \(A_n^H\) and \(D_u^H\) to \(A_n\) and \(D_u\) when the cost is fixed. In particular, the empty chain from \(x\) to itself gives \(D_u(x,x)=0\). We also use the record quantity
\begin{equation}\label{eq:Bn}
 B_n^H(x,y)=\min_{1\le j\le n}jA_j^H(x,y),\qquad n\ge1.
\end{equation}
Write \(B_n=B_n^H\) for a fixed cost. We set \(A_0(x,x)=0\) and \(A_0(x,y)=+\infty\) when \(x\ne y\). A single edge padded by terminal repetitions shows that \(A_n(x,y)\) is finite for every \(n\ge1\).

Uniform estimates for refinement and aggregation apply also to the endpoints of each edge of an intermediate chain. In passing from a bottleneck infimum to actual chains, we retain the approximation error until the final inequality.

\subsection{Basic relations without \texorpdfstring{\(\mathrm{UR}_q\)}{UR(q)}}

\begin{lemma}[Threshold identities]\label{prop:noUR}\label{lem:chain}
For all pairs \(x,y\), integers \(n\ge1\) and \(u,t>0\),
\begin{align}
 A_{n+1}(x,y)&\le A_n(x,y),\qquad A_1(x,y)=H(x,y),\label{eq:chain-monotone}\\
 A_n(x,y)<u &\quad\Longleftrightarrow\quad D_u(x,y)\le n,\label{eq:v2-threshold}\\
 N_H(t;x,y)\le n &\quad\Longleftrightarrow\quad B_n(x,y)<t.\label{eq:v2-record}
\end{align}
Consequently,
\begin{align}
 D_u(x,y)&=\min\{n\ge0:A_n(x,y)<u\},\label{eq:Du-inverse}\\
 N_H(t;x,y)&=\min\{n\ge1:B_n(x,y)<t\}
           =\min\{n\ge1:D_{t/n}(x,y)\le n\}.\label{eq:NH-inverse}
\end{align}
If \(x\ne y\) and \(n=N_H(t;x,y)<\infty\), then \(D_{t/n}(x,y)=n\). If \(D_u(x,y)=n\in\{1,2,\ldots\}\), then \(N_H(nu;x,y)\le n\). On the diagonal one has \(A_n(x,x)=0\), \(D_u(x,x)=0\), and \(N_H(t;x,x)=1\).
\end{lemma}

\begin{proof}
Repeating the terminal vertex of an \(n\)-edge chain leaves its bottleneck unchanged. Taking infima gives the first inequality of \eqref{eq:chain-monotone}, and the one-edge chain gives the equality. If \(A_n<u\), the positive gap \(u-A_n\) permits a choice of an actual chain whose maximum edge cost is strictly less than \(u\). Thus \(D_u\le n\). Conversely, when \(D_u\le n\), take a chain that realizes this integer minimum and add zero-cost repetitions until it has exactly \(n\) edges. Its bottleneck remains strictly below \(u\), proving \eqref{eq:v2-threshold}. The same reasoning with the zero-step convention gives \eqref{eq:Du-inverse}.

The inequality \(N_H(t;x,y)\le n\) means that at least one of the integers \(1\le j\le n\) satisfies \(jA_j<t\). Since the minimum in \(B_n\) is over finitely many integers, this is equivalent to \(B_n<t\). This proves \eqref{eq:v2-record} and the first equality of \eqref{eq:NH-inverse}. For its second equality use \eqref{eq:v2-threshold} at \(u=t/n\) for each candidate integer \(n\).

Suppose \(x\ne y\) and \(n=N_H(t;x,y)\) is finite. We have \(D_{t/n}\le n\) by \eqref{eq:v2-threshold}. If \(D_{t/n}=j<n\), then \(j\ge1\) and \(jA_j<jt/n<t\), contradicting the defining minimality of \(n\). Finally, \(D_u=n\ge1\) gives \(A_n<u\), hence \(nA_n<nu\). The diagonal values follow from the chain consisting of repetitions of one vertex.
\end{proof}

For each \(u>0\), the function \(D_u\) is an extended metric. Symmetry follows by reversing chains. If \(D_u(x,z)\) and \(D_u(z,y)\) are finite, concatenate realizing chains to obtain
\[
 D_u(x,y)\le D_u(x,z)+D_u(z,y).
\]
If one term on the right is infinite the same inequality is automatic. The zero-step convention gives \(D_u(x,y)=0\) exactly when \(x=y\), including for costs that can vanish off the diagonal. Finiteness of \(D_u\) for the cost induced by the scaling function is proved below. The identities above require neither this finiteness nor the attainment of \(A_n\).

\subsection{Equivalent formulations of \texorpdfstring{\(\mathrm{UR}_q\)}{UR(q)}}

\begin{proposition}[Uniform refinement and one-edge bounds]\label{prop:URequiv}
Fix \(q>1\). The following conditions are equivalent, with constants uniform over \(x,y\).
\begin{enumerate}
\item The cost \(H\) satisfies \(\mathrm{UR}_q\) in the sense of Definition~\ref{def:UR}, with constant \(C_q\).
\item There is \(C_1\ge1\) such that
\begin{equation}\label{eq:v2-single}
 A_m(x,y)\le C_1 H(x,y)m^{-q}\qquad(m\ge1).
\end{equation}
\item There is \(C_2\ge1\) such that
\begin{equation}\label{eq:v2-D}
 D_u(x,y)\le C_2\bigl(1+(H(x,y)/u)^{1/q}\bigr)\qquad(u>0).
\end{equation}
\end{enumerate}
One may use \(C_1=C_q\) in the passage from (1) to (2), \(C_2=C_1^{1/q}\) in the passage from (2) to (3), and \(C_1=(2C_2)^q\) from (3) to (2). Condition (2) implies (1) with \(C_q=C_1\).
\end{proposition}

\begin{proof}
In (1) set the original chain length to \(n=1\) and the subdivision factor to \(k=m\). Then \(A_1=H\), so (2) follows.

Assume (2). For \(u>0\) put \(a=(C_1H/u)^{1/q}\) and \(m=1+\lfloor a\rfloor\). We have \(m>a\). For \(H>0\) this gives \(C_1Hm^{-q}<u\). For \(H=0\) we have \(m=1\) and \(A_m=0<u\). Thus \eqref{eq:v2-threshold} gives \(D_u\le m\) in both cases. The bound
\[
 m\le 1+C_1^{1/q}(H/u)^{1/q}
   \le C_1^{1/q}\bigl(1+(H/u)^{1/q}\bigr)
\]
proves (3).

Assume (3). If \(H=0\), then \(A_m=0\) by \eqref{eq:chain-monotone}. If \(H>0\) and \(m\ge2C_2\), take the positive threshold \(u=H(2C_2/m)^q\). Then
\[
 D_u\le C_2(1+m/(2C_2))=C_2+m/2\le m.
\]
By \eqref{eq:v2-threshold}, \(A_m<u=(2C_2)^q Hm^{-q}\). If \(1\le m<2C_2\), the elementary inequality \(A_m\le H\) already gives \(A_m\le (2C_2)^qHm^{-q}\). This proves (2).

It remains to derive (1) from (2). Fix \(k,n\ge1\), a pair \(x,y\), and \(\epsilon>0\). Choose an \(n\)-edge chain \(z_0,\ldots,z_n\) from \(x\) to \(y\) with maximum edge cost at most \(A_n(x,y)+\epsilon\). For each \(1\le i\le n\), apply (2) to the pair \(z_{i-1},z_i\) and choose a \(k\)-edge chain between these points whose bottleneck is at most
\[
 A_k(z_{i-1},z_i)+\epsilon
   \le C_1k^{-q}H(z_{i-1},z_i)+\epsilon
   \le C_1k^{-q}\bigl(A_n(x,y)+\epsilon\bigr)+\epsilon.
\]
The concatenation has exactly \(kn\) edges. Its bottleneck bounds \(A_{kn}\) from above. Letting \(\epsilon\downarrow0\) proves the assertion.
\end{proof}

In particular \(\mathrm{UR}_{q_2}\) implies \(\mathrm{UR}_{q_1}\) for \(1<q_1\le q_2\), since \(k^{-q_2}\le k^{-q_1}\) for \(k\ge1\).

\subsection{The exponents of the scaling function and the ordinary chain condition}

We take \(H=H_W\), with the scaling function of Section~\ref{sec:prelim}. The cost is positive away from the diagonal by \eqref{eq:HW-point}, and \(W(x,r_t(x))=t\) for every \(t>0\). We use the inverse-radius comparison \eqref{eq:inverse-scaling} below.

\begin{definition}[Ordinary chain condition]\label{def:ordinary-chain}
We use the ordinary chain condition in its finite-step form, as in \cite[Definition~6.9]{GT}. The metric \(d\) satisfies this condition if some \(C_{\mathrm{ch}}\ge1\) has the following property. For every \(x,y\) and integer \(n\ge1\) there exists an \(n\)-edge chain from \(x\) to \(y\) such that
\[
 \max_{1\le i\le n}d(z_{i-1},z_i)
                   \le C_{\mathrm{ch}}\,d(x,y)/n .
\]
\end{definition}

For a geodesic metric take equally spaced division points of a geodesic. The constant is then \(C_{\mathrm{ch}}=1\).

\begin{lemma}[Costs associated with the scaling function]\label{lem:clock}\label{prop:clock-exponents}
In the metric setting of Section~\ref{sec:prelim}, for \(t>0\), \(0<a\le1\), and \(d(z,w)\le ar_t(z)\), one has
\begin{equation}\label{eq:v2-smallball-cost}
            H_W(z,w)\le 2C_Wa^{\beta_1}t .
\end{equation}
Each \(D_u^{H_W}\), \(u>0\), is a finite integer-valued metric. For every chain of \(n\ge1\) edges,
\begin{equation}\label{eq:agg}
  H_W(z_0,z_n)\le C_A n^{\beta_2}
                \max_{1\le i\le n}H_W(z_{i-1},z_i),\qquad
  C_A=(1+C_W)C_W2^{\beta_2}.
\end{equation}
Equivalently \(A_n^{H_W}(x,y)\ge C_A^{-1}n^{-\beta_2}H_W(x,y)\) for all pairs and \(n\ge1\). On a space with at least two points this implies \(q\le\beta_2\) whenever \(\mathrm{UR}_q(H_W)\) holds. If \(d\) satisfies the ordinary chain condition, then
\begin{equation}\label{eq:ordinary-clock-bottleneck}
 A_n^{H_W}(x,y)\le 2C_W^2 C_{\mathrm{ch}}^{\beta_2}
                        n^{-\beta_1}H_W(x,y)\qquad(n\ge1).
\end{equation}
In particular, if \(\beta_1>1\), the ordinary chain condition implies \(\mathrm{UR}_{\beta_1}(H_W)\).
\end{lemma}

\begin{proof}
\emph{Small balls and reachability.}
If \(z=w\), \eqref{eq:v2-smallball-cost} is immediate. Otherwise put \(R=r_t(z)\), \(s=d(z,w)>0\). For \(v=z,w\) one has \(d(z,v)\le R\) and \(s\le aR\le R\). Use the lower bound of \eqref{eq:W} with outer center \(z\), outer radius \(R\), inner center \(v\) and inner radius \(s\). It gives
\[
 W(v,s)\le C_W(s/R)^{\beta_1}W(z,R)\le C_Wa^{\beta_1}t.
\]
Adding the estimates for the two centers proves \eqref{eq:v2-smallball-cost}. For a fixed \(u>0\) take \(a_0=(4C_W)^{-1/\beta_1}\). Every \(w\in B(z,a_0r_u(z))\) is joined to \(z\) by one edge of cost at most \(u/2<u\). Consequently the equivalence class of each point for finite \(u\)-chain reachability is open, and its complement is a union of open classes. The connectedness of \(M\) makes this the whole space. Thus the extended metric \(D_u^{H_W}\) is finite.

\emph{Aggregation and the upper exponent.}
If \(z_0=z_n\), the left side of \eqref{eq:agg} is zero. Otherwise let \(\ell=d(z_0,z_n)\) and choose the first index \(j\) for which \(d(z_0,z_j)\ge\ell/2\). The triangle inequality shows that the sum of the first \(j\) edge lengths is at least \(\ell/2\). Since \(j\le n\), some edge in this prefix has length at least \(\ell/(2n)\). Write \(z\) for its initial point. By the choice of \(j\), \(d(z,z_0)<\ell/2\). The upper bound of \eqref{eq:W} with outer center \(z_0\), radii \(\ell,\ell/(2n)\), and inner center \(z\), gives
\[
 W(z,\ell/(2n))\ge C_W^{-1}(2n)^{-\beta_2}W(z_0,\ell).
\]
By monotonicity, the left side is bounded above by the cost of the selected edge. The comparison \eqref{eq:HW-point} thus proves \eqref{eq:agg}. Taking the infimum over all chains gives the lower bound for \(A_n\). Conversely that lower bound implies \eqref{eq:agg} because \(A_n\) is at most the bottleneck of each chain. If \(\mathrm{UR}_q\) holds, apply \eqref{eq:v2-single} at one fixed distinct pair and divide the lower and upper bounds for \(A_n\) by its positive cost. This gives \(n^{q-\beta_2}\le C_q C_A\) for all \(n\). Letting \(n\) increase gives \(q\le\beta_2\).

\emph{Ordinary chains and the lower exponent.}
Fix \(x\ne y\), set \(\ell=d(x,y)\), and use the chain from Definition~\ref{def:ordinary-chain}. Put \(R=C_{\mathrm{ch}}\ell\). Each edge length is at most \(R/n\), and every chain vertex \(z_i\) satisfies \(d(x,z_i)\le iR/n\le R\). Therefore \eqref{eq:W} with outer center \(x\), outer radius \(R\), and inner center \(z_i\) of radius \(R/n\) gives
\[
 W(z_i,R/n)\le C_W n^{-\beta_1}W(x,R)
            \le C_W^2 C_{\mathrm{ch}}^{\beta_2}n^{-\beta_1}W(x,\ell).
\]
The last bound follows by comparing the radii \(R,\ell\) at \(x\). For an edge, bound each of its two scale values by the displayed inequality at the corresponding vertex. Since \(W(x,\ell)\le H_W(x,y)\), taking the maximum gives \eqref{eq:ordinary-clock-bottleneck} for this actual chain, hence for the infimum as well. When \(x=y\) all terms vanish. For \(\beta_1>1\), Proposition~\ref{prop:URequiv} now yields \(\mathrm{UR}_{\beta_1}\).
\end{proof}

The upper restriction \(q\le\beta_2\) follows from the scaling properties alone. Estimate \eqref{eq:ordinary-clock-bottleneck} gives a sufficient geometric criterion for refinement when \(\beta_1>1\). The proof of Theorem~\ref{thm:heat-characterization} derives its refinement inequality from the analytic conditions.

\subsection{Consequences of \texorpdfstring{\(\mathrm{UR}_q\)}{UR(q)}}

Throughout this subsection \(H\) is again an arbitrary cost as above, and \(\mathrm{UR}_q\) holds for a fixed \(q>1\). For later use, \eqref{eq:v2-single} immediately implies \(nA_n(x,y)\to0\). This guarantees finiteness of \(N_H(t;x,y)\) for every \(t>0\).

\subsubsection{Time stability of \(N_H(t)\) and \(N_H(at)\)}

\begin{proposition}[Time stability]\label{prop:time-stab}
For \(t>0\) and \(0<\lambda\le1\), one has
\begin{equation}\label{eq:stability}
 N_H(t;x,y)\le N_H(\lambda t;x,y)
  \le\left\lceil(C_q/\lambda)^{1/(q-1)}\right\rceil N_H(t;x,y).
\end{equation}
\end{proposition}

\begin{proof}
Every budget-feasible integer at time \(\lambda t\) is feasible at time \(t\), proving the first inequality. For the second, take \(n=N_H(t;x,y)<\infty\) and \(k=\lceil(C_q/\lambda)^{1/(q-1)}\rceil\). Then \(C_qk^{1-q}\le\lambda\). The strict budget for \(n\) and refinement give
\[
 knA_{kn}\le C_q k^{1-q}nA_n\le\lambda nA_n<\lambda t .
\]
Thus \(kn\) is feasible at time \(\lambda t\), proving the result.
\end{proof}

\begin{corollary}[Comparison at a fixed time dilation]\label{cor:scaling-N}
Put \(p=1/(q-1)\) and \(C_{\mathrm{ts}}=2C_q^p\). For \(a,t>0\),
\[
 C_{\mathrm{ts}}^{-1}\min\{1,a^{-p}\}
 \le \frac{N_H(at;x,y)}{N_H(t;x,y)}
 \le C_{\mathrm{ts}}\max\{1,a^{-p}\}.
\]
For \(a\ge1\) the upper bound can be replaced by \(1\), and for \(a\le1\) the lower bound can be replaced by \(1\).
\end{corollary}

\begin{proof}
For \(a\le1\) use \eqref{eq:stability} at \(t\) with \(\lambda=a\). For \(a\ge1\) use it at \(at\) with \(\lambda=1/a\), and rearrange. In both cases \(\lceil r\rceil\le2r\) for \(r\ge1\) bounds the ceiling.
\end{proof}

\begin{proposition}[Comparison with the non-strict chain count]\label{prop:baudoin-chain}
Let \(W\) be as in Definition~\ref{ass:heat}. Write
\[
 H_{\max}(v,w)=\max\{W(v,d(v,w)),W(w,d(v,w))\}.
\]
Let \(N_t^{\mathrm B}(x,y)\) denote Baudoin's count \cite[(9.30)]{Baudoin} for the same scale \(W\). It is the least integer \(n\ge1\) admitting a chain from \(x\) to \(y\) with \(n\) edges, on each of which \(H_{\max}\le t/n\). For all \(t>0\) and \(x,y\),
\begin{equation}\label{eq:baudoin-sandwich}
 N_t^{\mathrm B}(x,y)\le N_{H_W}(t;x,y)\le N_{t/3}^{\mathrm B}(x,y).
\end{equation}
If \(H_W\) satisfies \(\mathrm{UR}_q\) with \(q>1\) and constant \(C_q\), then
\[
 N_t^{\mathrm B}(x,y)\le N_{H_W}(t;x,y)
  \le \left\lceil(3C_q)^{1/(q-1)}\right\rceil N_t^{\mathrm B}(x,y)
 \qquad(t>0).
\]
\end{proposition}

\begin{proof}
We use \(H_{\max}\le H_W\le 2H_{\max}\). If \(n=N_{H_W}(t;x,y)<\infty\), Lemma~\ref{lem:chain} gives an actual \(n\)-edge chain with costs \(H_W<t/n\). The same chain satisfies \(H_{\max}\le t/n\). If \(n=N_{t/3}^{\mathrm B}(x,y)<\infty\), the corresponding chain satisfies \(H_W\le 2t/(3n)<t/n\) on each edge, so \(N_{H_W}(t;x,y)\le n\). Each comparison holds also when the right-hand count is infinite.
The counts can differ: for \(x\ne y\) and \(t=H_{\max}(x,y)\), the non-strict count is one, whereas \(A_1^{H_W}(x,y)=H_W(x,y)>t\) precludes a one-link chain in Definition~\ref{def:chains}.

Under \(\mathrm{UR}_q\), time stability at time \(3t\) gives
\[
 N_{H_W}(t;x,y)
 \le \left\lceil(3C_q)^{1/(q-1)}\right\rceil N_{H_W}(3t;x,y)
 \le \left\lceil(3C_q)^{1/(q-1)}\right\rceil N_t^{\mathrm B}(x,y),
\]
where the last step is \eqref{eq:baudoin-sandwich} at \(3t\).
The corresponding refinement and time-comparison arguments for the non-strict count are in \cite[Lemmas~9.26--9.28]{Baudoin}.
\end{proof}

\subsubsection{Comparison of \(B_n\) with \(nA_n\)}

\begin{proposition}[Record quantities]\label{prop:Bn}
For all \(x,y\) and integers \(n\ge1\),
\begin{equation}\label{eq:v2-record-comp}
 B_n(x,y)\le nA_n(x,y)\le 2C_q B_n(x,y).
\end{equation}
\end{proposition}

\begin{proof}
The term \(j=n\) gives the first inequality. Fix \(1\le j\le n\) and let \(k=\lfloor n/j\rfloor\ge1\). Since \(r/2\le\lfloor r\rfloor\le r\) for \(r\ge1\), we have \(n/2\le kj\le n\). Thus monotonicity in \(n\), refinement, and \(k^{1-q}\le1\) yield
\[
 nA_n\le nA_{kj}\le 2kjA_{kj}
          \le 2C_q k^{1-q}jA_j\le2C_q jA_j.
\]
Take the minimum over \(j\).
\end{proof}

\begin{corollary}[Budget inversion]\label{cor:N-inverse}
For \(t>0\), \(n\ge1\), and all pairs \(x,y\),
\[
 nA_n<t\ \Longrightarrow\ N_H(t;x,y)\le n,\
 \qquad
 N_H(t;x,y)\le n\ \Longrightarrow\ nA_n<2C_q t .
\]
Moreover the exact threshold \(N_H(t;x,y)\le n\) is \(B_n(x,y)<t\), and
\[
 B_n(x,y)=\inf\{t>0:N_H(t;x,y)\le n\}.
\]
\end{corollary}

\begin{proof}
Use \eqref{eq:v2-record} and \(B_n\le nA_n\) for the first implication. For the second use \(nA_n\le2C_qB_n\) and \(B_n<t\). The infimum formula follows because this time set is \((B_n,\infty)\), with \(B_n=0\) allowed.
\end{proof}

\subsubsection{Finiteness and monotonicity}

\begin{proposition}[Finiteness and monotonicity]\label{prop:basic-after-UR}
For every \(x,y\) and \(t,u>0\), under \(\mathrm{UR}_q\) the counts \(N_H(t;x,y)\) and \(D_u(x,y)\) are finite. Explicitly,
\[
 1\le N_H(t;x,y)\le 1+\left\lfloor(C_q H(x,y)/t)^{1/(q-1)}\right\rfloor .
\]
The maps \(t\mapsto N_H(t;x,y)\) and \(u\mapsto D_u(x,y)\) are nonincreasing and left continuous on \((0,\infty)\), with this conclusion also valid in the extended sense without refinement.
\end{proposition}

\begin{proof}
Let \(m\) be the integer on the right. If \(H>0\), then \(m>(C_qH/t)^{1/(q-1)}\), so \(mA_m\le C_q Hm^{1-q}<t\). If \(H=0\), then \(A_1=0<t\). Finiteness of \(D_u\) follows from \eqref{eq:v2-D}. Monotonicity follows by enlarging the sets of admissible chains and step counts. For left continuity of \(N_H\), if \(N_H(t)=n<\infty\), then \(nA_n<t\) still holds for times below and sufficiently close to \(t\). Monotonicity forbids a smaller count at such a time, so the value remains \(n\). If \(N_H(t)=+\infty\), then every smaller time also has infinite count. For \(D_u\) use a realizing chain at threshold \(u\) when it is finite. That chain has finitely many edge costs strictly below \(u\), so it remains admissible at thresholds immediately below \(u\). The zero-step and infinite cases follow directly from the definitions.
\end{proof}

\subsection{Use in the subsequent arguments}

\begin{lemma}[Volumes at the inverse-scale radius]\label{lem:clock-volumes}
Assume \(\mathrm{VD}\), and put \(Q=1+\log_2 C_V\). Then
\begin{align}
 \frac{V_t(x)}{V_s(x)}&\le C_V(C_Wt/s)^{Q/\beta_1}
                       &&(0<s\le t<\infty),\label{eq:v2-vol-time}\\
 \frac{V_t(x)}{V_t(y)}&\le C_V 2^Q
         (C_W^2+C_W H_W(x,y)/t)^{Q/\beta_1}
                       &&(t>0,\ x,y\in M).\label{eq:shift}
\end{align}
\end{lemma}

\begin{proof}
For \(\lambda\ge1\) let \(j=\lceil\log_2\lambda\rceil\). By iterating \(\mathrm{VD}\) and using \(\lambda\le 2^j\), one obtains \(V(x,\lambda r)\le C_V^jV(x,r)\le C_V\lambda^Q V(x,r)\). Use \(r=r_s(x)\), \(\lambda=r_t(x)/r_s(x)\) and \eqref{eq:inverse-scaling} to prove \eqref{eq:v2-vol-time}.

To prove \eqref{eq:shift}, put \(R=\max\{r_t(x),d(x,y)\}\), which satisfies \(B(x,r_t(x))\subset B(y,2R)\). If \(R=r_t(x)\), the equal-radius estimate in \eqref{eq:W} gives \(W(y,R)\le C_W t\). If \(R=d(x,y)\), then \(W(y,R)\le H_W(x,y)\). When \(R>r_t(y)\), apply the lower scaling bound at \(y\) to get
\[
 (R/r_t(y))^{\beta_1}
 \le C_W W(y,R)/t
 \le C_W\max\{C_W,H_W(x,y)/t\}.
\]
Therefore applying the volume estimate at \(y\) with multiplier \(2R/r_t(y)\) gives \eqref{eq:shift}. When \(R\le r_t(y)\) the inclusion into \(B(y,2r_t(y))\) gives \(V_t(x)/V_t(y)\le C_V\), which is also bounded by the right side of \eqref{eq:shift}.
\end{proof}

\begin{lemma}[Near-diagonal regions]\label{lem:near-cost}
For \(t>0\) and \(0<\delta\le1\),
\[
 H_W(x,y)<\frac{\delta^{\beta_2}}{2C_W}t
 \quad\Longrightarrow\quad d(x,y)<\delta r_t(x).
\]
If \(\mathrm{NLE}\) holds with multiplier \(C_0\ge1\) and radial coefficient \(\delta_N(C_0)>0\) in Definition~\ref{def:NLE}, then its lower bound applies in the region
\[
 0<t<C_0W(x,\bar R),\qquad
 H_W(x,y)<\eta(C_0)t,\qquad
 \eta(C_0)=\frac{\min\{1,\delta_N(C_0)\}^{\beta_2}}{2C_W}.
\]
Conversely \(d(x,y)\le ar_t(x)\) for \(0<a\le(4C_W)^{-1/\beta_1}\) implies \(H_W(x,y)\le t/2\).
\end{lemma}

\begin{proof}
If \(d(x,y)\ge\delta r_t(x)\), then \(H_W(x,y)\ge W(x,\delta r_t(x))\ge C_W^{-1}\delta^{\beta_2}t\), by monotonicity and the same-center upper scaling bound at \(\delta r_t(x)\le r_t(x)\). This contradicts the strict cost condition. Use \(\delta=\min\{1,\delta_N(C_0)\}\) for the near-diagonal estimate. The converse follows by \eqref{eq:v2-smallball-cost}.
\end{proof}

For kernel integration the Borel hypothesis in the center and continuity in the radius give joint Borel measurability of \(W\) on finite radii. For example, evaluating \(W\) at positive rational-valued step approximations of the radius gives Borel functions converging pointwise to \(W\). In particular \(H_W\) is Borel. The increasing radius inverse is Borel as well, since \(r_t(x)>r\) is equivalent to \(t>W(x,r)\). For fixed \(u>0\) and integer \(m\ge1\), the set \(\{(x,y):D_u^{H_W}(x,y)\le m\}\) is the projection of the Borel set of \(m\)-edge chains of cost strictly below \(u\). The zero-step sublevel is the diagonal. The space is standard Borel because a locally compact separable metric space is a countable union of compact subsets of its separable metric completion. Borel projections between such spaces are analytic, so the chain sublevels are universally measurable by \cite[Theorem~21.10]{Kechris}. This suffices for integration with the completed measures used in the kernel arguments. For an application of Fubini one may take Borel representatives modulo product-null sets. Fixed-endpoint sections are likewise measurable for the appropriate completed one-variable measure.

The heat kernel proof uses \eqref{eq:v2-smallball-cost} to choose perturbation balls, \eqref{eq:agg} and \eqref{eq:shift} to control costs and volumes along chains, and \eqref{eq:stability} to adjust the total time in a chain budget. In the geometric part, \eqref{eq:v2-record} makes \(B_n\) the exact threshold for the observation \(N_H\le n\), while \eqref{eq:v2-record-comp} permits the recovery of \(nA_n\) up to bounded factors. The topological and compactness conditions on the cost induced by the scaling function were checked in Section~\ref{sec:cost}.

\section{Heat kernel estimates}\label{sec:heat-proof}

\subsection{Outline of the proof and restrictions imposed by \texorpdfstring{\(\bar R=\diam M\)}{R=diam}}

We prove Theorem~\ref{thm:heat-characterization} in the setting of Sections~\ref{sec:prelim} and~\ref{sec:chain}, with \(D=\operatorname{diam}M=\bar R\). We write \(H=H_W\) and use the convention \(D_u(x,x)=0\). Condition \(\mathrm S\) yields a tail estimate for the fixed threshold distance \(D_u\). Its second moment and the near-diagonal lower bound imply quadratic refinement. Chaining the near-diagonal bound gives the lower heat kernel estimate, and the diagonal bound and the weighted tail give the upper estimate. Conversely, the lower estimate first implies volume doubling. The two estimates then yield survival of the part semigroup, and the upper estimate gives the local operator bound used to recover the pointwise diagonal.

The structural radius bounds the radii in \(\mathrm S\) and determines the time windows in the kernel conditions. The tail argument applies \(\mathrm S\) in balls of radius \(a r_u(z)\), with \(a\in(0,1)\) specified in \eqref{eq:v2-tail-constants}. Thus it uses the range \(0<u<U\), where \(U=\inf_z W(z,\bar R/a)\) in the bounded case and \(U=\infty\) in the unbounded case. In this range the semigroup time \(v>0\) and the integer tail level \(m\ge1\) are arbitrary. The structural radius also specifies the one-centre time windows of \(\mathrm{DUE}\) and \(\mathrm{NLE}\), and the two-centre time window of \(\mathrm{HK}_W\). On bounded spaces we use the following comparisons to pass between the windows. For subsequent use put \(m_*=M_*=\infty\) when \(D=\infty\).

\begin{lemma}[Scales on bounded spaces]\label{lem:bounded-clocks}
If \(D<\infty\), fix arbitrary \(o\in M\) and \(R_*>D\). For \(0<r\le R_*\) and \(x\in M\),
\begin{equation}\label{eq:bounded-clock}
 C_W^{-1}(r/R_*)^{\beta_2}W(o,R_*)\le W(x,r)
             \le C_W(r/R_*)^{\beta_1}W(o,R_*).
\end{equation}
In particular \(0<m_*\le \tau(x)\le M_*<\infty\) with
\[
 m_*=C_W^{-1}(\bar R/R_*)^{\beta_2}W(o,R_*),\qquad
 M_*=C_W(\bar R/R_*)^{\beta_1}W(o,R_*).
\]
The bound \(H_W(x,y)\le 2C_WW(o,R_*)\) is uniform on \(M\times M\).
\end{lemma}
\begin{proof}
Use \eqref{eq:W} with outer center \(o\), radius \(R_*\), and inner point \(x\), radius \(r\). Rearranging gives \eqref{eq:bounded-clock}. Set \(r=\bar R\) for the two bounds for the scaling function. For the cost, apply the upper bound to each of the two terms at radius \(d(x,y)<R_*\), with the zero-radius case given by \(W(x,0)=0\).
\end{proof}

\begin{lemma}[A common exceptional set in time]\label{lem:temporal-kernel}
Suppose the pointwise heat kernel satisfies \(\mathrm{DUE}\) at multiplier \(1\). Then \(t\mapsto p_t(x,y)\) is continuous on \((0,\infty)\) for every \(x,y\in M\). If \eqref{eq:hk} holds for almost every pair at each positive rational time in \(0<t<C_0(\tau(x)\wedge\tau(y))\), with constants uniform in that set of times, the same bounds hold on one full-measure set of pairs for every such real time. If the rational-time heat kernels originally used were measured versions, the conclusion holds for the pointwise heat kernel.
\end{lemma}
\begin{proof}
Fix \(t>0\) and \(x,y\). Choose \(0<s<\tfrac12\min\{t,\tau(x),\tau(y)\}\).
By \eqref{eq:canonical-diagonal} and \(\mathrm{DUE}\), \(p_s(x,\cdot)\) and \(p_s(y,\cdot)\) are in \(L^2\). The semigroup identity and symmetry give
\[
 p_v(x,y)=\big\langle p_s(x,\cdot),
                       P_{v-2s}p_s(y,\cdot)\big\rangle,
 \qquad v>2s.
\]
Strong continuity of \(P_v\) on \(L^2\) proves continuity at \(t\). At each rational time any measured version agrees with the pointwise version almost everywhere in the product, by uniqueness of the measurable kernel. Intersect the good sets over all positive rational times. For a pair in this intersection and an admissible real time \(t\), let \(t_i\uparrow t\) be rational times strictly below \(t\). Then \(V_{t_i}(x)\uparrow V_t(x)\) since the open balls increase to \(B(x,r_t(x))\). Also \(N_H(t_i;x,y)\to N_H(t;x,y)\). If the latter value is finite, its feasible chain length remains feasible for all large \(i\), by the strict inequality in the definition, and no shorter length can become feasible as time decreases. If it is infinite, all \(N_H(t_i;x,y)\) are infinite. Passing to the limit proves the required bounds. The same argument applies to several windows by taking a countable intersection over integer \(C_0\), since each real \(C_0\ge1\) is dominated by an integer.
\end{proof}

\subsection{The fixed-budget tail estimate from \(\SW\)}\label{sec:fixed-tail}

The tail proof uses the resolvent argument of Grigor'yan and Hu \cite[Theorem~3.4 and Corollary~4.15]{GH08}, with nested regions defined by the number of links of cost less than \(u\). The form-domain test below implements the local \(\lambda\)-harmonic comparison on each ball of finite measure.

\begin{lemma}[The fixed-threshold tail]\label{lem:fixed-tail}
Assume the basic setup, finite volumes of balls and \(\mathrm S\) with constants \(\delta_S,\varepsilon_S\). Set
\begin{equation}\label{eq:v2-tail-constants}
 \begin{gathered}
 a=\min\{1/4,(4C_W)^{-1/\beta_1}\},\qquad
 U=\inf_{z\in M} W(z,\bar R/a),\\
 \sigma=\varepsilon_S\bigl(1-e^{-\delta_S C_W^{-1}a^{\beta_2}}\bigr),
 \qquad c=-\log(1-\sigma).
 \end{gathered}
\end{equation}
When \(\bar R=\infty\) take \(U=\infty\). In the bounded case \(U\ge m_*>0\) by Lemma~\ref{lem:bounded-clocks}. For all \(0<u<U\), \(v>0\), \(x_0\in M\) and integers \(m\ge1\),
\begin{equation}\label{eq:v2-center-tail}
 \operatorname*{ess\,sup}_{B(x_0,a r_u(x_0))}
 P_v\mathbf 1_{\{D_u(x_0,\cdot)\ge m\}}
 \le \sigma^{-1}e^{3c}e^{v/u-cm}.
\end{equation}
Whenever a kernel represents \(P_v\), for the same fixed \(u,v,m\) and almost every \(x\),
\begin{equation}\label{eq:tail}
 \int_{\{D_u(x,y)\ge m\}}p_v(x,y)\,d\mu(y)
 \le \sigma^{-1}e^{4c}e^{v/u-cm}.
\end{equation}
\end{lemma}

\begin{proof}
\proofstep{Step 1. A part resolvent.}
Fix \(0<u<U\) and put \(\lambda=1/u\). For every \(z\in M\), write
\[
 B_z=B(z,a r_u(z)),\qquad B_z'=B(z,a r_u(z)/4),
 \qquad g_z=\lambda R_\lambda^{B_z}\mathbf 1_{B_z}.
\]
The bound on \(u\) implies \(a r_u(z)<\bar R\), so \(\mathrm S\) is applicable to \(B_z\). Its volume is finite. Thus \(\mathbf 1_{B_z}\in L^2\), and the resolvent equation on the part domain \(\mathcal F(B_z)\) is
\[
 \mathcal E(g_z,\phi)+\lambda\langle g_z,\phi\rangle
     =\lambda\int_{B_z}\phi\,d\mu\qquad(\phi\in\mathcal F(B_z)).
\]
The Bochner representation is \(g_z=\int_0^\infty \lambda e^{-\lambda s}P_s^{B_z}\mathbf 1_{B_z}\,ds\). Positivity and sub-Markovianity imply \(0\le g_z\le1\). The survival time on \(B_z\) satisfies
\[
 \lambda\delta_SW(z,a r_u(z))\ge \delta_S C_W^{-1}a^{\beta_2}.
\]
For a nonnegative \(L^2\) function supported in \(B_z'\), pair first with \(P_s^{B_z}\mathbf 1_{B_z}\), then integrate in \(0<s\le\delta_SW(z,a r_u(z))\). Integrating \(\lambda e^{-\lambda s}\) gives \(g_z\ge \sigma\) almost everywhere on \(B_z'\). This procedure uses only the \(\mathrm S\) estimate at each fixed \(s\).

\proofstep{Step 2. Contraction on the inner ball.}
Let \(h\in\mathcal F\cap L^\infty\) be nonnegative and weakly \(\lambda\)-harmonic on \(B_z\). Thus \(\mathcal E(h,\phi)+\lambda\langle h,\phi\rangle=0\) for all \(\phi\in\mathcal F(B_z)\). Set \(M_z=\operatorname*{ess\,sup}_{B_z}h\), \(F=h\wedge M_z+M_z g_z\), and \(w=(F-M_z)^+\). Normal contraction gives \(w\in\mathcal F\). From \(0\le w\le M_zg_z\) it follows that \(w\in\mathcal F(B_z)\): the positive part of \(w-M_zg_z\) vanishes in \(L^2\), hence its quasi-continuous version vanishes quasi-everywhere. The part resolvent \(g_z\) is zero quasi-everywhere outside \(B_z\).

The difference \(h\wedge M_z-h\) vanishes on \(B_z\). Strong locality makes its energy pairing zero against every compactly supported function in the part core of \(B_z\). Density of that core extends this to \(w\). Add the equation of \(h\) to \(M_z\) times the equation of \(g_z\), using \(w\) as the test function. The result is
\[
   0=\mathcal E(F,w)+\lambda\langle F-M_z,w\rangle_{L^2(B_z)}
     =\mathcal E(F,w)+\lambda\|w\|_2^2 .
\]
The map \(v\mapsto v-2(v-M_z)^+\) is a normal contraction. This gives the positive-part energy inequality used in the elliptic maximum principle of \cite[Proposition~4.6]{GH08}. In detail, \(\mathcal E(F-2w,F-2w)\le\mathcal E(F,F)\). Expanding this inequality and cancelling \(\mathcal E(F,F)\) yields \(\mathcal E(F,w)\ge\mathcal E(w,w)\ge0\). Thus \(w=0\), and on \(B_z'\) we have \(h\le M_z(1-g_z)\le(1-\sigma)M_z\).

\proofstep{Step 3. A single source for the starting and target regions.}
Fix \(x_0\) and abbreviate \(D_u(x_0,y)\) to \(\mathcal D(y)\). Thus \(\mathcal D(x_0)=0\). Put \(E_0=\{x_0\}\) and \(E_{i+1}=\bigcup_{z\in E_i}B_z\) for \(i\ge0\). Each \(E_i\) with \(i\ge1\) is open. By \eqref{eq:v2-smallball-cost}, \(w\in B_z\) implies \(H(z,w)\le u/2\), so by induction \(E_i\subset\{\mathcal D\le i\}\) and \(B_z\subset E_{i+1}\) for \(z\in E_i\). Fix \(m\ge4\), \(o\in M\) and a cutoff \(L_0>0\), and set \(A=\{\mathcal D\ge m\}\cap B(o,L_0)\). Let
\[
 L_1=\max\{L_0,r_{C_W2^{\beta_2}u}(o)/2\},\qquad R_0=L_0+aL_1+1.
\]
If \(z\in B(o,L_0)\) and \(r_u(z)\ge L_0\), then \(d(z,o)\le2r_u(z)\) and the cross-center scaling with outer radius \(2r_u(z)\) gives
\(W(o,2r_u(z))\le C_W 2^{\beta_2}u\). This proves \(r_u(z)\le L_1\) in both orderings of \(r_u(z)\) and \(L_0\). Thus \(B_z\subset B(o,R_0)\) for all \(z\in A\).

Use \(f=\mathbf 1_{\{\mathcal D\ge m-1\}\cap B(o,R_0)}\) and \(h=\lambda R_\lambda f\). The source \(f\) lies in \(L^2\) and \(0\le h\le1\). The source \(f\) vanishes on \(E_{m-2}\). On the other hand, for \(z\in A\) and \(w\in B_z\) the triangle inequality gives \(\mathcal D(w)\ge \mathcal D(z)-D_u(w,z)\ge m-1\), so \(f=1\) on \(B_z\). The same \(h\) therefore has homogeneous equation at the starting layers and the equation of \(g_z\) in each target ball.

\proofstep{Step 4. Iterating the starting bound and comparing on the target.}
For \(1\le i\le m-3\) and \(z\in E_i\), the ball \(B_z\) lies in \(E_{i+1}\subset E_{m-2}\). On each \(B_z'\) the contraction of Step 2 gives \(h\le (1-\sigma)\operatorname*{ess\,sup}_{E_{i+1}}h\) almost everywhere. The \(B_z'\) cover \(E_i\), and by second countability admit a countable subcover there. Taking essential suprema and iterating from \(E_{m-2}\), where \(h\le1\), gives
\[
 h\le(1-\sigma)^{m-3}\quad\text{almost everywhere on }E_1=B_{x_0}.
\]
For \(z\in A\), subtract the resolvent equations of \(h\) and \(g_z\) on \(B_z\) and test with \((g_z-h)^+\). This is in the part domain since \(0\le(g_z-h)^+\le g_z\). The energy inequality and the strictly positive \(L^2\) coefficient imply \((g_z-h)^+=0\). Hence \(h\ge g_z\ge\sigma\) almost everywhere on \(B_z'\). A countable subcover of \(A\) by these inner balls gives \(h\ge \sigma\mathbf 1_A\) almost everywhere on \(M\).

\proofstep{Step 5. Return to the semigroup.}
The resolvent representation and positivity imply
\[
 P_vh=\lambda\int_0^\infty e^{-\lambda s}P_{v+s} f\,ds
     =e^{\lambda v}\lambda\int_v^\infty e^{-\lambda s}P_s f\,ds
     \le e^{\lambda v}h .
\]
Apply \(P_v\) to \(\sigma\mathbf 1_A\le h\) and combine with the starting bound. Let \(L_0\to\infty\) along integers. In the absence of a kernel, the limit is justified by pairing with nonnegative \(L^1\) tests, using the duality between the \(L^1\) and \(L^\infty\) semigroups, and applying monotone convergence. This proves \eqref{eq:v2-center-tail} for \(m\ge4\). For \(1\le m\le3\), the right side is at least \(1\), so the sub-Markov inequality \(P_v\mathbf1_M\le1\) gives the same result.

\proofstep{Step 6. Changing the starting point.}
Fix \(u,v\) for which \(p_v\) exists, and cover \(M\) by a countable family of \(B_z\). For \(x\in B_z\) we have \(D_u(z,x)\le1\). When \(m\ge2\),
\[
 \{y:D_u(x,y)\ge m\}\subset\{y:D_u(z,y)\ge m-1\}.
\]
Use the fixed-center estimate for the countable cover and all integers \(m\ge2\). The shift costs a factor \(e^c\). When \(m=1\) the row mass bound suffices.
\end{proof}

\subsection{\texorpdfstring{\(\VD+\NLE+\SW\Rightarrow\UR_2\)}{VD + NLE + S implies UR(2)}}\label{sec:quadratic-refinement}

We use the second moment of the fixed-budget tail to control a commutator of the
heat semigroup. The resulting quadratic bound for the original cost induced by the scaling function corresponds,
in the radius-dependent case, to the chain-length estimate of Murugan
\cite[Theorem~1.6 and (1.4)]{Murugan}. His proof uses Poincar\'e and
capacity estimates. Here the lower pairing of the heat semigroup comes
directly from the near-diagonal lower estimate, with two endpoint balls whose
radii are chosen by the scale comparison. In this subsection \(c_N,\eta>0\) and \(T_N\in(0,\infty]\)
are the constants in the near-diagonal lower estimate
\(p_t(z,w)\ge c_N/V_t(z)\) for \(H(z,w)<\eta t\) and \(0<t<T_N\).
Write \(C_V\ge1\) for the doubling constant and \(C_W,\beta_1,\beta_2\)
for the constants of the weak scaling of \(W\).

\begin{lemma}\label{lem:chain-commutator}
Assume the hypotheses of Lemma~\ref{lem:fixed-tail}. Fix \(0<u<U\) for which \(p_u\) exists. In the row bound at \(v=u\), write
\[
 \int_{\{w:D_u(z,w)>m\}}p_u(z,w)\,d\mu(w)\le K_0 e^{-cm}
 \quad(m\in\mathbb Z_{\ge0}),\qquad K_0=\sigma^{-1}e^{3c+1}.
\]
This follows from \eqref{eq:tail} with threshold \(m+1\).
For a bounded real measurable function \(f\) satisfying
\(\lvert f(z)-f(w)\rvert\le D_u(z,w)\) for \(\mu\times\mu\)-a.e.
\((z,w)\), let \(M_f\) be multiplication by \(f\). Then for every
integer \(k\ge1\),
\begin{equation}\label{eq:chain-commutator}
 \|[M_f,P_{ku}]\|_{2\to2}\le \sqrt{2M_2 k},
 \qquad
 M_2=K_0\frac{1+e^{-c}}{(1-e^{-c})^2}.
\end{equation}
In particular, if \(A,B\) are nonempty Borel sets of positive finite
measure, then
\begin{equation}\label{eq:chain-commutator-sets}
 D_u(A,B)\langle P_{ku}\mathbf{1}_B,\mathbf{1}_A\rangle
 \le \sqrt{2M_2 k}\sqrt{\mu(A)\mu(B)} .
\end{equation}
Here \(D_u(A,B)=\inf_{z\in A,w\in B}D_u(z,w)\).
\end{lemma}

\begin{proof}
\proofstep{Step 1. The second moment and the energy identity.}
For any integer \(l\ge0\), \(l^2=\sum_{m=0}^{l-1}[(m+1)^2-m^2]\), where the sum is empty when \(l=0\). Thus for a.e. \(z\) we have
\begin{align*}
 \int_M D_u(z,w)^2p_u(z,w)\,\mathrm d\mu(w)
 &=\sum_{m=0}^\infty(2m+1)
     \int_{\{w:D_u(z,w)>m\}}p_u(z,w)\,\mathrm d\mu(w)\\
 &\le K_0\sum_{m=0}^\infty(2m+1)e^{-cm}=M_2.
\end{align*}
The exceptional sets here form a countable family at the fixed time
and budget \(u\). Set \(P=P_u\) and
\(Q(g)=\langle(I-P)g,g\rangle\) on the real \(L^2(M,\mu)\).
The nonnegative self-adjoint generator gives \(0\le P\le I\) in the
operator order. The symmetry and sub-Markov row bound of \(p_u\) give
\begin{equation}\label{eq:comm-energy}
 \iint p_u(z,w)(g(z)-g(w))^2\,\mathrm d\mu(z)\mathrm d\mu(w)
 \le 2Q(g).
\end{equation}
Indeed, expanding the square identifies the left-hand side as
\[
 2\int_M g(z)^2P\mathbf{1}_M(z)\,\mathrm d\mu(z)-2\langle Pg,g\rangle .
\]
Subtracting this expression from \(2Q(g)\) gives
\(2\int_M g(z)^2(1-P\mathbf{1}_M(z))\,d\mu(z)\ge0\). Thus the identity does not require conservation of mass.

\proofstep{Step 2. The one-step commutator.}
The pairing of \(M_fP-PM_f\) with \(g,h\) has integrand
\(p_u(z,w)(f(z)-f(w))g(w)h(z)\). Exchange \(z,w\) in this expression and average the two forms. By symmetry, this gives
\[
 2\langle[M_f,P]g,h\rangle
 =\iint p_u(z,w)(f(z)-f(w))
    \bigl(g(w)h(z)-g(z)h(w)\bigr)\,\mathrm d\mu(z)\mathrm d\mu(w).
\]
The boundedness of \(f\) and Cauchy--Schwarz with respect to
\(p_u\,\mathrm d\mu\,\mathrm d\mu\) justify this identity for
\(g,h\in L^2\). Split the last factor as
\((g(w)-g(z))h(z)+g(z)(h(z)-h(w))\). For the first summand the
squared integral involving
\((f(z)-f(w))h(z)\) is bounded by \(M_2\|h\|_2^2\), by the row
moment bound. The squared integral involving \(g(w)-g(z)\) is bounded
by \(2Q(g)\), by \eqref{eq:comm-energy}. For the second summand apply the row moment to
\((f(z)-f(w))g(z)\) and use \eqref{eq:comm-energy} for \(h(z)-h(w)\).
Adding the two estimates and dividing by two gives
\[
 |\langle[M_f,P]g,h\rangle|
 \le \sqrt{M_2/2}\bigl(\|h\|_2\sqrt{Q(g)}
                           +\|g\|_2\sqrt{Q(h)}\bigr).
\]
\proofstep{Step 3. From one step to \(k\) steps.}
Since \(P=e^{-uL}\), its spectral values are in \([0,1]\).
For \(0\le\lambda\le1\), \(1-\lambda\le1-\lambda^2\). Hence
\(Q(P^jg)\le\|P^jg\|_2^2-\|P^{j+1}g\|_2^2\), giving
\[
 \sum_{j=0}^{k-1} Q(P^jg)
 \le \sum_{j=0}^{k-1}
        \bigl(\|P^jg\|_2^2-\|P^{j+1}g\|_2^2\bigr)
 \le \|g\|_2^2 .
\]
The commutator product rule gives the identity
\[
 [M_f,P^k]=\sum_{j=0}^{k-1}P^j[M_f,P]P^{k-1-j}.
\]
Using \(P^j=(P^j)^*\), apply Step 2 at each summand with vectors \(P^{k-1-j}g,P^jh\). Contraction of the powers then gives
\[
 \begin{split}
 |\langle[M_f,P^k]g,h\rangle|
 &\le \sqrt{M_2/2}\left(
    \|h\|_2\sum_{j=0}^{k-1}\sqrt{Q(P^{k-1-j}g)}
   +\|g\|_2\sum_{j=0}^{k-1}\sqrt{Q(P^j h)}\right)\\
 &\le \sqrt{2M_2 k}\|g\|_2\|h\|_2.
 \end{split}
\]
In the last line use Cauchy--Schwarz on each sum and then the telescoping norm estimate. Since \(P^k=P_{ku}\), this proves \eqref{eq:chain-commutator}. The same operator bound on the complex space follows by applying the real bound separately to the real and imaginary parts of the input.

\proofstep{Step 4. Separating two sets.}
For \eqref{eq:chain-commutator-sets}, put \(m=D_u(A,B)\) and
\(f(z)=\min\{m,D_u(z,B)\}\), where \(D_u(z,B)=\inf_{w\in B}D_u(z,w)\).
The distances are finite by Lemma~\ref{lem:clock}.
The sublevel sets of \(D_u(\cdot,B)\) are projections
of Borel sets of finite chains with last point in \(B\). The
zero-step sublevel is \(B\). These sets are universally measurable, as
in Section~\ref{sec:chain}. We use the completion of \(\mu\), or a Borel
representative equal \(\mu\)-a.e. The triangle inequality for \(D_u\)
shows that \(f\) satisfies the required difference bound. Since \(f=m\)
on \(A\) and \(f=0\) on \(B\), the left-hand side of
\eqref{eq:chain-commutator-sets} equals
\(\langle[M_f,P^k]\mathbf{1}_B,\mathbf{1}_A\rangle\).
\end{proof}

\subsubsection{The unbounded case}

\begin{proposition}\label{prop:quadratic-refinement}
Assume \(\mathrm{VD}\), \(\mathrm S\), and the measured near-diagonal lower bound \(p_t(z,w)\ge c_N/V_t(z)\) for \(H(z,w)<\eta t\) and \(0<t<T_N\), with \(c_N,\eta>0\). Assume \(U=T_N=\infty\) if \(M\) is unbounded. If \(M\) is bounded, assume \(U,T_N\in(0,\infty]\), with \(U\) as in \eqref{eq:v2-tail-constants}. Then
there exists \(C_*\ge1\) such that, for all \(u>0\) and \(x,y\in M\),
\begin{equation}\label{eq:quadratic-threshold}
 D_u(x,y)\le C_*\bigl(1+\sqrt{H(x,y)/u}\bigr).
\end{equation}
Consequently, for all integers \(k,n\ge1\) and \(x,y\in M\),
\begin{equation}\label{eq:quadratic-bottleneck}
 A_n(x,y)\le 4C_*^2 n^{-2}H(x,y),
 \qquad A_{kn}(x,y)\le 4C_*^2 k^{-2}A_n(x,y).
\end{equation}
\end{proposition}

\begin{proof}
\proofstep{Step 1. Endpoint balls and the admissible time.}
Set
\[
 \begin{gathered}
 \theta=\tfrac1{16},\quad
 a=\min\bigl\{\tfrac18,(\theta/(2C_W))^{1/\beta_1}\bigr\},\quad
 C_H=2C_W2^{\beta_2},\\
 \ell=1+C_H/\eta,\qquad
 K=\max\{2,(2\ell C_W(1+C_W))^{1/\beta_1}\}.
 \end{gathered}
\]
First fix \(0<u<U\) and \(x\ne y\) such that \(b=H(x,y)\ge u\)
and \(2\ell b<T_N\). Put \(r=d(x,y)\), \(A=B(x,ar)\),
\(B=B(y,ar)\), \(k=\lceil\ell b/u\rceil\), and \(t=ku\).
By weak scaling, \(H(x,z)\le\theta b\) on \(A\) and
\(H(y,w)\le\theta b\) on \(B\). For example, both terms of
\(H(x,z)\) are bounded by
\(C_W(d(x,z)/r)^{\beta_1}W(x,r)\) by comparing at outer radius \(r\)
and inner radius \(d(x,z)\). Also \(H(z,w)\le C_H b\) on
\(A\times B\), by comparing \(W(z,2r)\) and \(W(w,2r)\) with
\(W(x,r)\). Here \(d(z,w)<2r\) and \(d(z,x),d(w,x)<2r\), which are the required conditions for the cross-center comparison. The ceiling in \(k\) gives \(\ell b\le t<\ell b+u\le 2\ell b<T_N\). This gives
\(H(z,w)<\eta t\) there.

For \(z\in A\) one has
\(W(z,Kr)\ge C_W^{-1}K^{\beta_1}W(x,r)\ge 2\ell b\), since
\(W(x,r)\ge b/(1+C_W)\). Thus \(r_t(z)\le Kr\) and
\[
 V_t(z)\le C_V^{j_K}V(x,r),
 \qquad j_K=\lceil\log_2(K+a)\rceil.
\]
With \(j_a=\lceil\log_2(1/a)\rceil\), doubling and
\(B(x,r)\subset B(y,2r)\) give
\[
 \mu(A)\ge C_V^{-j_a} V(x,r),\qquad
 \mu(B)\ge C_V^{-j_a-1} V(x,r).
\]
\proofstep{Step 2. Combining the two estimates.}
Integrate \(p_t(z,w)\ge c_N C_V^{-j_K}/V(x,r)\) over \(A\times B\).
The integral is at least \(c_N C_V^{-j_K}\mu(A)\mu(B)/V(x,r)\).
Dividing by \(\sqrt{\mu(A)\mu(B)}\) and applying the two volume lower bounds gives
\[
 \langle P_t\mathbf{1}_B,\mathbf{1}_A\rangle
 \ge c_1\sqrt{\mu(A)\mu(B)},\qquad
 c_1=c_N C_V^{-j_K-j_a-1/2}.
\]
Only the product-measure a.e. bound is used in this integration.
By \eqref{eq:chain-commutator-sets},
\[
 D_u(A,B)\le c_1^{-1}\sqrt{2M_2 k}
 \le C_1\sqrt{b/u},\qquad
 C_1=\max\{1,c_1^{-1}\sqrt{2M_2(\ell+1)}\}.
\]

\proofstep{Step 3. Recursion in the endpoint cost.}
For \(s>0\) put \(J_u(s)=\sup_{H(x,y)\le s}D_u(x,y)\). It is at most
\(1\) when \(s<u\). If \(u\le s\) and \(2\ell s<T_N\), take a pair
with \(u\le H(x,y)\le s\). The minimum \(D_u(A,B)\) is attained
because the distances are integer-valued. Connect the two minimizing
endpoints to \(x\) and \(y\) using the triangle inequality for \(D_u\).
The two costs at the ends are at most \(\theta s\), so
\[
 J_u(s)\le2J_u(\theta s)+C_1\sqrt{s/u}.
\]
Pairs with cost less than \(u\) already satisfy the displayed
inequality. Let \(j\) be the first integer with \(\theta^js<u\).
The recursion stays within its time range. Its iteration has terminal
term \(2^jJ_u(\theta^js)\le 2\sqrt{s/u}\), since
\(\theta^{j-1}s\ge u\) and \(2\le\theta^{-1/2}\). The other terms form the finite sum
\[
 C_1\sqrt{s/u}\sum_{i=0}^{j-1}(2\sqrt{\theta})^i
 \le \frac{C_1}{1-2\sqrt{\theta}}\sqrt{s/u}.
\] This proves
\eqref{eq:quadratic-threshold}, with
\(C_{\mathrm{loc}}=2+C_1/(1-2\sqrt{\theta})\), whenever
\(0<u<U\) and \(2\ell H(x,y)<T_N\). The one-edge bound applies
whenever \(H(x,y)<u\). This proves \eqref{eq:quadratic-threshold}
on the stated unbounded range.

\subsubsection{Adjustments in the bounded case}
For the bounded case let \(\Delta=\operatorname{diam}M>0\),
fix \(o\in M\), and set \(R_*=2\Delta\) and \(w_*=W(o,R_*)\).
Choose
\[
 \begin{gathered}
 h_*=\tfrac12\min\{U,T_N/(2\ell),w_*\},\\
 \rho=\tfrac14 R_*
       \min\{1,(h_* /(2C_Ww_*))^{1/\beta_1}\},\\
 J=1+\max\{0,\lceil\log_2(2\Delta/\rho)\rceil\}.
 \end{gathered}
\]
If \(z,w\) belong to the same \(\rho\)-ball, then
\(H(z,w)\le2C_W(2\rho/R_*)^{\beta_1}w_*<h_*\). Every ball
\(B(z,\rho/2)\) has measure at least \(C_V^{-J}\mu(M)\), since
\(2^J\rho/2>\Delta\). A maximal set whose distinct points have distance at least \(\rho\) gives at most
\(C_V^J\) disjoint balls of radius \(\rho/2\), and the balls of radius
\(\rho\) at its centers cover \(M\). The intersection graph of this
finite cover is connected, since a separation of the graph would
separate \(M\) into disjoint nonempty open sets. Choosing points in
successive intersections along a simple graph path connects any
endpoints with at most \(C_V^J\) edges of cost less than \(h_*\).
For \(0<u\le h_*\) and \(H(x,y)>h_*\), apply the local estimate to
each such edge and use \(h_*<H(x,y)\). For \(0<u\le h_*\) and
\(H(x,y)\le h_*\), apply it directly. For \(u>h_*\) each edge of
the cover chain is already a \(u\)-edge. These cases give
\eqref{eq:quadratic-threshold} with \(C_*=C_{\mathrm{loc}}C_V^J\).

\proofstep{Conversion to bottlenecks.}
To derive \eqref{eq:quadratic-bottleneck}, consider \(x\ne y\) and
\(n\ge2C_*\). At budget \(u=4C_*^2H(x,y)/n^2\), the threshold bound
gives \(D_u(x,y)\le C_*+n/2\le n\). Repeat vertices to pad to exactly
\(n\) edges. For \(1\le n<2C_*\) the same bottleneck estimate follows
from \(A_n\le H\), and on the diagonal both sides vanish. For
\(\varepsilon>0\), choose an \(n\)-edge chain with bottleneck at most
\(A_n+\varepsilon\); refine each edge into \(k\) edges of bottleneck
at most \(4C_*^2k^{-2}(A_n+\varepsilon)+\varepsilon\). Concatenation
and \(\varepsilon\downarrow0\) give the second inequality.
\end{proof}

\subsection{The lower heat kernel bound from \(\NLE\)}\label{sec:forward-lower}

We use the semigroup chaining argument of Grigor'yan and Telcs
\cite[proof of Theorem~6.5, (6.17)--(6.18)]{GT}. The chain here is selected
by the time budget for \(H_W\), and the integration balls have an
inverse-scale radius at their own centers.

\begin{proposition}[Chaining the near-diagonal lower estimate]\label{prop:lower}
Assume \(\mathrm{VD}\) and \(\mathrm{UR}_q\) for a fixed \(q>1\). Suppose \(p_s(z,w)\ge c_N/V_s(z)\) for almost every pair with \(H(z,w)<\eta s\), at every \(0<s<T_N\), where \(T_N\in(0,\infty]\), \(\eta,c_N>0\). Then the lower bound in \eqref{eq:hk} holds at every \(0<t<T_N\), for almost every pair at that time. One can use the parameters
\[
 \delta=\min\left\{\frac12,\frac{\eta}{2C_A3^{\beta_2}}\right\},\qquad
 a_N=\min\left\{\frac14,\left(\frac{\delta}{4C_W}\right)^{1/\beta_1}\right\}.
\]
\end{proposition}

\begin{proof}
\proofstep{Step 1. Perturbing a chain.}
Fix \(0<t<T_N\). Let \(n=N_H(\delta t;x,y)\) and \(s=t/n\). By Proposition~\ref{prop:basic-after-UR}, \(n<\infty\). Lemma~\ref{lem:chain} gives an actual chain \(x=x_0,\ldots,x_n=y\) with each edge cost \(<\delta s\). Regard \(z_0=x\), \(z_n=y\) as fixed and take \(z_i\in U_i:=B(x_i,a_Nr_s(x_i))\) for \(1\le i<n\). Formula \eqref{eq:v2-smallball-cost} gives \(H(x_i,z_i)\le2C_Wa_N^{\beta_1}s\le\delta s/2\). For \(1\le i\le n\), use the chain through \(z_{i-1},x_{i-1},x_i,z_i\). Its maximal edge cost is \(<\delta s\), so \eqref{eq:agg} yields \(H(z_{i-1},z_i)<C_A3^{\beta_2}\delta s\le\eta s/2\). In particular each adjacent pair satisfies the near-diagonal condition. This calculation also covers the first and last edges by permitting zero-cost repetitions.

\proofstep{Step 2. Volume and null sets.}
By \eqref{eq:shift}, \(V_s(z_{i-1})\le C V_s(x_{i-1})\), uniformly over the choices of \(z_{i-1}\). At \(i=1\) this follows directly from \(z_0=x_0\). By iterating doubling up to radius \(r_s(x_i)\), we have
\[
  \mu(U_i)\ge C_V^{-\lceil\log_2(a_N^{-1})\rceil}V_s(x_i).
\]
For each fixed \(n\), the semigroup product at \(s=t/n\) is valid for almost every endpoint pair. By Fubini, there is also a full-measure set of endpoints for which the near-diagonal statement holds with almost every neighboring integration variable. For the factors involving only integration variables, the bad pair set pulls back to a null set in the product. Take the intersection of these conditions over all \(n\ge2\), and include the almost-everywhere statement at \(n=1\). This choice is made before the chain and balls depend on the endpoints.

\proofstep{Step 3. Integrating.}
The semigroup identity for these endpoints is
\[
 p_t(x,y)=\int_{M^{n-1}}\prod_{i=1}^n p_s(z_{i-1},z_i)\,
              d\mu(z_1)\cdots d\mu(z_{n-1}).
\]
Restrict each \(z_i\) to \(U_i\) and use the lower bound from Step 1 with the volume comparison of Step 2. The \(i\)-th factor is bounded below by \(c/V_s(x_{i-1})\) on this integration domain, up to the null sets already removed. Consequently
\[
 p_t(x,y)\ge \frac{c^n}{V_s(x)}
      \prod_{i=1}^{n-1}\frac{\mu(U_i)}{V_s(x_i)}
      \ge \frac{c_1^n}{V_t(x)}
\]
for some \(c_1\in(0,1)\). The last step uses \(s\le t\) and the uniform lower bound for the product factors. At \(n=1\) the product is empty and the estimate follows from the same near-diagonal bound. Now \eqref{eq:stability} gives \(n\le \lceil(C_q/\delta)^{1/(q-1)}\rceil N_H(t;x,y)\). This proves the matching lower estimate.
\end{proof}

\subsection{Weighted tail estimates and the upper bound from \(\DUE\) and the tail estimate}\label{sec:forward-upper}

\subsubsection{From tails to weighted tails}

\begin{lemma}[Weighted tails]\label{lem:weighted-tail}
Under the hypotheses of Lemma~\ref{lem:fixed-tail}, fix \(0<u<U\), \(v>0\) such that \(P_v\) has a kernel, \(j\ge0\), and an integer \(m_0\ge1\). For almost every \(x\) one has
\begin{equation}\label{eq:weighted-tail}
 \int_{\{D_u(x,y)\ge m_0\}}(1+D_u(x,y))^j p_v(x,y)\,d\mu(y)
 \le C_j e^{v/u-cm_0/2},\qquad
 C_j=\sigma^{-1}e^{4c}\sum_{\ell=1}^{\infty}(1+\ell)^j e^{-c\ell/2}.
\end{equation}
\end{lemma}

\begin{proof}
Choose the common full-measure set in \eqref{eq:tail} for the fixed \(u,v\) and all positive integer levels. Decompose \(\{y:D_u(x,y)\ge m_0\}\) into the disjoint sets \(\{y:D_u(x,y)=\ell\}\), \(\ell\ge m_0\). On each such set the weight is \((1+\ell)^j\). The integral of \(p_v(x,y)\) there is bounded by its integral over \(\{y:D_u(x,y)\ge\ell\}\), which is at most \(\sigma^{-1}e^{4c+v/u-c\ell}\) by \eqref{eq:tail}. Since \(e^{-c\ell}\le e^{-cm_0/2}e^{-c\ell/2}\) for \(\ell\ge m_0\), summation proves the estimate.
\end{proof}

\subsubsection{The upper bound from \(\DUE\) and the weighted tail}

The midpoint decomposition of the semigroup integral is the one used in
\cite[proof of Theorem~3.10, following (3.34)]{GH08}. The triangle
inequality for \(D_u\) supplies the two integration regions. The volume
change between a midpoint and an endpoint is controlled by a moment of \(D_u\).

\begin{proposition}[Upper bound from the fixed-threshold tail]\label{prop:upper}
Assume \(\mathrm{VD}\), \(\mathrm S\) and \(\mathrm{UR}_q\) for a fixed \(q>1\). Suppose the pointwise kernel satisfies \(p_s(x,x)\le C_D/V_s(x)\) for all \(x\) and \(0<s<T_D\), where \(T_D\in(0,\infty]\). Let \(U,c\) be as in \eqref{eq:v2-tail-constants}. For any \(J\ge1+8/c\) the upper bound in \eqref{eq:hk} is valid for
\[
                  0<t<\min\{T_D,U/J\}.
\]
If \(D<\infty\), it is valid for every \(0<t<T_D\), with constants allowed to depend on \(U\) and the bounded-space scaling data. All assertions here are for almost every pair at a fixed time.
\end{proposition}

\begin{proof}
\proofstep{Step 1. A middle point belongs to one of two tails.}
Fix \(0<t<\min\{T_D,U/J\}\), put \(n=N_H(Jt;x,y)\), and suppose \(n\ge2\). For each possible \(n\ge2\) preselect \(u_n=3Jt/(4n)\), so \(0<u_n<U\). The row conclusions of Lemma~\ref{lem:fixed-tail} for the countable family of \(u_n\) at time \(t/2\) hold on one full-measure set. Write \(u=u_n\) for the selected \(n\). Because \(u<Jt/n\) and \(D_{Jt/n}(x,y)=n\), we have \(D_u(x,y)\ge n\). The triangle inequality for \(D_u\) gives
\[
 M=\{z:D_u(x,z)\ge n/2\}\cup\{z:D_u(z,y)\ge n/2\}.
\]
The semigroup integral for \(p_t(x,y)\) is at most the sum of the two integrals restricted to these sets.

\proofstep{Step 2. Estimating a factor on the opposite side.}
For the first set let \(m=D_u(x,z)\), so there is an \(m\)-edge chain with edges \(<u\). By \eqref{eq:agg}, \(H(x,z)\le C_Au\,m^{\beta_2}\). When \(m=0\) the same bound holds. Since \(u\le Jt\), \eqref{eq:shift} yields
\[
 V_t(x)/V_t(z)\le C_J(1+m)^j,\qquad j=Q\beta_2/\beta_1 .
\]
By the semigroup identity, Cauchy--Schwarz and the diagonal identity \eqref{eq:canonical-diagonal}, applied at \(t/2\), one has
\[
 p_{t/2}(z,y)
 \le \sqrt{p_{t/2}(z,z)p_{t/2}(y,y)}
 \le \frac{C}{\sqrt{V_t(z)V_t(y)}}.
\]
Here \eqref{eq:v2-vol-time} compares time \(t/2\) to \(t\). Thus the right side is at most \(C_J(1+m)^j/\sqrt{V_t(x)V_t(y)}\), since the volume ratio occurs to power \(1/2\) and \(1+m\ge1\).

\proofstep{Step 3. Integration of the tail and the final exponent.}
With \eqref{eq:weighted-tail}, \(v=t/2\), and \(m_0=\lceil n/2\rceil\), the integral of \(p_{t/2}(x,z)p_{t/2}(z,y)\) over the first set is bounded by
\[
 \frac{C_J}{\sqrt{V_t(x)V_t(y)}}\exp[t/(2u)-cn/4].
\]
Exchange the two endpoints and use symmetry on the second set. The two estimates give the same right side up to its coefficient. Since \(t/(2u)<n/J\) and \(J>8/c\), the exponent is at most \(-cn/8\). An actual \(n\)-step chain at budget \(Jt\) gives \(H(x,y)\le C_A Jt n^{\beta_2-1}\). Hence a second application of \eqref{eq:shift} gives
\[
 \bigl(V_t(x)V_t(y)\bigr)^{-1/2}
     \le C_J(1+n)^j V_t(x)^{-1}.
\]
The polynomial factor is absorbed into half of the exponential: \((1+n)^j e^{-cn/16}\) is uniformly bounded for \(n\ge1\). This gives \(p_t(x,y)\le C_J V_t(x)^{-1}e^{-cn/16}\).
For \(n=1\), use \(H(x,y)<Jt\), Cauchy--Schwarz at time \(t\) and \eqref{eq:shift}.

Finally, by \eqref{eq:stability} at \(\lambda=J^{-1}\),
\[
 N_H(t;x,y)\le \left\lceil(C_qJ)^{1/(q-1)}\right\rceil N_H(Jt;x,y).
\]
This yields the upper bound with the stated rate.

\proofstep{Step 4. Remaining times in the bounded case.}
When \(U<\infty\), put \(t_1=U/(2J)>0\) and \(H_{\max}=2C_WW(o,R_*)\) with arbitrary \(R_*>\operatorname{diam}M\). For \(t_1\le t<T_D\), by \eqref{eq:v2-single},
\[
 N_H(t;x,y)\le1+\left\lceil
                  (C_qH_{\max}/t_1)^{1/(q-1)}
                \right\rceil
 \qquad(x,y\in M).
\]
Both kernel factors at \(t/2\) are now estimated by the diagonal at \(t\), giving \(p_t(x,y)\le C_D/\sqrt{V_t(x)V_t(y)}\) by Cauchy--Schwarz. The ratio \(H(x,y)/t\le H_{\max}/t_1\) bounds the volume shift uniformly. Since \(N_H(t;x,y)\) has the displayed uniform upper bound, a change of the coefficient inserts \(e^{-c'N_H(t;x,y)}\) for any fixed \(c'>0\). The intervals \(0<t<\min\{T_D,U/J\}\) and \(t_1\le t<T_D\) cover \(0<t<T_D\).
\end{proof}

\subsection{The converse, I. \texorpdfstring{\(\HK+\UR_q\Rightarrow\VD\)}{HK + UR(q) implies VD}}\label{sec:reverse}

\begin{proposition}[Volume doubling from the lower bound]\label{prop:reverse-vd}
Keep the hypotheses of Section~\ref{sec:prelim}, allowing \(0<\bar R\le D\) in this proposition if \(D<\infty\). Assume \(\mathrm{UR}_q\) for some \(q>1\), and the lower inequality in \eqref{eq:hk} for \(C_0=1\). Then \(\mathrm{VD}\) holds for every radius \(0<R<\infty\).
\end{proposition}

\begin{proof}
Use \(h_1,h_2\) for the constants of the lower estimate. For \(D<\infty\) use \(m_*\) as in Lemma~\ref{lem:bounded-clocks}. If \(\bar R=\infty\), put \(m_*=\infty\). In both cases the estimate holds at all \(0<t<m_*\) for almost every point pair. The kernel is sub-Markovian for almost every row at each positive time, by positivity and the sub-Markov property of the semigroup. This follows first for integrals over finite-measure sets and then for their increasing exhaustion of \(M\). By Fubini and a countable intersection there is a full-measure set \(E\subset M\) such that for every \(x\in E\) and positive rational \(t<m_*\), the row of the lower bound is valid for almost every \(y\) and \(\int_Mp_t(x,y)\,d\mu(y)\le1\). Since \(\mu\) has full support, \(E\) is dense.

For \(h>0\) and \(t>0\) define the integer
\[
 b(h,t)=1+\left\lceil(2C_qh/t)^{1/(q-1)}\right\rceil .
\]
If \(H_W(x,y)\le h\), use \(\mathrm{UR}_q\) with \(n=1\) to obtain
\(A_j(x,y)\le C_qj^{-q}H_W(x,y)\) for \(j\ge1\). Hence \(b(h,t)A_{b(h,t)}(x,y)<t\), and therefore \(N_H(t;x,y)\le b(h,t)\). In particular, this bound holds for costs that remain within a prescribed multiple of \(t\), with a bound on the integer independent of \(t\).

\subsubsection{Finiteness of all ball volumes}
Choose \(o\in E\) and a positive rational \(t_0<m_*\) so small that \(B(o,r_{t_0}(o))\) has compact closure, which is possible by local compactness and \(r_t(o)\to0\). Then \(0<V_{t_0}(o)<\infty\). For every \(R>0\) and \(y\in B(o,R)\), monotonicity and the equal-radius comparison in \eqref{eq:W} give
\[
   H_W(o,y)\le (1+C_W)W(o,R)=:M_R.
\]
Integrating the lower bound on \(B(o,R)\) yields
\[
  1\ge\int_{B(o,R)}p_{t_0}(o,y)\,d\mu(y)
    \ge \frac{h_1}{V_{t_0}(o)}
                  e^{-h_2b(M_R,t_0)}V(o,R).
\]
Thus \(V(o,R)<\infty\), with no upper restriction on \(R\). For arbitrary \(x\in M\) use \(B(x,R)\subset B(o,R+d(x,o))\). Full support makes all these volumes positive.

\subsubsection{Doubling in the unbounded case}
As in the radius-dependent argument in \cite[proof of Theorem~2.11,
after (2.30)]{Murugan}, we integrate the lower bound over the larger
ball and use the sub-Markov bound. Here the admissible time is chosen
from the scale at the ball center.
Fix \(x\in E\) and \(R>0\) with \(W(x,R)<m_*\). Select a rational
\(t\in(W(x,R)/2,W(x,R))\). For \(y\in B(x,2R)\), the cost comparison gives
\[
 H_W(x,y)\le (1+C_W)W(x,2R)
          \le L_0 t,\qquad
 L_0=2(1+C_W)C_W2^{\beta_2}.
\]
Since \(b(L_0t,t)=b(L_0,1)\), integration at this \(t\) gives
\[
 V(x,2R)\le C_1 V_t(x)\le C_1 V(x,R),
 \qquad
 C_1=\max\{1,h_1^{-1}e^{h_2b(L_0,1)}\}.
\]
The second inequality uses \(t<W(x,R)\). To change the center, let \(x\in M\) and choose \(z\in E\cap B(x,R/4)\). We have
\[
 B(z,R/2)\subset B(x,R),\qquad
 B(x,2R)\subset B(z,4R).
\]
If the preceding estimate holds at \(z\) for \(R/2,R,2R\), three successive applications give \(V(x,2R)\le C_1^3V(x,R)\). For \(\bar R=\infty\) these radii are all permitted and the proof is complete.

\subsubsection{Doubling in the bounded case}
Assume \(D<\infty\), fix \(R_*>D\) as in Lemma~\ref{lem:bounded-clocks}, and put
\[
 R_0=\frac{R_*}{4}
       \min\left\{1,
       \left(\frac{m_*}{2C_WW(o,R_*)}\right)^{1/\beta_1}\right\}.
\]
For \(0<R\le2R_0\), the upper bound in \eqref{eq:bounded-clock} gives \(W(x,R)<m_*\) for every \(x\). Therefore the preceding good-center argument proves doubling at every center for \(0<R\le R_0\). To handle \(R\ge R_0\), let
\[
 w_0=C_W^{-1}(R_0/(2R_*))^{\beta_2}W(o,R_*)>0
 \quad\text{and fix rational }0<t_*<\min\{m_*,w_0\}.
\]
The lower bound in \eqref{eq:bounded-clock} implies \(r_{t_*}(x)<R_0/2\) for every \(x\). Also \(H_W\le M_0:=2C_WW(o,R_*)\) on all of \(M\times M\). Integrating the same lower estimate on \(M\) at \(t_*\) gives
\[
 V(z,R_0/2)\ge V_{t_*}(z)
       \ge h_1 e^{-h_2 b(M_0,t_*)}\mu(M)
       \qquad(z\in E).
\]
The finiteness of the volume of balls gives \(\mu(M)<\infty\) because \(M\) is bounded. For each \(x\in M\), select \(z\in E\cap B(x,R_0/2)\) and use \(B(z,R_0/2)\subset B(x,R_0)\). Then \(V(x,R_0)\ge c_1\mu(M)\) with \(c_1=h_1e^{-h_2b(M_0,t_*)}\). For every \(R\ge R_0\),
\[
 V(x,2R)\le\mu(M)\le c_1^{-1}V(x,R_0)\le c_1^{-1}V(x,R).
\]
Taking the maximum of the constants for the small and large radii proves \(\mathrm{VD}\).
\end{proof}

\subsection{The converse, II. \texorpdfstring{\(\UR_q+\HK+\VD\Rightarrow\SW\)}{UR(q) + HK + VD implies S}}\label{sec:reverse-survival}

\begin{proposition}[Survival up to the structural radius]\label{prop:reverse-survival}
Keep the hypotheses of Section~\ref{sec:prelim}, allowing \(0<\bar R\le D\) in this proposition if \(D<\infty\). Assume \(\mathrm{VD}\), \(\mathrm{UR}_q\) for some \(q>1\), and \(\mathrm{HK}_{W,1}\). Then \(\mathrm S\) holds for all \(0<R<\bar R\). The constants \(\delta_S,\varepsilon_S\) may be chosen as in \eqref{eq:reverse-survival-constants} below.
\end{proposition}

\begin{proof}
Write \(C_A\) for the aggregation constant in \eqref{eq:agg}, so that
\(A_n(x,y)\ge C_A^{-1}H_W(x,y)n^{-\beta_2}\) for all \(n\ge1\).
Comparing this with \(\mathrm{UR}_q\) at one pair of distinct points as \(n\to\infty\) gives \(\beta_2\ge q>1\). If \(n=N_H(s;z,y)\), the strict budget \(nA_n<s\) now gives
\[
        n\ge \big(H_W(z,y)/(C_A s)\big)^b,\qquad
        b=(\beta_2-1)^{-1}.
\]
Take \(h_1,h_2,h_3,h_4\) from \eqref{eq:hk} at \(C_0=1\). By symmetry of the semigroup kernel, for every \(0<s<m_*\) and almost every \((z,y)\),
\begin{equation}\label{eq:reverse-coarse}
 p_s(z,y)\le \frac{h_3}{V_s(y)}
     \exp\!\left[-h_4\big(H_W(z,y)/(C_As)\big)^b\right],
\end{equation}
where \(m_*=\infty\) in the all-scale case. For a measured kernel, symmetry is used up to a product-null set at each time, which suffices for all the following fixed-time integrals.

\proofstep{Step 1. A near-diagonal lower bound at a common time.}
Fix \(B=B(o,R)\), \(0<R<\bar R\), and put \(w=W(o,R)\). Use the constants
\[
 Q=\max\{1,\log_2 C_V\},\qquad
 a=\frac14(4C_W)^{-1/\beta_1},\qquad
 w_1=C_W^{-1}4^{-\beta_2},\qquad
 K=C_V(2C_W^{1/\beta_1})^Q .
\]
For \(0<t<m_*\) with \(t\le w_1w/2\), put \(r=r_t(o)\) and \(A=B(o,ar)\). The lower bound \(W(o,R/4)\ge w_1w\) gives \(r<R/4\). For any \(y,y'\in A\), we have \(d(y,y')<2ar<r\). Applying \eqref{eq:W} with outer center \(o\) and radius \(r\) to each cost term gives
\[
 H_W(y,y')\le2C_W(2a)^{\beta_1}t<t.
\]
Thus \(N_H(t;y,y')=1\) and the lower bound in \eqref{eq:hk} applies throughout \(A\times A\), up to a product-null set. To compare the denominator with \(V_t(o)\), note that when \(r_t(y)>r\) the lower bound of \eqref{eq:W}, with outer center \(y\), radii \(r_t(y)\ge r\), and inner center \(o\), gives
\[
    1=\frac{W(y,r_t(y))}{W(o,r)}
      \ge C_W^{-1}\left(\frac{r_t(y)}r\right)^{\beta_1}.
\]
The resulting bound \(r_t(y)\le C_W^{1/\beta_1}r\) also holds when \(r_t(y)\le r\). Hence \(B(y,r_t(y))\subset B(o,2C_W^{1/\beta_1}r)\). Iteration of \(\mathrm{VD}\) gives
\[
 V(o,\lambda r)\le C_V\lambda^Q V(o,r)
        \quad(\lambda\ge1),
\]
so \(V_t(y)\le K V_t(o)\). Therefore there is a fixed
\(c_{\mathrm{in}}=h_1e^{-h_2}/K>0\) with
\begin{equation}\label{eq:reverse-inner}
         p_t(y,y')\ge c_{\mathrm{in}}/V_t(o)
                 \quad\text{for almost every }(y,y')\in A\times A.
\end{equation}

\proofstep{Step 2. The exterior estimate.}
Set \(G=\{z\in M:d(o,z)>R/2\}\). It is open and contains \(M\setminus B\). For \(y\in A\), \(z\in G\), we have \(d(z,y)>R/4\). Using the weak scaling with radii \(R/4\le R\) gives
\[
       H_W(z,y)\ge W(y,R/4)\ge w_1 W(o,R)=w_1w.
\]
For \(y\in A\) and \(0<s\le t\), if \(r_s(y)\le r\) then \eqref{eq:W} also gives
\[
        \frac r{r_s(y)}
               \le (C_W t/s)^{1/\beta_1}.
\]
Using \(B(o,r)\subset B(y,2r)\) and \(\mathrm{VD}\) proves
\(V_t(o)/V_s(y)\le K(t/s)^{a_0}\), where \(a_0=Q/\beta_1\).
When \(r_s(y)>r\) the same volume ratio is bounded by \(K\) directly.
Substitute these bounds into \eqref{eq:reverse-coarse} and put
\[
       \kappa=h_4(w_1/C_A)^b.
\]
For each \(0<s\le t\) and almost every \((z,y)\in G\times A\), we obtain
\[
 p_s(z,y)\le\frac{h_3K}{V_t(o)}(t/s)^{a_0}
                         \exp[-\kappa(w/s)^b].
\]
To make this uniform in \(s\), use \(t\le w\) and set
\(v=(w/s)^b\). Then
\[
 (t/s)^{a_0}e^{-\kappa(w/s)^b}
 \le v^{a_0/b}e^{-\kappa v/2}e^{-(\kappa/2)(w/t)^b}
 \le \left(\frac{2a_0}{e\kappa b}\right)^{a_0/b}
                  e^{-(\kappa/2)(w/t)^b}.
\]
The last step follows by differentiating \(v^{a_0/b}e^{-\kappa v/2}\) on \(v>0\). Put
\[
 \begin{split}
  C_*&=h_3K\left(\frac{2a_0}{e\kappa b}\right)^{a_0/b},\\
  \ell&=\max\{1,\log(2C_*/c_{\mathrm{in}})\},\\
  \gamma_0&=\min\left\{\tfrac12,\tfrac{w_1}2,
                    \left(\frac{\kappa}{2\ell}\right)^{1/b}\right\}.
 \end{split}
\]
For \(\bar R=\infty\) set \(\gamma=\gamma_0\). For \(D<\infty\) set \(\gamma=\min\{\gamma_0,m_*/(2M_*)\}\). If
\(0<t\le\gamma W(o,R)\), then \(t<m_*\) and
\begin{equation}\label{eq:reverse-exterior}
   p_s(z,y)\le c_{\mathrm{in}}/(2V_t(o))
       \quad\text{for each }0<s\le t,\
       \text{almost every }(z,y)\in G\times A.
\end{equation}
In the bounded case the inequality \(t<m_*\) follows from \(R<\bar R\) and \(W(o,R)\le\tau(o)\le M_*\). Thus \eqref{eq:reverse-exterior} has been obtained for each permitted ball, even if \(W(o,R)\) is greater than \(m_*\).

\proofstep{Step 3. A comparison with the part semigroup.}
We use the positive-part test from the parabolic comparison method of
\cite[Proposition~4.11 and Lemma~4.18]{GH08}.
Let \(f\) be bounded, nonnegative and supported in \(A\). Put \(c_f=c_{\mathrm{in}}\|f\|_1/(2V_t(o))\). Since \(f\in L^2\), for \(s>0\) the form functions \(P_sf\) and \(P_s^B f\) are strongly differentiable in \(L^2\) by the spectral theorem. For \(0<s\le t\), order of the two semigroups and \eqref{eq:reverse-exterior} give
\[
       0\le h_s:=P_sf-P_s^B f\le P_sf\le c_f
                \quad\text{almost everywhere on }G .
\]
The function \(v_s=(h_s-c_f)^+\) belongs to \(\mathcal F\) by normal contraction and it vanishes almost everywhere on \(G\). By locality of quasi-continuous representatives, a form function that vanishes almost everywhere in the open set \(G\) vanishes quasi-everywhere there. Hence \(v_s\in\mathcal F(B)\). The two heat equations tested against \(v_s\) give
\[
 \frac{d}{ds}\frac12\|v_s\|_2^2
   =\langle h_s',v_s\rangle
   =-\mathcal E(h_s,v_s)\le0 .
\]
For the derivative, the scalar function \(u\mapsto \tfrac12(u-c_f)_+^2\) has a \(1\)-Lipschitz derivative. Its first-order remainder is bounded by half the square of the increment. Integrating this remainder gives the chain rule along \(h_s\) in \(L^2\). For the energy inequality, the map \(u\mapsto u-2(u-c_f)^+\) is a normal contraction. Applying the contraction inequality to \(h_s\) and expanding gives
\[
   \mathcal E(h_s,v_s)\ge\mathcal E(v_s,v_s)\ge0 .
\]
Strong continuity as \(s\downarrow0\) gives \(h_s\to0\) because \(f\) is supported in \(B\). Consequently \(v_t=0\), and
\[
            P_t^B f\ge P_t f-c_f\quad\text{almost everywhere on }B .
\]
Use \(f=\mathbf1_A\) and integrate \eqref{eq:reverse-inner} in \(y'\in A\). Almost everywhere in \(A\) this yields
\begin{equation}\label{eq:reverse-inner-surv}
 P_t^B\mathbf1_B\ge P_t^B\mathbf1_A
           \ge \frac{c_{\mathrm{in}}\mu(A)}{2V_t(o)}
           \ge\frac{c_{\mathrm{in}} a^Q}{2C_V}.
\end{equation}
The last inequality applies doubling at radius \(ar_t(o)\) with multiplier \(a^{-1}\).

\proofstep{Step 4. The quarter-ball and every smaller time.}
Define
\begin{equation}\label{eq:reverse-survival-constants}
 \delta_S=\frac{\gamma}{2}C_W^{-1}2^{-\beta_2},
 \qquad
 \varepsilon_S=\min\left\{\frac12,\frac{c_{\mathrm{in}}a^Q}{2C_V}\right\}.
\end{equation}
For \(B=B(o,R)\), \(0<R<\bar R\), put \(t_0=\delta_SW(o,R)\). For every \(z\in B(o,R/4)\), the ball \(B'=B(z,R/2)\) is contained in \(B\) and is within the structural radius. The scale comparison gives
\[
   W(z,R/2)\ge C_W^{-1}2^{-\beta_2}W(o,R),\qquad
   0<t_0\le\gamma W(z,R/2).
\]
Thus \eqref{eq:reverse-inner-surv} applies to \(B'\) at \(t_0\) on \(B(z,a r_{t_0}(z))\). These open inner balls cover \(B(o,R/4)\), and second countability gives a countable subcover. This is the covering step used in \cite[Lemma~7.14]{GHHlower}. By domain monotonicity \cite[Lemma~4.16]{GH08}, \(P_{t_0}^B\mathbf1_B\ge\varepsilon_S\) almost everywhere on the quarter-ball. Finally the part semigroup is sub-Markovian, so \(P_{t_0}^B\mathbf1_B\le P_s^B\mathbf1_B\) for every \(0<s\le t_0\). This proves \(\mathrm S\) with the exact radius and time ranges in Definition~\ref{def:S}.
\end{proof}

\subsection{The converse, III. \(\DUE\) from \(\HK+\VD\) and \(\NLE\) from \(\HK\)}\label{sec:reverse-diagonal}

\begin{lemma}[Enlarging the symmetric time window]\label{lem:hk-window}
Assume the setting of Theorem~\ref{thm:heat-characterization}, \(\mathrm{VD}\) and \(\mathrm{UR}_q\) for some \(q>1\). Suppose both estimates in \eqref{eq:hk} hold with uniform constants for almost every pair at each fixed \(0<t<m_*\). Then for every \(C_0\ge1\), both estimates hold for almost every pair at each fixed time \(t\) in \(0<t<C_0(\tau(x)\wedge\tau(y))\), with constants independent of \(t,x,y\) in this range. In particular, an estimate with one symmetric multiplier \(C_1\ge1\) supplies the hypothesis.
\end{lemma}

\begin{proof}
If \(D=\infty\), then \(\tau=\infty\) and the original estimate has the required range. Let \(0<D<\infty\), use \(R_*,m_*,M_*\) from Lemma~\ref{lem:bounded-clocks}, and put \(s_0=m_*/2\), \(H_*=2C_W W(o,R_*)\). The assumed bounds apply to almost every pair on the uniform interval \(0<t<m_*\).

For \(t\ge s_0/3\), let
\[
 \begin{gathered}
  r_* = R_*\min\left\{\tfrac12,
       \left(\frac{s_0}{6C_W W(o,R_*)}\right)^{1/\beta_1}\right\},\\
  j_* = \lceil\log_2(R_*/r_*)\rceil,\qquad
  n_* = 1+\left\lceil(3C_qH_*/s_0)^{1/(q-1)}\right\rceil .
 \end{gathered}
\]
The upper estimate of \eqref{eq:bounded-clock} gives \(W(x,r_*)\le s_0/6\), so \(B(x,r_*)\subset B(x,r_t(x))\). Since \(2^{j_*}r_*\ge R_*>D\), doubling and the bound \(H(x,y)\le H_*\) give
\[
 C_V^{-j_*}\mu(M)\le V_t(x)\le \mu(M),
 \qquad N_H(t;x,y)\le n_* .
\]
For the latter inequality, \eqref{eq:v2-single} gives \(n_*A_{n_*}\le C_qH_* n_*^{1-q}<s_0/3\le t\).

For fixed positive \(s,v\), Tonelli's theorem and \(P_sP_v=P_{s+v}\) show that the convolution of the two measurable kernels represents \(P_{s+v}\). Uniqueness of the kernel gives the semigroup identity for almost every endpoint pair. Self-adjointness gives symmetry almost everywhere by the same uniqueness argument.

Now let \(s_0\le t<C_0 M_*\), set \(n=\lceil 2t/s_0\rceil\) and \(s=t/n\). We have \(s_0/3\le s\le s_0/2\) and \(n\le n_0:=\lceil 2C_0M_*/s_0\rceil\). At time \(s\) the assumed lower bound implies \(p_s(z,w)\ge c_*/\mu(M)\) for almost every pair, where \(c_* = \min\{1,h_1 e^{-h_2 n_*}\}\). Integrating the product of \(n\) factors in the semigroup formula gives \(p_t(x,y)\ge c_*^{n_0}/\mu(M)\) for almost every pair. In the other direction, the assumed estimate at time \(s_0\) gives \(p_{s_0}(z,w)\le h_3 C_V^{j_*}/\mu(M)\). If \(t>s_0\), split the kernel at times \(s_0\) and \(t-s_0\), then use symmetry and the sub-Markov row bound in the second factor to get \(p_t(x,y)\le h_3 C_V^{j_*}/\mu(M)\). At \(t=s_0\) this bound is already available.

Consequently, for \(s_0\le t<C_0M_*\) both inequalities in \eqref{eq:hk} hold with, for example, lower coefficient \(c_*^{n_0}C_V^{-j_*}\) and rate \(h_2\), and upper coefficient \(h_3 C_V^{j_*}e^{h_4 n_*}\) and rate \(h_4\). For \(0<t<s_0\) use the original estimates, and take the smaller lower coefficient and the larger upper coefficient. The resulting fixed-time inequalities include the two-centre window at \(C_0\).
\end{proof}

\begin{proposition}[Recovery of the diagonal and near-diagonal estimates]\label{prop:reverse-diagonal}
Suppose the lower estimate in \eqref{eq:hk} holds for every \(C_0\ge1\) on its two-centre time window, on a full-measure set of pairs for all admissible times. Then \(\mathrm{NLE}\) holds. Suppose next that \(\mathrm{VD}\) holds and the upper estimate in \eqref{eq:hk} holds for each fixed time \(t\) and each multiplier \(C_0\ge1\) on the same window, with uniform constants for each multiplier. Then there is a pointwise heat kernel satisfying \(\mathrm{DUE}\). If both bounds hold at each fixed time, this kernel satisfies \(\mathrm{HK}_W\) and \(\mathrm{NLE}\), each on one full-measure set of pairs for all admissible times.
\end{proposition}

\begin{proof}
Fix \(C_0\ge1\) and \(0<t<C_0\tau(x)\), and write \(r_t(x)=W^{-1}(x,t)\).
If \(\bar R<\infty\), the weak lower scaling at one centre gives
\(r_t(x)\le (C_WC_0)^{1/\beta_1}\bar R\). Indeed, if \(r_t(x)>\bar R\),
the ratio \(W(x,r_t(x))/W(x,\bar R)\) is greater than or equal to
\(C_W^{-1}(r_t(x)/\bar R)^{\beta_1}\). The case \(r_t(x)\le\bar R\) is
immediate. Set
\[
 \eta_{C_0}=\min\left\{\tfrac12,(4C_W)^{-1/\beta_1},
                     \tfrac12(C_WC_0)^{-1/\beta_1}\right\}.
\]
For \(d(x,y)\le\eta_{C_0}r_t(x)\), the weak scaling in \eqref{eq:W}
gives \(H(x,y)\le 2C_W\eta_{C_0}^{\beta_1}t\le t/2\).
For \(x=y\) the same conclusion follows from \(H(x,x)=0\).
When \(\bar R<\infty\) we also have \(d(x,y)\le\bar R/2\), so
\(\tau(y)\ge C_W^{-1}\tau(x)\). The assumed lower bound therefore
applies with multiplier \(C_WC_0\). Since the one-edge chain gives
\(N_H(t;x,y)=1\), this gives the lower bound at each time. A common full-measure set for the given lower estimate also works for this near-diagonal lower bound.

For the upper estimate, fix again \(x,t,C_0\) with \(0<t<C_0\tau(x)\) and take
\[
 B=B(x,b),\qquad b=\tfrac12\min\{r_t(x),\bar R\}.
\]
For \(z\in B\) and \(\bar R<\infty\), the weak scaling at radius
\(\bar R\) gives \(\tau(z)\ge C_W^{-1}\tau(x)\). Since
\(d(x,z)<r_t(x)/2\), comparison at radius \(r_t(x)\) gives
\(C_W^{-1}t\le W(z,r_t(x))\le C_Wt\).
For example, if \(r_t(z)\le r_t(x)\), then
\[
 C_W^{-1}\bigl(r_t(x)/r_t(z)\bigr)^{\beta_1}
 \le W(z,r_t(x))/W(z,r_t(z))\le C_W.
\]
In the opposite ordering the same computation with the two radii
interchanged gives \(r_t(z)/r_t(x)\le C_W^{2/\beta_1}\).
Thus \(r_t(z)\) and \(r_t(x)\) have ratio in \([K^{-1},K]\), where
\(K=C_W^{2/\beta_1}\). The containment
\(B(x,r_t(x))\subset B(z,3r_t(x)/2)\) and at most
\(j=\lceil\log_2(2K)\rceil\) doublings at \(z\) give
\(V_t(x)\le C V_t(z)\).
The upper estimate with multiplier \(C_WC_0\) now gives
\[
 p_t(z,w)\le C(C_0)V_t(x)^{-1}
 \quad\text{for almost every }(z,w)\in B\times B .
\]
Here the nonpositive exponential can be bounded by \(1\).
For a bounded real \(f\) supported in \(B\), self-adjointness gives
\[
 \|P_{t/2}f\|_2^2=\langle f,P_tf\rangle
 \le \int_B\!\int_B |f(z)|p_t(z,w)|f(w)|\,d\mu(w)d\mu(z)
 \le C(C_0)V_t(x)^{-1}\|f\|_1^2.
\]
Testing \(P_{t/2}g\) against these \(f\) gives
\begin{equation}\label{eq:reverse-diagonal-norm}
 \|P_{t/2}g\|_{L^\infty(B)}
 \le C(C_0)^{1/2}V_t(x)^{-1/2}\|g\|_2,\qquad g\in L^2(M,\mu).
\end{equation}

We now pass from the localized operator bound to the pointwise diagonal,
as in \cite[Lemma~6.6]{GHHdue}.
Take a countable basis \(\mathcal U\) of relatively compact open sets.
Such a basis exists by local compactness and separability. For each
\(U\in\mathcal U\), write
\(\varphi(U,s)=\|1_U P_s\|_{L^2\to L^\infty}\).
This is finite for every \(s>0\). To prove finiteness, suppose first that
\(\bar R<\infty\). Place \(\overline U\) in a ball \(B(o,R)\), with
\(R\ge\bar R\). Comparing \(W(o,R)\) with \(W(z,\bar R)\) gives
\[
 \inf_{z\in\overline U}\tau(z)\ge
 C_W^{-1}(\bar R/R)^{\beta_2}W(o,R)>0 .
\]
Choose \(t_0\in(0,\min\{2s,\inf_{\overline U}\tau\})\).
For \(\bar R=\infty\) simply choose \(0<t_0<2s\).
For each \(z\in\overline U\), apply
\eqref{eq:reverse-diagonal-norm} at \(x=z,t=t_0,C_0=1\).
The resulting balls form an open cover of \(\overline U\). A finite
subcover and the maximum of its finite bounds control
\(\varphi(U,t_0/2)\). Finally,
\(P_s=P_{t_0/2}P_{s-t_0/2}\) and \(L^2\)-contractivity control
\(\varphi(U,s)\).

Apply \cite[Theorem~6.5, with \(q=2\)]{GHHdue} with
\(\mathcal U\) and this function \(\varphi\). It yields a pointwise
kernel \(p_t^{\mathrm{can}}\) on a common regular \(\mathcal E\)-nest
and
\(\|p_s^{\mathrm{can}}(x,\cdot)\|_2\le\varphi(U,s)\)
for every \(U\in\mathcal U\), \(x\in U\) and \(s>0\).
For the ball \(B\) in \eqref{eq:reverse-diagonal-norm}, choose
\(U\in\mathcal U\) with \(x\in U\subset B\). By the pointwise semigroup
identity and symmetry,
\[
 p_t^{\mathrm{can}}(x,x)
  =\|p_{t/2}^{\mathrm{can}}(x,\cdot)\|_2^2
  \le\varphi(U,t/2)^2
  \le C(C_0)V_t(x)^{-1}.
\]
If both bounds are available at each fixed time, Lemma~\ref{lem:temporal-kernel} transfers them to this kernel on a common full-measure set. The near-diagonal estimate above then holds for the same version at all admissible times.
\end{proof}

\subsection{Completion of the proof}\label{sec:closeA}

\begin{proof}[Forward implication of Theorem~\ref{thm:heat-characterization}]
Assume \(\mathrm{VD}+\mathrm{DUE}+\mathrm{NLE}+\mathrm S\). The two kernel assumptions at multiplier \(1\) already supply the diagonal and near-diagonal bounds for \(0<t<m_*\). By Lemma~\ref{lem:near-cost} the latter gives the cost condition of Proposition~\ref{prop:quadratic-refinement} with \(T_N=m_*\). We have \(U\ge m_*\), including \(U=m_*=\infty\) in the unbounded case. The resulting \(\mathrm{UR}_2\) holds for every pair and every \(k,n\ge1\). Comparing \eqref{eq:quadratic-bottleneck} with the lower bound for \(A_n\) from \eqref{eq:agg} at any distinct pair gives \(\beta_2\ge2\).

Propositions~\ref{prop:lower} and \ref{prop:upper}, with \(q=2\) and \(T_N=T_D=m_*\), give both bounds in \eqref{eq:hk} for each fixed \(0<t<m_*\). In the bounded case this uses the large-time part of Proposition~\ref{prop:upper} if \(m_*>U/J\). Lemma~\ref{lem:hk-window} extends the bounds to every symmetric time window. Lemma~\ref{lem:temporal-kernel} gives one full-measure set on which they hold for all admissible times. Finally, for \(1<q\le2\) and \(k\ge1\), we have \(k^{-2}\le k^{-q}\), which gives the stated implication from \(\mathrm{UR}_2\).
\end{proof}

\begin{proof}[Converse implication of Theorem~\ref{thm:heat-characterization}]
Let \(\mathrm{UR}_q\) hold for some \(q>1\), and assume \eqref{eq:hk} at one symmetric multiplier \(C_1\ge1\). Proposition~\ref{prop:reverse-vd} gives volume doubling at all radii, and Proposition~\ref{prop:reverse-survival} yields \(\mathrm S\) for every ball of radius \(0<R<\bar R\), using the original bounds for \(C_0=1\). Lemma~\ref{lem:hk-window} and Proposition~\ref{prop:reverse-diagonal} recover the pointwise \(\mathrm{DUE}\), \(\mathrm{NLE}\), and the full \(\mathrm{HK}_W\) on the same kernel. In particular this gives the reverse implication with \(q\in(1,2)\), and the forward implication then recovers \(\mathrm{UR}_2\).
\end{proof}

\begin{proof}[Proof of Proposition~\ref{prop:mean-lifetime}]
Let \(B=B(x,r)\), where \(0<r<D/8\). Integrating \eqref{eq:S-def} from \(0\) to \(\delta_S W(x,r)\) gives the lower bound in \eqref{eq:W-mean-life} for almost every \(z\in\tfrac14B\).

For the upper bound, \(\sup_{a\in M}d(x,a)\ge D/2\) by the triangle inequality, with the evident interpretation if \(D=\infty\). The image of \(a\mapsto d(x,a)\) is connected and contains \(0\), so there is \(a\in M\) with \(d(x,a)=2r\). Set \(G=B(a,r/4)\). Then \(G\cap B=\varnothing\). If \(z\in B\) and \(w\in G\), then \(d(z,w)<4r\) and \(d(x,z),d(x,w)<4r\). Applying \eqref{eq:W} with outer radius \(4r\) gives
\[
 H_W(z,w)\le C_H W(x,r),\qquad C_H=2C_W4^{\beta_2}.
\]
In addition, \(W(z,\bar R)\wedge W(w,\bar R)\ge C_W^{-1} W(x,r)\), by \eqref{eq:W} at radii \(r,\bar R\) if \(D<\infty\), and by the endpoint convention otherwise. Thus \(s_0=(2C_W)^{-1}W(x,r)\) is admissible for \eqref{eq:hk} with \(C_0=1\). Theorem~\ref{thm:heat-characterization} gives \((\mathrm{UR}_2)\). Taking any integer \(n>2C_W C_H C_2\), where \(C_2\) is its refinement constant, gives \(nA_n^{H_W}(z,w)\le C_2 H_W(z,w)/n<s_0\) and therefore \(N_{H_W}(s_0;z,w)\le n\).

Since \(W(z,r)\ge C_W^{-1}W(x,r)=2s_0\), we have \(W^{-1}(z,s_0)<r\). Also \(B(z,r)\subset B(a,4r)\), so \eqref{eq:vd-def} gives \(V_{s_0}(z)\le C_V^4\mu(G)\). The lower bound in \eqref{eq:hk}, integrated over \(G\), implies \(P_{s_0}\mathbf1_G(z)\ge\varepsilon\) for almost every \(z\in B\), where \(\varepsilon=\min\{1/2,h_1e^{-h_2 n}C_V^{-4}\}>0\). By domination of the part semigroup and the sub-Markov property,
\[
 P_{s_0}^B\mathbf1_B(z)\le P_{s_0}\mathbf1_B(z)\le1-P_{s_0}\mathbf1_G(z)\le1-\varepsilon
 \qquad\text{for \(\mu\)-a.e. }z\in B.
\]
The domination is the standard part-form comparison \cite[Chapter~4]{FOT}. By the semigroup identity and positivity, iteration gives \(P_s^B\mathbf1_B\le(1-\varepsilon)^{\lfloor s/s_0\rfloor}\) on \(B\) for every \(s>0\), in the almost-everywhere sense. Using a jointly measurable version, integrate the fixed-time inequalities by Fubini to obtain the upper bound \(s_0/\varepsilon\).
\end{proof}

\section{Geodesic reconstruction and power-law rigidity}\label{sec:reconstruction}

We use the hypotheses of Theorems~\ref{thm:geodesic-reconstruction} and~\ref{thm:power-law} in
Section~\ref{sec:prelim}. Keep \(q,b,C_q,C_A\) as in
Definition~\ref{def:geometric-cost}, with \(q\le b\). Set \(K=2^bC_A\).
For \(x,y,z\in M\), the two-link case of \eqref{eq:agg-general} gives
\[
 H(x,z)\le K\max\{H(x,y),H(y,z)\}.
\]
Write \(D_u=D_u^H\), \(N=N_H\), and \(C_D=C_q^{1/q}\). For a pair
\(p=(x,y)\) we use \(H(p)=H(x,y)\), \(D_u(p)=D_u(x,y)\), and
\(N(t;p)=N(t;x,y)\). We use the bound \eqref{eq:v2-D} with \(C_2=C_D\) and time stability
\eqref{eq:stability}. All comparison constants are uniform in the
variables in the respective statements.

The two assertions in Theorem~\ref{thm:geodesic-reconstruction} are proved separately. Starting
from the counting comparison, the first four steps produce \(d_*\).
The sixth constructs \(\Psi\). The fifth proves the reverse implication
under the radial representation as an independent hypothesis. The only
facts about \(\Psi\) used in that reverse proof are its stated weak scaling
and the integral estimates established below.

\subsection{Step 1. Comparison of chain lengths at a fixed threshold}\label{subsec:fixed-threshold}

For the forward implication of Theorem~\ref{thm:geodesic-reconstruction}, we will only use
\(B_2(T,K_2)\) with \(T\in(0,\infty]\). In particular, the argument in
Steps~1--4 and Step~6 yields the conclusion of Theorem~\ref{thm:geodesic-reconstruction}\textup{(ii)}
under this test alone. We use this observation in the proof of
Theorem~\ref{thm:power-law}.

Fix a cost bound \(U>0\). For pairs of cost at most \(U\), \eqref{eq:v2-D} gives
\[
 uD_u(x,y)\le C_D\bigl(u+U^{1/q}u^{1-1/q}\bigr).
\]
The following choice guarantees that each summand on the right is less
than \(T/2\):

\begin{equation}\label{eq:bc-cut}
 u_U=\min\left\{\frac{T}{2C_D},
       \left(\frac{T}{2C_D U^{1/q}}\right)^{q/(q-1)}\right\}\quad(T<\infty),
 \qquad u_U=\infty\quad(T=\infty).
\end{equation}

\begin{lemma}[Fixed-threshold comparison]\label{lem:Du-compare}
Let \(U>0\), and let \(0<u<u_U\), with \(u_U\) as in \eqref{eq:bc-cut}.
If \(B_L(T,K_L)\) holds for a fixed \(L\ge1\), then for \(0<H(p),H(p')\le U\) and
\(L^{-1}\le H(p)/H(p')\le L\),
\[
 C_D^{-1}(K_L+K_L^{1-1/q})^{-1}D_u(p)
 \le D_u(p')
 \le C_D(K_L+K_L^{1-1/q})D_u(p).
\]
For the factor-two hypothesis use \(L=2\). The resulting constant has
no dependence on \(u,U,T\).
\end{lemma}

\begin{proof}
Put \(m=D_u(p)\), \(t=mu\). By
\eqref{eq:v2-D}, \(t\le C_D(u+U^{1/q}u^{1-1/q})<T\).
The shortest \(u\)-chain for \(p\) is admissible for \(N(t;p)\). Thus
\(n=N(t;p')\le K_Lm\). Every edge of a corresponding \(n\)-step chain for \(p'\)
costs less than \(mu/n\). If the \(i\)-th edge has cost \(h_i<mu/n\), then
\eqref{eq:v2-D} bounds its \(u\)-chain length by
\(C_D(1+(m/n)^{1/q})\). Take chains with these least integer lengths
and concatenate them. Summing over \(i=1,\ldots,n\) gives
\[
 D_u(p')\le C_D\bigl(n+n^{1-1/q}m^{1/q}\bigr)
 \le C_D(K_L+K_L^{1-1/q})D_u(p).
\]
 Reversing \(p,p'\) gives the lower bound with the same constant.
\end{proof}

To use the factor-two test, put \(C_{\mathrm{fix}}=C_D(K_2+K_2^{1-1/q})\). The following extension to the multiplier \(K\) allows for gaps in the set of
realized costs.
\begin{lemma}[Comparison across gaps in the set of cost values]\label{lem:bc-gap}
Choose \(k=1+\lfloor(2KC_q)^{1/q}\rfloor\) and put \(C_{\rm loc}=C_Ak^b\).
If \(U>0\), \(0<u<u_{K^3 C_{\rm loc}U}\), \(0<H(p),H(p')\le U\), and
\(K^{-1}\le H(p)/H(p')\le K\), then \(D_u(p)\asymp D_u(p')\), with
constants depending only on \(C_A,b,C_q,q,K_2\).
\end{lemma}
\begin{proof}
First, for all \(u>0\) and distinct \(x,y\), a \(u\)-chain from \(x\) to \(y\) can be chosen
with all its vertices in \(\{z:H(x,z)\le C_{\rm loc}H(x,y)\}\).
Put \(\eta=(2K)^{-1}\), \(h=H(x,y)\). The choice of \(k\) permits every
positive-cost edge to be replaced by \(k\) edges whose costs are strictly below
\(\eta\) times its cost. Zero-cost edges can be replaced by repeated vertices.
Perform this replacement \(j\) times with \(j\ge1\) large enough that \(\eta^j h<u\).
For a final vertex \(z\), choose nested replacement blocks containing it. Their
left endpoints, followed by \(z\), give vertices \(v_0=x,\ldots,v_j=z\).
The segment from \(v_i\) to \(v_{i+1}\) uses at most \(k\) edges at the
\((i+1)\)-st refinement level, each of cost at most \(\eta^{i+1}h\).
Aggregation thus gives
\[
 H(v_i,v_{i+1})\le C_{\rm loc}\eta^{i+1}h\qquad(0\le i<j).
\]
Starting with \(i=j-1\), one obtains by backward induction
\(H(v_i,z)\le C_{\rm loc}\eta^i h\). Indeed the two-step inequality
compares \(H(v_i,z)\) with \(K\max\{H(v_i,v_{i+1}),H(v_{i+1},z)\}\),
which is bounded by \(KC_{\rm loc}\eta^{i+1}h\le C_{\rm loc}\eta^ih\).
Taking \(i=0\) confines every vertex to the asserted cost sublevel.

Set \(r=\min\{H(p),H(p')\}/K\). The original costs lie in \([r,K^2 r]\).
If \(u\ge r/K\), both counts lie between \(1\) and \(C_D(1+K^{3/q})\).
Assume \(0<u<r/K\). Cover
\[
 I=[r/K,K^3C_{\rm loc} r]
\]
by at most \(J=1+\lceil\log_2(K^4 C_{\rm loc})\rceil\) intervals of ratio at most \(2\).
The counts for realized costs in each nonempty interval lie in
\([m_i,C_{\mathrm{fix}}m_i]\), where \(m_i\) is the smallest such count. The cutoff
in the statement ensures that the fixed-threshold comparison applies throughout \(I\).
Let \(m_-\le m_+\) be the two original counts. If
\(m_+/m_-> C_{\mathrm{fix}}^J8^{J+1}\), the length of
\([\log m_-,\log m_+]\) exceeds \(J\log C_{\mathrm{fix}}+(J+1)\log 8\).
Every realized count for costs in \(I\) has its logarithm in one of the
\(J\) intervals \([\log m_i,\log m_i+\log C_{\mathrm{fix}}]\).
Their total length is at most \(J\log C_{\mathrm{fix}}\), and their complement in
\([\log m_-,\log m_+]\) consists of at most \(J+1\) intervals.
At least one such interval has length greater than \(\log 8\).
Consequently there would be an \(M\ge1\) such that the smaller count is at most
\(M\), the larger is at least \(8M\), and every count with edge-endpoint cost
in \(I\) avoids \((M,8M)\).

Suppose that \(x\) has a point \(y\) with \(r\le H(x,y)\le K^2r\) and
\(D_u(x,y)\le M\). For any \(v\) with \(H(x,v)\le K^2r\), we claim that
\(D_u(x,v)<8M\). Otherwise use a localized \(u\)-chain from \(x\) to \(v\)
as above. Since \(D_u(x,\cdot)\) changes by at most \(1\) at every step, some
vertex \(z\) has \(D_u(x,z)=\lceil3M\rceil\). The triangle inequalities for
\(D_u\) give
\[
 2M\le D_u(y,z)\le 5M,\qquad 3M\le D_u(x,z)\le 4M.
\]
Both endpoint costs are at most \(K^3C_{\rm loc}r\). At least one is at least
\(r/K\), since \(r\le H(x,y)\le K\max\{H(x,z),H(y,z)\}\).
This gives a count in the forbidden interval.

The property of having such a \(y\) propagates along any strict \(u\)-edge
from \(x\) to \(x'\). Fix one original pair \(a,b\) with \(H(a,b)\ge Kr\).
At least one of \(H(x',a),H(x',b)\) is at least \(r\), because otherwise
\(H(a,b)\le K\max\{H(a,x'),H(x',b)\}<Kr\). Along a \(u\)-chain
to that endpoint choose the first vertex \(v'\) of cost at least \(r\)
from \(x'\). The two-step bound gives \(r\le H(x',v')\le Kr\). Applying it
from both centers and using \(H(x,x')<u<r/K\) gives
\(r/K\le H(x,v')\le K^2r\). The previous paragraph gives
\(D_u(x,v')<8M\), so the gap gives \(D_u(x,v')\le M\).
Then \(D_u(x',v')\le1+M<8M\), and the gap at \(H(x',v')\in I\) gives
\(D_u(x',v')\le M\). This proves propagation. Starting with the smaller original
pair, propagate along a \(u\)-chain to one endpoint of the larger pair.
The local conclusion \(D_u(x,v)<8M\) contradicts the larger original count.
Thus the multiplier comparison follows.
\end{proof}

\subsection{Step 2. Comparison across cost scales}

\begin{lemma}[Comparison across scales]\label{lem:bc-cross}\label{lem:cross-scale}
There are constants \(c\in(0,1]\) and \(C\ge1\) depending only on
\(C_A,b,C_q,q,K_2\) such that, for
\[
 0<u\le r=H(p)\le R=H(p')\le L<\infty,\qquad
 0<u<u_{K^4 C_{\rm loc}L},
\]
one has
\[
 c(r/R)^{1/q}\le D_u(p)/D_u(p')\le C(r/R)^{1/b}.
\]
\end{lemma}
\begin{proof}
On a shortest \(u\)-chain for \(p'\), mark successive vertices by the first
exit from the set of costs less than \(r\) from the last mark. Every complete
segment then has endpoint cost in \([r,Kr]\), by the two-step bound.
To apply Lemma~\ref{lem:bc-gap} to that endpoint pair and \(p\), use
\(U=KL\): both costs are at most \(KL\), their ratio lies in \([1,K]\),
and \(u<u_{K^3C_{\rm loc}U}\). Thus each segment requires at least
\(c_0D_u(p)\) steps.
If there are \(j\) complete segments, then \(j\ge1\) because \(R\ge r\).
The last incomplete segment has cost less than \(r\). Applying
the polynomial chain bound to the marked vertices followed by the last endpoint gives
\[
 R\le C_A(j+1)^bKr\le K^2 j^b r.
\]
It follows that \(j\ge K^{-2/b}(R/r)^{1/b}\). The shortest chain
has \(D_u(p')\ge c_0jD_u(p)\) edges. Dividing gives
\(D_u(p)/D_u(p')\le c_0^{-1}K^{2/b}(r/R)^{1/b}\).

For the lower bound, take an \(r\)-chain with at most \(2C_D(R/r)^{1/q}\) steps
using \eqref{eq:v2-D}. An edge of cost below \(u\) needs at most one
\(u\)-step. If its cost is in \([u,r)\), the upper ratio bound just proved
shows that it needs at most \(CD_u(p)\) steps, because the upper ratio
bound there is at most \(C(h/r)^{1/b}\le C\) for an edge of cost \(h\le r\).
In the one-edge case the same estimate is valid with a constant at least
one, since \(D_u(p)\ge1\).
Concatenating gives \(D_u(p')\le 2CC_D(R/r)^{1/q}D_u(p)\).
After division this is the lower ratio bound.
\end{proof}

\subsection{Step 3. A reference pair and the normalized metrics}

Fix a pair \(p_0=(o,o')\) with \(h_0=H(p_0)>0\), and put
\(d_u(x,y)=D_u(x,y)/D_u(p_0)\).

\begin{lemma}[The normalization is a metric]\label{lem:du-metric}
For every \(u>0\), \(d_u\) is a metric. Moreover
\[
 D_u(p_0)\ge \bigl(h_0/(C_Au)\bigr)^{1/b}.
\]
For \(L\ge h_0\), \(0<u\le h_0\) and \(u<u_{K^4C_{\rm loc}L}\),
the bounds below hold for all \(x,y\) with \(H(x,y)\le L\).
\end{lemma}

\begin{proof}
The numerator is an everywhere finite metric:
a finite \(u\)-chain exists by \eqref{eq:v2-D}, a chain can be reversed
by symmetry of \(H\), and \(D_u(x,y)\ge1\) for \(x\ne y\).
Concatenating an \(x\)-to-\(z\) chain and a \(z\)-to-\(y\) chain gives
the triangle inequality. For a shortest
\(m\)-edge \(u\)-chain joining the reference pair, the polynomial chain bound gives
\(h_0\le C_A m^b u\). Rearranging proves the denominator bound.
For \(L\ge h_0\), \(0<u\le h_0\), \(0<u<u_{K^4C_{\rm loc}L}\), Lemma
\ref{lem:bc-cross} gives
\begin{align}
 c(h/h_0)^{1/q}&\le d_u(x,y)\le C(h/h_0)^{1/b} &&(u\le h\le h_0),\\
 C^{-1}(h/h_0)^{1/b}&\le d_u(x,y)\le c^{-1}(h/h_0)^{1/q}
     &&(h_0\le h\le L),
\end{align}
where \(h=H(x,y)\). If \(0\le h<u\), then
\(d_u(x,y)\le (C_Au/h_0)^{1/b}\). In particular, for \(h\le h_0\),
\(d_u(x,y)\le C'( (h+u)/h_0)^{1/b}\) on the indicated range.
\end{proof}

\subsection{Step 4. Convergence on compact sets and geodesicity}

On each compact set \(Q\), the cost is bounded on \(Q\times Q\). For every
\(v\in Q\), the fixed-center topology assumption gives a neighborhood of \(v\)
on which \(H(v,\cdot)<1\). A finite subcover and the two-step inequality first
bound \(H(o,\cdot)\) on \(Q\), and a second application bounds \(H\) on
\(Q\times Q\). Also \(H(x,y)\to0\) uniformly for \(x,y\in Q\) as \(d(x,y)\to0\).
Otherwise compactness would yield \(x_j,y_j\to v\) with costs bounded uniformly
away from zero, whereas \(H(x_j,y_j)\le K\max\{H(x_j,v),H(v,y_j)\}\to0\).

We give the compactness argument for the normalized chain distances.
Choose a countable dense set \(E\subset M\), and start with any sequence
of positive thresholds decreasing to zero. For each pair in \(E\times E\),
the preceding bounds give a bounded sequence once the threshold is
sufficiently small for that particular pair. A diagonal selection over
this countable set yields thresholds \(u_j\downarrow0\) such that
\(d_{u_j}\) converges on \(E\times E\).

Let \(Q\subset M\) be compact. Local compactness gives a compact set
\(Q'\) containing an open neighborhood of \(Q\): cover \(Q\) by finitely
many relatively compact open neighborhoods and take the union of their
closures. For a given \(\epsilon>0\), first choose \(h_\epsilon>0\)
less than \(h_0/2\) so that
\(C'(2h_\epsilon/h_0)^{1/b}<\epsilon\).
The uniform small-cost estimate on \(Q'\times Q'\) implies that there
is a \(\delta>0\) such that \(d(v,w)<\delta\) there gives
\(H(v,w)<h_\epsilon\).
Choose a finite \(\delta\)-net for \(Q\) with net points in \(E\cap Q'\).
This can be done by taking a finite subcover of \(Q\) by the
\(\delta\)-balls around the dense set in the open neighborhood.
For every \(v\in Q\) choose a corresponding net point \(a(v)\).
For sufficiently large \(j\), all the above bounds apply with
\(u_j<h_\epsilon\), and \(d_{u_j}(v,a(v))<\epsilon\) uniformly in
\(v\in Q\). The triangle inequality gives
\[
 |d_{u_j}(v,w)-d_{u_j}(a(v),a(w))|
     \le d_{u_j}(v,a(v))+d_{u_j}(w,a(w))<2\epsilon .
\]
The values at the finitely many net pairs are Cauchy. Comparing two
indices by the displayed bound and then sending \(\epsilon\downarrow0\)
gives a uniform Cauchy sequence on \(Q\times Q\). Thus the limit exists
on all pairs and convergence is uniform on each compact square.

Denote the limit by \(d_*\). It is a metric since the triangle and symmetry
inequalities pass to the limit, and the lower bounds give positivity off the
diagonal. If \(H(x,y_j)\to0\), the upper bound for costs below \(h_0\) gives
\(d_*(x,y_j)\to0\). Conversely, for any \(\epsilon>0\),
the lower bounds show that \(H(x,y)\ge\epsilon\) implies
\[
 d_*(x,y)\ge c'
   \min\{(\epsilon/h_0)^{1/q},(\epsilon/h_0)^{1/b}\}>0 ,
\]
with \(c'>0\) independent of the pair. Thus \(d_*(x,y_j)\to0\) forces
\(H(x,y_j)\to0\). By the topology assumption the metric topologies agree. They also show that if \(d_*(x,y)\le M\), then
\[
 H(x,y)\le h_0\max\{1,(CM)^b\}.
\]
Thus closed \(d_*\)-balls are compact by compactness of the cost sublevel
closures. In particular \(d_*\) is complete and \(d_*(o,o')=1\).

For distinct \(x,y\), choose \(M>d_*(x,y)\) so that \(d_{u_j}(x,y)<M\) for
all sufficiently large \(j\). Choose
\(L_1>\max\{H(x,y),h_0,h_0(CM)^b\}\). A shortest \(u_j\)-chain cannot have
a first vertex \(z\) of cost \(H(x,z)\ge L_1\) for large \(j\). Such a vertex
would satisfy \(H(x,z)\le KL_1\), hence \(d_{u_j}(x,z)>M\) by the lower
bound at \(L=KL_1\) for
\(u_j<\min\{h_0,L_1,u_{K^5C_{\rm loc}L_1}\}\). This contradicts the upper
bound \(M\) on the distance along the entire shortest chain. Its midpoint
vertex is therefore in a common relatively compact set. Take a subsequence
with midpoint vertices \(z_j\) converging to \(z\). Write \(n_j=D_{u_j}(x,y)\) and choose the vertex at index
\(\lfloor n_j/2\rfloor\). Every subchain of a shortest chain is shortest,
since replacing a subchain by a shorter one would shorten the original
chain. Therefore, with \(m_j=D_{u_j}(p_0)\),
\[
 d_{u_j}(x,z_j)=\lfloor n_j/2\rfloor/m_j,qquad
 d_{u_j}(z_j,y)=\lceil n_j/2\rceil/m_j .
\]
Each value differs from \(d_{u_j}(x,y)/2\) by at most \(1/(2m_j)\).
We have \(m_j\to\infty\). Apply uniform convergence on \(Q\times Q\),
where \(Q=\{x,y\}\cup\overline{\{w:H(x,w)\le L_1\}}\) is compact, to obtain
\(d_{u_j}(x,z_j)-d_*(x,z_j)\to0\) and
\(d_{u_j}(z_j,y)-d_*(z_j,y)\to0\). Since \(z_j\to z\) in the original
topology and the two metric topologies agree, both limits are
\(d_*(x,y)/2\). Thus \(z\) is an exact midpoint.
As in \cite[proof of Proposition~A.1]{KM20}, set \(D=d_*(x,y)\). Recursively inserting exact midpoints yields points
\(z_{k,m}\) at the dyadic parameters \(kD/2^m\), consistent as \(m\)
increases, for \(0\le k\le2^m\). Consecutive points are at distance
\(D/2^m\). If \(i<j\), the triangle inequality gives
\(d_*(z_{i,m},z_{j,m})\le(j-i)D/2^m\). The same inequality along the
path from \(x\) to \(z_{i,m}\), then to \(z_{j,m}\), then to \(y\), gives
\[
 D\le iD/2^m+d_*(z_{i,m},z_{j,m})+(2^m-j)D/2^m.
\]
Rearranging gives the reverse inequality. The map on the dyadic
parameters is therefore an isometry, and completeness extends it
to the closed interval \([0,D]\). This proves geodesicity.

\subsection{Step 5. The reverse implication and comparison at all times}

\begin{lemma}[Reverse implication and all-time comparison]\label{lem:B-reverse}
Suppose condition (ii) of Theorem~\ref{thm:geodesic-reconstruction} holds. Then
the count formula \eqref{eq:bc-rate} holds for all \(x\ne y\) and \(t>0\).
In particular, the comparison in condition (i) holds for every \(L\ge1\)
and \(t>0\). The geodesic metric is unique up to bi-Lipschitz equivalence.
\end{lemma}

\begin{proof}
Suppose that the radial representation in Theorem~\ref{thm:geodesic-reconstruction} holds, and put
\(D=d_*(x,y)>0\). Any \(n\)-step chain has an edge of \(d_*\)-length at least \(D/n\),
while a geodesic can be divided into \(n\) such edges. Thus for all \(n\ge1\),
\begin{equation}\label{eq:bc-bottleneck}
 A_n^H(x,y)\asymp\Psi(D/n)\asymp\Psi(R/n),\qquad R=\Psi^{-1}(H(x,y))\asymp D.
\end{equation}
The last comparison follows from \eqref{eq:bc-scale}. Use Lemma~\ref{lem:F} below for the integral comparisons. They only require the weak scaling of \(\Psi\), which is assumed in this implication.
Since \(F(s)\asymp\Psi(s)/s\), multiplying the bottleneck bound by \(n\)
in \eqref{eq:bc-bottleneck} gives constants \(0<c_2\le C_2'\) with
\(c_2 RF(R/n)\le nA_n^H\le C_2' RF(R/n)\). If \(nA_n^H<t\), then \(F(R/n)<t/(c_2R)\), so
\(n>R/F^{-1}(t/(c_2R))\). Conversely, if
\(n>R/F^{-1}(t/(C_2'R))\), the upper bound on \(nA_n^H\) implies
\(nA_n^H<t\). In particular,
\[
 \max\{1,R/F^{-1}(t/(c_2R))\}\le N_H(t;x,y)
 \le 1+\left\lfloor R/F^{-1}(t/(C_2'R))\right\rfloor .
\]
For \(1\le v'/v\le L\), the scaling of \(F\) gives
\(1\le F^{-1}(v')/F^{-1}(v)\le(C_\Psi L)^{1/(q-1)}\).
This removes the fixed factors \(c_2,C_2'\) from the two arguments.
Since \(\max\{1,s\}\asymp 1+s\) for \(s>0\), we obtain
\eqref{eq:bc-rate} without excluding a threshold below \(1\). If two costs have ratio in
\([L^{-1},L]\), the corresponding radii have bounded ratio by
\eqref{eq:bc-scale}; the same is then true of the two values of
\(F^{-1}(t/R)\) for every \(t>0\). This proves the converse implication.

To prove uniqueness up to bi-Lipschitz equivalence, normalize each of two
geodesic metrics by its distance on a fixed reference pair and absorb the
rescaling into its function \(\Psi_i\). By \eqref{eq:bc-bottleneck} on that pair,
\(\Psi_1(1/n)\asymp\Psi_2(1/n)\) for every integer \(n\ge1\). Monotonicity and
weak scaling extend this to \(0<s\le1\). For any pair take an integer
\(n\ge\max\{1,d_1(x,y),d_2(x,y)\}\). The two bottleneck estimates and the
comparison at \(s=d_2(x,y)/n\) yield
\(\Psi_1(d_1(x,y)/n)\asymp\Psi_1(d_2(x,y)/n)\).
The lower scaling bound gives \(d_1(x,y)\asymp d_2(x,y)\) with uniform
constants. This proves uniqueness among the radial representations.
\end{proof}

\subsection{Step 6. Construction of \texorpdfstring{\(\Psi\) and \(F\)}{Psi and F}}

The two-sided ratio estimate of Lemma~\ref{lem:bc-cross} passes to the limit
for every pair of positive costs \(r\le R<\infty\). To turn this estimate
into a continuous scale, let \(S=\sup_{x,y}H(x,y)\) and put
\[
 J(r)=\sup_{0<H(x,y)\le r}d_*(x,y)\qquad(0<r\le S,\ r<\infty).
\]

\begin{lemma}[Reference pairs for the cost envelope]\label{lem:J}
For every \(0<r\le S=\sup H\), \(r<\infty\), there is a pair
\(p_r\) with \(r/K\le H(p_r)\le r\) and \(J(r)\asymp d_*(p_r)\).
\end{lemma}

\begin{proof}
For each such \(r\), a realized cost \(h_r\in[r/K,r]\) is obtained by taking a
pair with cost greater than \(r/K\) and following a chain of edge costs
less than \(r/K\) to its first vertex of endpoint cost at least \(r/K\)
from the starting point. The two-step bound places that cost below \(r\).
The limiting ratio estimate shows that \(J(r)\) is comparable to the
\(d_*\)-distance of this pair: costs at most \(h_r\) are bounded using
the upper ratio estimate, and costs in \((h_r,r]\) using the lower ratio
estimate and \(r/h_r\le K\).
\end{proof}

\begin{lemma}[Scaling of the cost envelope]\label{lem:J-order}
After the extension \(J(r)=J(S)(r/S)^{1/b}\) for \(r>S\) if \(S<\infty\),
there are constants \(c_1,C_1>0\) such that
\(c_1(s/r)^{1/q}\le J(s)/J(r)\le C_1(s/r)^{1/b}\) for \(0<s\le r<\infty\).
\end{lemma}

\begin{proof}
Write \(h_s=H(p_s)\) and \(h_r=H(p_r)\) for the reference costs in
Lemma~\ref{lem:J}. If \(h_s\le h_r\), their cost ratio satisfies
\(s/(Kr)\le h_s/h_r\le Ks/r\). Apply the limiting form of
Lemma~\ref{lem:bc-cross} and use \(J(s)\asymp d_*(p_s)\) and
\(J(r)\asymp d_*(p_r)\). Absorbing powers of \(K\) gives
\begin{equation}\label{eq:bc-J}
 c_1(s/r)^{1/q}\le J(s)/J(r)\le C_1(s/r)^{1/b}\qquad(0<s\le r\le S).
\end{equation}
If the reference costs occur in reverse order then \(s/r\ge1/K\).
In this case their ratio is bounded by \(K\) and the pairwise comparison
in either order gives fixed positive lower and upper bounds. These imply
\eqref{eq:bc-J} after adjusting the constants by powers of \(K\).
When \(S<\infty\), define \(J(r)=J(S)(r/S)^{1/b}\) for \(r>S\).
If \(0<s\le S<r\), split \(J(s)/J(r)\) at \(S\). For the lower
bound the product contains
\((s/S)^{1/q}(S/r)^{1/b}\ge(s/r)^{1/q}\), since \(q\le b\).
For the upper bound the product has exactly the exponent \(1/b\).
When \(S<s\le r\), both arguments are in the power extension.
This proves \eqref{eq:bc-J} for every \(0<s\le r<\infty\).
\end{proof}

\begin{lemma}[Integral of the cost envelope]\label{lem:G}
Set \(G(0)=0\) and \(G(r)=\int_0^rJ(v)\,dv/v\) for \(r>0\).
Then \(G\asymp J\) on \((0,\infty)\), \(G\) is an increasing homeomorphism
of \([0,\infty)\), and its weak exponents are \(1/b,1/q\).
\end{lemma}

\begin{proof}
This gives a concrete construction of the scale. The function \(J\)
is nondecreasing, finite and positive on \((0,\infty)\). It need not
be continuous. Set \(G(0)=0\) and
\[
 G(r)=\int_0^rJ(v)\,\frac{dv}{v}\qquad(r>0).
\]
The upper bound in \eqref{eq:bc-J}, with \(s=v\), is integrable at zero:
\(\int_0^r(v/r)^{1/b}\,dv/v=b\). For the lower bound integrate
\((v/r)^{1/q}\) only on \((r/2,r)\). It follows that
\[
 c_1q(1-2^{-1/q})J(r)\le G(r)\le C_1 b J(r).
\]
For \(a\ge1\), apply \eqref{eq:bc-J} to \(v\) and \(av\) to obtain
\[
 C_1^{-1}a^{1/b}J(v)\le J(av)\le c_1^{-1}a^{1/q}J(v)
 \qquad(v>0).
\]
Changing variables in the integral therefore gives the same inequalities
for \(G(ar)\) in terms of \(G(r)\) for every \(r>0\).
The integral is continuous on \((0,\infty)\), and it is strictly
increasing since \(J\) is positive there. Comparing its values with a
fixed \(G(r_0)>0\) by these weak scaling inequalities proves
\(G(r)\to0\) as \(r\downarrow0\) and \(G(r)\to\infty\) as \(r\to\infty\).
\end{proof}

\begin{lemma}[Radial reconstruction]\label{lem:H-Psi}
With \(\Psi=G^{-1}\), the bounds \eqref{eq:bc-scale} hold and
\(H(x,y)\asymp\Psi(d_*(x,y))\) for all \(x,y\).
\end{lemma}

\begin{proof}
We now set \(\Psi(r)=G^{-1}(r)\) for \(r\ge0\). Inversion gives
\eqref{eq:bc-scale}. Indeed, for \(a\ge1\), taking
\(v=\Psi(as)/\Psi(s)\ge1\) in the scaling bounds for \(G\) gives
\(c v^{1/b}\le a\le C v^{1/q}\), hence \((a/C)^q\le v\le(a/c)^b\).
For every pair \(p=(x,y)\) with \(H(p)>0\), the limiting ratio estimate for
costs below \(H(p)\) gives \(J(H(p))\asymp d_*(x,y)\), whence
\(G(H(p))\asymp d_*(x,y)\). The scaling of \(\Psi\) allows its argument to be multiplied by a factor with a uniform positive lower bound
and a finite upper bound at the cost of a fixed constant. Apply this with
arguments \(G(H(p))\) and \(d_*(p)\). Since
\(\Psi(G(H(p)))=H(p)\), this proves the desired radial comparison.
The formula also holds on the diagonal, where both sides vanish.
\end{proof}

\begin{lemma}[Properties of the integrated radial scale]\label{lem:F}
For \(\Psi\) with the weak exponents \(1<q\le b\) in
\eqref{eq:bc-scale}, let \(F(0)=0\) and \(F(s)=\int_0^s\Psi(v)v^{-2}\,dv\)
for \(s>0\). Then \(F(s)\asymp \Psi(s)/s\). The map \(F\) is an increasing
homeomorphism of \([0,\infty)\), with weak exponents \(q-1,b-1\). Its inverse
has weak exponents \(1/(b-1),1/(q-1)\).
\end{lemma}

\begin{proof}
Integrating that
weak scaling on \((0,s)\) gives
\[
 \frac{1-2^{-(b-1)}}{C_\Psi(b-1)}\frac{\Psi(s)}s
 \le F(s)\le \frac{C_\Psi}{q-1}\frac{\Psi(s)}s
 \qquad(s>0).
\]
Indeed, for \(0<v\le s\) the weak scaling bounds yield
\[
 C_\Psi^{-1}(v/s)^b\Psi(s)\le\Psi(v)\le
 C_\Psi(v/s)^q\Psi(s).
\]
Integrating the upper bound over \((0,s)\) and the lower bound over
\((s/2,s)\) gives the two displayed constants.
For \(a\ge1\) the change of variables \(v=aw\) gives
\[
 F(as)=a^{-1}\int_0^s \Psi(aw)w^{-2}\,dw,
\]
so \(C_\Psi^{-1}a^{q-1}\le F(as)/F(s)\le C_\Psi a^{b-1}\)
for \(s>0\). The integral is continuous and strictly increasing, and
the positive lower exponent \(q-1\) gives both endpoint limits.
Thus this integral constructs the homeomorphism \(F\) explicitly.
For the inverse, put \(a=F^{-1}(Lv)/F^{-1}(v)\ge1\) for \(L\ge1\),
\(v>0\). From \(C_\Psi^{-1}a^{q-1}\le L\le C_\Psi a^{b-1}\) one obtains
\[
 (L/C_\Psi)^{1/(b-1)}
 \le F^{-1}(Lv)/F^{-1}(v)
 \le (C_\Psi L)^{1/(q-1)}.
\]
\end{proof}

The proof of the forward implication is complete:
Steps 1--4 give the metric and the preceding lemmas give its radial
scale. Lemma~\ref{lem:B-reverse} then yields the count formula and the
all-time comparison, including when the hypothesis was restricted to
a finite \(T>0\).

\begin{corollary}[Fine chains and short-time data]\label{cor:bc-data}
Under the radial representation, for \(x\ne y\) and \(u>0\),
\[
 D_u^H(x,y)\asymp 1+\frac{d_*(x,y)}{\Psi^{-1}(u)}.
\]
If \(0<u\le H(x,y)\), the right-hand side is comparable to
\(\Psi^{-1}(H(x,y))/\Psi^{-1}(u)\).
For \(T_{\rm obs}\in(0,\infty]\) and \(\inf\varnothing=\infty\), put
\[
 B_n^{\rm obs}(p)=\inf\{0<t<T_{\rm obs}:N_H(t;p)\le n\}.
\]
Normalize \(d_*(p_0)=1\), put \(h_0=H(p_0)>0\), and take any integer
\(n>(C_qh_0/T_{\rm obs})^{1/(q-1)}\) if \(T_{\rm obs}<\infty\), or any \(n\ge1\)
if \(T_{\rm obs}=\infty\). Then
\[
 \Psi(1/n)\asymp B_n^{\rm obs}(p_0)/n,\qquad F(1/n)\asymp B_n^{\rm obs}(p_0).
\]
\end{corollary}
\begin{proof}
Every strict \(u\)-edge has \(d_*\)-length at most a fixed multiple of
\(\Psi^{-1}(u)\); every edge strictly shorter than a sufficiently small
fixed multiple of that radius has cost below \(u\). The lower bound
follows by summing edge lengths. For the upper bound divide a geodesic
into an integer number of equal pieces strictly greater than its length
divided by the smaller radius. For the data statement,
\(N_H(t;p)\le n\) if and only if \(B_n(p)<t\), with
\(B_n(p)=\min_{1\le j\le n}jA_j^H(p)\). In the indicated integer range
\(B_n(p_0)\le C_qh_0 n^{1-q}<T_{\rm obs}\), so \(B_n^{\rm obs}(p_0)=B_n(p_0)\).
Refinement also gives \(nA_n^H\le 2^q C_q B_n\): for \(j\le n\),
put \(k=\lfloor n/j\rfloor\), so \(A_n^H\le C_q k^{-q}A_j^H\) and
\(n/(kj)<2\). Minimize over \(j\). Use \eqref{eq:bc-bottleneck} and the
comparison for \(F\).
\end{proof}

\begin{remark}
The sequence \(B_n^{\rm obs}(p_0)/n\) is strictly decreasing once finite:
the numerator is nonincreasing and strictly positive, whereas the denominator
increases. This gives a second construction, which uses the observed
counts at a single reference pair. Take an integer \(n_0\) in the
admissible range of Corollary~\ref{cor:bc-data}, and on each
\([1/(n+1),1/n]\), \(n\ge n_0\), interpolate linearly between
\(B_{n+1}^{\rm obs}(p_0)/(n+1)\) and \(B_n^{\rm obs}(p_0)/n\).
Since \(\Psi(1/n)/\Psi(1/(n+1))\le C_\Psi2^b\),
the interpolant \(\widehat\Psi\) is comparable to \(\Psi\) on
\((0,1/n_0]\). Its value at zero is zero by the estimate
\(B_n^{\rm obs}(p_0)/n\le C_qh_0n^{-q}\).
For \(0<s\le1/n_0\) define
\(\widehat F(s)=\int_0^s\widehat\Psi(v)v^{-2}\,dv\) and set
\(\widehat F(0)=0\). Comparison of the two integrands shows
\(\widehat F(s)\asymp F(s)\) throughout this range.
For any fixed pair \(p\), the same threshold and bottleneck estimates give
\[
 \liminf_{n\to\infty} n\widehat\Psi^{-1}(B_n^{\rm obs}(p)/n)\asymp d_*(p).
\]
Only large \(n\) enter this formula, so the inverse is evaluated in its
local range. The one-step observation determines \(H\wedge T_{\rm obs}\)
exactly. Conversely all counts at \(t<T_{\rm obs}<\infty\) depend only on
\(H\wedge T_{\rm obs}\), since every admissible edge has cost below \(t/n\).
\end{remark}

\par\medskip\noindent\textbf{Application of the reconstructed scale to the heat kernel.}\label{sec:bc-transfer}

The ball comparisons below have the form of \cite[Proposition~4.2]{GHHlower},
with \(\Psi\) in place of a prescribed power.

\begin{proposition}\label{prop:bc-transfer}
Let \(W\) satisfy Definition~\ref{ass:heat} with constant \(C_W\) and same-center weak scaling exponents
\(0<\beta_1\le\beta_2<\infty\). Set \(H=H_W\) and assume the radial
representation of Theorem~\ref{thm:geodesic-reconstruction}. Then for some \(K_0\ge1\),
\(K_0^{-1}\Psi(d_*(x,y))\le W(x,d(x,y))\le K_0\Psi(d_*(x,y))\).
Writing \(r_t(x)=W^{-1}(x,t)\), for all \(x\in M\) and \(s,r>0\),
\begin{align*}
 B_d(x,r_{\Psi(s)/K_0}(x))&\subset B_*(x,s)
       \subset B_d(x,r_{K_0\Psi(s)}(x)),\\
 B_*(x,\Psi^{-1}(W(x,r)/K_0))&\subset B_d(x,r)
       \subset B_*(x,\Psi^{-1}(K_0W(x,r))).
\end{align*}
Volume doubling on all radii transfers in either direction. Under either
doubling condition,
\[
 V_d(x,r_t(x))\asymp V_*(x,\Psi^{-1}(t))\qquad(x\in M,\ t>0).
\]
Under the same doubling assumption, suppose a heat kernel satisfies two-sided bounds
with rate \(N_H(t;x,y)\) on a prescribed time range \(I(x,y)\subset(0,\infty)\).
On those same triples the kernel has bounds
\[
 \frac{c\,e^{-C\mathcal R(d_*(x,y),t)}}{V_*(x,\Psi^{-1}(t))}
 \le p_t(x,y)\le
 \frac{C'\,e^{-c'\mathcal R(d_*(x,y),t)}}{V_*(x,\Psi^{-1}(t))}
 \qquad(t\in I(x,y))
\]
for the same almost-everywhere quantifier as in \eqref{eq:hk}. Here
\(\mathcal R(0,t)=0\) and
\(\mathcal R(D,t)=D/F^{-1}(t/D)\) for \(D>0\).
Conversely, these bounds imply the original chain bounds on the same triples.
\end{proposition}
\begin{proof}
By \eqref{eq:HW-point}, the radial comparison for \(H_W\) gives the
comparison with \(W(x,d(x,y))\), and monotonicity gives the inclusions.

The ratio of the largest to the smallest original-metric radius needed to
compare \(V_*(x,2s)\) and \(V_*(x,s)\) is at most
\((C_W K_0^2 C_\Psi2^b)^{1/\beta_1}\). This follows from the upper
scaling of \(\Psi\) and the lower scaling of \(W\) at center \(x\).
In the converse direction the analogous ratio is at most
\((C_\Psi K_0^2 C_W 2^{\beta_2})^{1/q}\).
Raise the ratio to the next power of two and apply doubling the
corresponding number of times. This transfers doubling and finiteness
of balls. At \(s=\Psi^{-1}(t)\) the comparable-volume conclusion follows
from the inclusions and the same argument with factor \(K_0\).
In \eqref{eq:bc-rate}, \(R\asymp d_*(x,y)\), and the weak scaling of
\(F^{-1}\) permits replacing \(R\) by \(d_*(x,y)\).
Absorb the constant term in the rate into the prefactors.
\end{proof}

\begin{remark}
For all \(D\ge0\) and \(t>0\) the radial variational expression obeys
\[
 \sup_{s>0}\left(\frac Ds-\frac{t}{\Psi(s)}\right)\asymp\mathcal R(D,t).
\]
Both sides equal zero for \(D=0\). For \(D>0\) put \(a=F^{-1}(t/D)\).
Choose \(0<c_0<1<C_0\) so that \(\Psi(s)/s\le F(a)\) for
\(0<s<c_0a\), and \(\Psi(C_0a)/(C_0a)\ge2F(a)\). Such fixed choices
exist by \(F\asymp\Psi(s)/s\) and the lower exponent \(q-1>0\) of \(F\).
The positive part of the displayed variational expression is bounded by
\(D/(c_0a)\), and testing at \(s=C_0a\) gives \(D/(2C_0a)\).
\end{remark}

\subsection{Rigidity of a profile in one ratio}\label{sec:rigidity}

\subsubsection{Step 1. Aligning the observation times}

Assume condition (i) of Theorem~\ref{thm:power-law}. Let \(p,p'\) be two pairs
with positive costs \(h,h'\) whose ratio belongs to \([1/2,2]\).
Interchanging the pairs if needed, take \(h\ge h'\).
For \(0<t<T\), set \(t'=t h'/h\), so \(t/2\le t'\le t<T\).
Since \(h/t=h'/t'\), condition (i) gives \(N(t;p)\asymp N(t';p')\).
By monotonicity and \eqref{eq:stability},
\[
 N(t;p')\le N(t';p')\le 2 C_q^{1/(q-1)}2^{1/(q-1)} N(t;p').
\]
This is the required factor-two comparison on \(0<t<T\).
The forward proof of Theorem~\ref{thm:geodesic-reconstruction}, which uses only this twofold comparison (see Section~\ref{subsec:fixed-threshold}), gives the radial representation.

\subsubsection{Step 2. The radial model and the threshold records}

Let \(\widetilde H(x,y)=\Psi(d_*(x,y))\) and take \(C_H\ge1\) with
\(C_H^{-1}\widetilde H\le H\le C_H\widetilde H\). For \(T'=T/C_H\), \(0<t<T'\), and \(x\ne y\),
the time \(t_H=tH(x,y)/\widetilde H(x,y)\) is in \((0,T)\).
Direct comparison of admissible chains gives
\[
 N_H(C_Ht;x,y)\le N_{\widetilde H}(t;x,y)\le N_H(t/C_H;x,y).
\]
Using \eqref{eq:stability} for times with ratio at most \(C_H^2\), we obtain
\begin{equation}\label{eq:bc-profile-J}
 N_{\widetilde H}(t;x,y)\asymp 1+\varphi(\widetilde H(x,y)/t)\qquad(0<t<T').
\end{equation}

If \(D=d_*(x,y)>0\), geodesic subdivision and the triangle inequality give the
exact identity \(A_n^{\widetilde H}(x,y)=\Psi(D/n)\). For a realized distance \(D>0\), define
\[
 b_n(D)=\frac{\min_{1\le j\le n}j\Psi(D/j)}{\Psi(D)},\qquad
 M_D(a)=N_{\widetilde H}(a\Psi(D);x,y)\quad(a>0).
\]
The exact identity makes \(M_D\) independent of the chosen pair. The scaling
\eqref{eq:bc-scale} gives
\begin{equation}\label{eq:bc-bn}
 C_\Psi^{-1}\frac{n\Psi(D/n)}{\Psi(D)}
 \le b_n(D)\le\frac{n\Psi(D/n)}{\Psi(D)}
 \le C_\Psi n^{1-q}.
\end{equation}
To verify the lower bound, for \(1\le j\le n\) use weak scaling
between \(D/n\) and \(D/j\) to get
\[
 j\Psi(D/j)\ge C_\Psi^{-1}(n/j)^{q-1}n\Psi(D/n)
             \ge C_\Psi^{-1}n\Psi(D/n).
\]
Take the minimum over \(j\). The upper bound uses \(j=n\) and
the lower scaling exponent between \(D/n\) and \(D\).
Furthermore, for any integer \(L\ge1\),
\begin{equation}\label{eq:bc-bn-dilate}
 C_\Psi^{-2}L^{1-b}b_n(D)\le b_{Ln}(D)\le b_n(D).
\end{equation}
Indeed the upper bound is monotonicity of the record. For the lower bound,
first use \eqref{eq:bc-bn} at \(Ln\) and then the upper weak scaling
exponent between \(D/(Ln)\) and \(D/n\). This yields
\[
 b_{Ln}(D)\ge
 C_\Psi^{-2}L^{1-b}\frac{n\Psi(D/n)}{\Psi(D)}
 \ge C_\Psi^{-2}L^{1-b}b_n(D).
\]

\subsubsection{Step 3. Separating the scale from the reference distance}

Choose a realized \(D_0>0\) with \(\Psi(D_0)<T'\), using a geodesic segment
and continuity at zero. For any realized \(D>0\) the functions \(M_D,M_{D_0}\)
are comparable, with a fixed multiplier \(L\ge1\) chosen integer, whenever
\[
 0<a<A(D):=T'/\max\{\Psi(D),\Psi(D_0)\}.
\]
This follows from \eqref{eq:bc-profile-J} since both profiles have argument
\(1/a\). If \(T'<\infty\), require an integer
\(n>(C_\Psi/A(D))^{1/(q-1)}\); when \(T'=\infty\), take any integer \(n\ge1\).
Then both normalized thresholds are smaller than \(A(D)\) by
\eqref{eq:bc-bn}. The same strict inequality holds without any restriction
beyond \(n\ge1\) if \(0<D\le D_0\), since in that case \(A(D)>1\) and \(b_n\le1\).
The record test reads
\(M_D(a)\le n\) if and only if \(a>b_n(D)\).
For \(b_n(D_0)<a<A(D)\), the common window gives \(M_D(a)\le Ln\).
Letting \(a\downarrow b_n(D_0)\) gives \(b_{Ln}(D)\le b_n(D_0)\).
Here the strict threshold only yields \(b_{Ln}(D)<a\) for each \(a\)
in the open interval. The nonstrict inequality at its left endpoint
follows by taking the infimum over those \(a\).
Exchanging \(D,D_0\) gives \(b_{Ln}(D_0)\le b_n(D)\) by the same argument.
Combining both inequalities with \eqref{eq:bc-bn-dilate} gives
\[
 C_\Psi^{-2}L^{1-b}b_n(D_0)\le b_n(D)
       \le C_\Psi^2 L^{b-1} b_n(D_0).
\]
Dividing out \(n\) by \eqref{eq:bc-bn} now yields
\begin{equation}\label{eq:bc-separate}
 \frac{\Psi(D/n)}{\Psi(D)}\asymp f(n),\qquad
 f(n)=\frac{\Psi(D_0/n)}{\Psi(D_0)},
\end{equation}
on the specified ranges with constants independent of \(D,n\).

\subsubsection{Step 4. Determination of the exponent by a dyadic argument}

For integers \(m,n\ge1\), the distance \(D_0/m\) is realized on the chosen
geodesic. It lies at most \(D_0\), so \eqref{eq:bc-separate} holds there
for every integer \(n\ge1\). Multiplying by \(f(m)\) gives
\[
 f(mn)
 =\frac{\Psi((D_0/m)/n)}{\Psi(D_0/m)}
       \frac{\Psi(D_0/m)}{\Psi(D_0)}
 \asymp f(n)f(m).
\]
The comparison constants are independent of \(m,n\).
Also \(f\) is nonincreasing and
\(C_\Psi^{-1}n^{-b}\le f(n)\le C_\Psi n^{-q}\).
Let \(u_j=\log f(2^j)\) for \(j\ge0\). For some \(E<\infty\),
\(|u_{j+k}-u_j-u_k|\le E\) for \(j,k\ge0\).
We use the dyadic stability argument of \cite{Hyers1941}. For fixed \(j\ge0\), apply the almost additive estimate with both indices
equal to \(2^m j\). This gives
\[
 |2^{-m-1}u_{2^{m+1}j}-2^{-m}u_{2^m j}|\le 2^{-m-1}E .
\]
The right side is summable for \(m\ge0\). Thus
\(\ell_j=\lim_{m\to\infty}2^{-m}u_{2^m j}\) exists and telescoping from \(m=0\)
gives \(|\ell_j-u_j|\le E\). Dividing the almost additive inequality with indices
\(2^m j,2^m k\) by \(2^m\) and taking the limit gives
\(\ell_{j+k}=\ell_j+\ell_k\), so \(\ell_j=j\ell_1\).
The exponent has the two equivalent formulas
\[
 \gamma=-\frac{\ell_1}{\log 2}
        =-\lim_{m\to\infty}\frac{\log f(2^m)}{m\log 2}.
\]
Indeed, \(\lvert u_m-m\ell_1\rvert\le E\) gives the limit after division
by \(m\log 2\). The same bound gives \(f(2^j)\asymp2^{-j\gamma}\).
For \(2^j\le n<2^{j+1}\), monotonicity bounds \(f(n)\) between
\(f(2^{j+1})\) and \(f(2^j)\), both comparable to \(n^{-\gamma}\).
The two weak bounds for \(f(n)\), after taking logarithms and dividing
by \(\log n\) for \(n>1\), imply \(q\le\gamma\le b\).

\subsubsection{Step 5. The power law at realized distances and inversion}

For \(0<r\le D_0\), choose \(n\ge1\) with
\(D_0/(n+1)<r\le D_0/n\). Monotonicity places \(\Psi(r)/\Psi(D_0)\)
between \(f(n+1)\) and \(f(n)\). Because \(n+1\le 2n\), both endpoints
are comparable to \((r/D_0)^\gamma\). Thus
\[
 \Psi(r)\asymp\Psi(D_0)(r/D_0)^\gamma .
\]
For an arbitrary realized distance \(D>0\), choose an integer \(n\) satisfying
the range in \eqref{eq:bc-separate} and \(n\ge D/D_0\).
The two estimates for \(\Psi(D/n)\) give
\[
 \Psi(D)n^{-\gamma}\asymp\Psi(D/n)
 \asymp\Psi(D_0)(D/(nD_0))^\gamma.
\]
Cancellation proves a uniform power comparison at all realized distances,
including in unbounded spaces. If \(d_*\) is unbounded, geodesic
subdivision realizes every \(D>0\). If \(d_*\) is bounded, properness
makes \(M\) compact in \(d_*\), so the diameter \(D_{\max}>0\) is attained.
Along a geodesic of that length every \(0<D\le D_{\max}\) is realized.
Define \(\Psi(r)=\Psi(D_{\max})(r/D_{\max})^\gamma\) for \(r>D_{\max}\)
if a full power comparison is wanted. This leaves the representation
on \(M\times M\) unchanged and gives a continuous weakly scaling
homeomorphism comparable to \(r^\gamma\) for all radii. This proves (ii).
For any other radial representation \(H\asymp\widetilde\Psi(\widetilde d)\)
as in Theorem~\ref{thm:geodesic-reconstruction}, the uniqueness up to bi-Lipschitz equivalence
proved in Lemma~\ref{lem:B-reverse} gives \(\widetilde d\asymp d_*\).
Thus \(\widetilde\Psi(\widetilde d(x,y))\asymp H(x,y)\asymp
\widetilde d(x,y)^\gamma\) for all distinct pairs.

To show that (ii) implies (iii), a chain between points at \(d_*\)-distance
\(D\) has some edge of length at least \(D/n\). The comparison with
\(d_*^\gamma\) gives the lower bottleneck estimate. The geodesic
subdivision into \(n\) edges of length \(D/n\) gives the upper estimate.
Replace \(D^\gamma\) by its comparable cost \(H\).

For (iii), choose \(c,C>0\) with \(c H n^{1-\gamma}\le n A_n^H
\le C H n^{1-\gamma}\). Every admissible integer is strictly larger than
\((cH/t)^{1/(\gamma-1)}\). Every integer strictly larger than
\((CH/t)^{1/(\gamma-1)}\) is admissible. Taking the least integer and
using \(N_H\ge1\) proves the asserted count for every \(t>0\), and hence (i).
If two exponents met (iii), fixing one positive cost and dividing the
estimates would bound \(n\) to their exponent difference from above
and below uniformly in \(n\), so the two exponents are equal.
Finally, fix \(s>0\). We can choose a pair of cost \(0<h<sT\) by
refining any positive-cost pair into a sufficiently long chain, then
choosing a positive edge of that chain. Given (i), comparison at
\(t=h/s\) identifies \(1+\varphi(s)\) up to fixed factors with
\(1+s^{1/(\gamma-1)}\).

If the equivalent conditions of Theorem~\ref{thm:power-law} hold for \(H=H_W\)
and \(\mathrm{HK}_W\) holds, the resulting power gives the following kernel bounds. For each \(C_0\ge1\), on the time range of
\(\mathrm{HK}_{W,C_0}\) with its almost-everywhere quantifier, put \(D=d_*(x,y)\). Then there exist
\(c_1,c_2,c_3,c_4>0\) with
\[
 \frac{c_1}{V_t(x)} e^{-c_2(D^\gamma/t)^{1/(\gamma-1)}}
 \le p_t(x,y)\le
 \frac{c_3}{V_t(x)} e^{-c_4(D^\gamma/t)^{1/(\gamma-1)}}.
\]
The additive \(1\) in the count is absorbed into the prefactors.
Combining \(\mathrm{HK}_W\) with the standing \(\mathrm{UR}_q\) and applying Theorem~\ref{thm:heat-characterization} gives \(\mathrm{UR}_2\), so (iii) forces \(\gamma\ge2\)
by comparing \(A_n^{H_W}(x,y)\gtrsim H_W(x,y)n^{-\gamma}\) with
\(A_n^{H_W}(x,y)\lesssim H_W(x,y)n^{-2}\) at a fixed positive cost.

\subsubsection{Critical refinement and polynomial chain exponents}

For the cost \(H\), let
\begin{align*}
 q_*(H)&=\sup\{a>1:\mathrm{UR}_a(H)\text{ holds}\},\\
 b_{\rm ch}(H)&=\inf\{\beta>0:\text{\eqref{eq:agg-general} holds with exponent \(\beta\) for some constant \(C_A\)}\}.
\end{align*}

\begin{proposition}[Attainment at the critical exponent]\label{prop:bc-critical}\label{prop:critical}
Under the hypotheses of Theorem~\ref{thm:power-law},
\[
 1<q_*(H)\le b_{\rm ch}(H)<\infty.
\]
The equivalent conditions of Theorem~\ref{thm:power-law} hold if and only if
\(q_*(H)=b_{\rm ch}(H)=\gamma\) and both bounds hold at \(\gamma\).
Here attainment means \(\mathrm{UR}_\gamma(H)\) and the polynomial chain
bound with exponent \(\gamma\) and a constant independent of the chain.
\end{proposition}

\begin{proof}
For each admissible refinement exponent \(a>1\) and each admissible
polynomial chain exponent \(\beta>0\), the definitions imply
\[
 C_A^{-1}H(x,y)n^{-\beta}\le A_n^H(x,y)\le C_aH(x,y)n^{-a}
 \qquad(x,y\in M,\ n\ge1).
\]
The lower bound follows by taking the infimum of the maximum edge cost
over chains with \(n\) edges. The upper bound follows from refining
\(A_1^H(x,y)=H(x,y)\). For a fixed distinct pair we can cancel its
positive cost and let \(n\to\infty\) in \(n^{a-\beta}\le C_AC_a\).
Thus \(a\le\beta\). Taking the supremum over \(a\) and the infimum over
\(\beta\) gives the asserted order. Both sets of exponents are nonempty
under the standing assumptions.

If the common exponent \(\gamma\) is attained in both bounds, the same
estimates give \(A_n^H(x,y)\asymp H(x,y)n^{-\gamma}\) uniformly in
\(x\ne y\) and \(n\ge1\). Conversely, suppose this two-sided bottleneck
estimate holds. It implies, for integers \(k,n\ge1\),
\[
 A_{kn}^H(x,y)\lesssim H(x,y)(kn)^{-\gamma}
               \lesssim k^{-\gamma}A_n^H(x,y).
\]
The lower bottleneck estimate gives \(H(x,y)\lesssim n^\gamma A_n^H(x,y)\).
Since each chain with \(n\) edges has maximum edge cost at least \(A_n^H(x,y)\),
the polynomial chain bound holds at \(\gamma\). We have obtained
\(q_*(H)\ge\gamma\) and \(b_{\rm ch}(H)\le\gamma\). The order of the two
indices gives equality, with both attained.
\end{proof}

\begin{proposition}[Critical indices of the recovered scale]\label{prop:bc-radial-critical}
Suppose the radial representation of Theorem~\ref{thm:geodesic-reconstruction} holds. Let
\(\mathcal D=\{d_*(x,y):x,y\in M,\ x\ne y\}\). For each \(a>1\),
\(\mathrm{UR}_a\) holds if and only if there is \(C>0\) such that
\[
 \frac{\Psi(r)}{\Psi(D)}\le C(r/D)^a
 \qquad(D\in\mathcal D,\ 0<r\le D).
\]
For each \(b_0>0\), the polynomial chain bound at \(b_0\) holds if and only if there
is \(c>0\) such that
\[
 \frac{\Psi(r)}{\Psi(D)}\ge c(r/D)^{b_0}
 \qquad(D\in\mathcal D,\ 0<r\le D).
\]
\end{proposition}

\begin{proof}
The exact bottleneck of \(\Psi(d_*)\) and its comparison with \(H\)
give \(A_n^H(x,y)\asymp\Psi(D/n)\) uniformly for \(D=d_*(x,y)>0\)
and all integers \(n\ge1\). If \(\mathrm{UR}_a\) holds, apply it with
the initial chain having one edge to get
\(\Psi(D/n)\lesssim n^{-a}\Psi(D)\). For \(0<r\le D\) choose
\(n=\lfloor D/r\rfloor\). Then \(r\le D/n\), \(n\ge D/(2r)\) and
the upper bound on \(\Psi(r)/\Psi(D)\) follows. Conversely, each
\(D/n\) is realized on a geodesic. Apply the displayed upper bound
with outer distance \(D/n\) and inner radius \(D/(kn)\). Comparison
with the two bottlenecks gives \(\mathrm{UR}_a\).
The polynomial chain bound is equivalent to
\(\Psi(D/n)\gtrsim n^{-b_0}\Psi(D)\) at every integer \(n\ge1\).
In this direction choose \(n=\lceil D/r\rceil\), so that
\(D/n\le r\) and \(n\le2D/r\), and use monotonicity of \(\Psi\).
The reverse implication follows by substituting \(r=D/n\).

\end{proof}

\begin{remark}
For a fixed reference pair of cost \(h_0>0\) and any observation window
\(T_{\rm obs}\in(0,\infty]\), the power case gives
\[
 \gamma=1-\lim_{n\to\infty}\frac{\log B_n^{\rm obs}(p_0)}{\log n},
 \qquad
 \frac{1}{\gamma-1}=\lim_{s\to\infty}\frac{\log N_H(h_0/s;p_0)}{\log s}.
\]
The slope of one pair is insufficient to decide whether a common profile
exists. For \(s>0\) take the infimum \(P_T^-(s)\) and supremum \(P_T^+(s)\) of
\(N_H(H(p)/s;p)\) over \(0<H(p)<sT\). The set is nonempty by refinement.
The profile holds on \((0,T)\) exactly when \(P_T^+(s)\le C P_T^-(s)\) for a
single \(C\) and all \(s>0\). Sufficiency follows by taking
\(1+\varphi=P_T^-\), and necessity follows by taking the two extrema in the
profile comparison.
\end{remark}

\subsubsection{Metric powers for the heat-kernel scale}

The change of metric from a scale function to a power of a metric is given
in \cite[Proposition~4.1 and (4.3)]{GHHlower} and
\cite[Proposition~5.7(a)]{BM}, using the chain construction of
\cite[Proposition~14.5]{Heinonen}. For the scale \(W\), the following
proposition determines the infimum of the admissible powers.

\begin{proposition}\label{prop:power-clock-metric}\label{prop:bc-metric-powers}
Let \(W\) satisfy the scale hypotheses of Section~\ref{sec:prelim}, and put
\[
 b_{\mathrm{met}}(W)=\inf\{\beta>0:W(x,d(x,y))\asymp\rho(x,y)^\beta
       \text{ uniformly for }x,y\in M\text{ for some metric }\rho\}.
\]
Then \(b_{\mathrm{met}}(W)=b_{\rm ch}(H_W)\). If \(d\) is proper and \(H_W\) satisfies the
standing assumptions of Theorem~\ref{thm:power-law}, its rigidity criterion is
also equivalent to \(q_*(H_W)=b_{\mathrm{met}}(W)=\gamma\) with both
extrema attained. In the rigidity case the metric realizing the
infimum may be taken to be the proper geodesic metric \(d_*\).
Any metric in the defining set induces the \(d\)-topology and is proper if
\(d\) is proper.
\end{proposition}

\begin{proof}
By \eqref{eq:HW-point},
\[
 W(x,d(x,y))\le H_W(x,y)\le (1+C_W)W(x,d(x,y))\qquad(x,y\in M).
\]
If \(H_W\asymp\rho^\beta\), the triangle inequality along a chain with
\(n\) edges bounds its endpoint distance by \(n\) times the largest edge
distance. Taking powers gives the polynomial chain bound at \(\beta\).
Hence \(b_{\rm ch}(H_W)\le b_{\mathrm{met}}(W)\).
For each \(x\) and any sequence \((y_j)\),
\(\rho(x,y_j)\to0\) is equivalent to \(W(x,d(x,y_j))\to0\), hence to
\(d(x,y_j)\to0\). A closed \(\rho\)-ball of finite radius \(r\) about \(x\)
is then \(d\)-closed and contained in a closed \(d\)-ball of radius
\(W^{-1}(x,Cr^\beta)\) for a comparison constant \(C\). It is compact
when \(d\) is proper.

For the reverse inequality, fix an admissible polynomial chain exponent
\(b>0\) with constant \(C_A\) and fix \(\beta>b\). Choose an integer \(m\ge2\)
with \(C_A(2m)^b m^{-\beta}\le1\), and let \(L=C_A(2m)^b\).
For a chain \(z_0,\dots,z_n\), write \(\ell_i=H_W(z_{i-1},z_i)^{1/\beta}\)
and \(S=\sum_i\ell_i\). We claim that \(H_W(z_0,z_n)\le LS^\beta\).
Omit zero edges and argue by induction on \(n\), the cases \(n\le1\) being
immediate. Divide the interval of cumulative lengths \([0,S]\) into
\(m\) equal bins. Isolate each edge that crosses a division point in its
interior. There are at most \(m-1\) such edges. Group the other edges
into consecutive blocks in a common bin, at most one block per bin.
A block has total length at most \(S/m<S\), so its endpoint cost is at
most \(L(S/m)^\beta\) by induction. Each isolated edge has cost at most
\(S^\beta\). Applying the polynomial chain bound to the at most \(2m-1\)
pieces yields \(H_W(z_0,z_n)\le L\max\{L(S/m)^\beta,S^\beta\}=LS^\beta\).
Consequently the infimum of \(\sum_i\ell_i\) over chains between two points
lies between \(L^{-1/\beta}H_W^{1/\beta}\) and \(H_W^{1/\beta}\), the upper
bound coming from the single edge. Symmetry follows by reversing the
chain, and the triangle inequality follows by concatenation. This
infimum defines a metric with the desired comparison. Letting
\(\beta\downarrow b\) and taking the infimum over \(b\) proves the equality.

If the two extrema are attained at a common \(\gamma\), the metric
triangle inequality gives the polynomial chain bound at \(\gamma\).
Proposition~\ref{prop:bc-critical} then gives rigidity. In the other
direction, rigidity supplies \(\mathrm{UR}_\gamma(H_W)\) and
\(H_W\asymp d_*^\gamma\), and Proposition~\ref{prop:bc-critical} identifies
both critical exponents with \(\gamma\).
\end{proof}

\section{Examples}\label{sec:examples}

\subsection{A logarithmic scale in Murugan's Laakso-type model}
\label{subsec:log-tree}

We use the Laakso-type diffusion constructed by Murugan from copies of a metric tree. His construction of the space and Dirichlet form is given in \cite[Sections~3.4 and~4.2]{MuruganLog}, and the full heat kernel bounds are proved in \cite[Theorem~5.4]{MuruganLog}. We specialize his existence theorem to the volume profile \(V_0(r)=r^3\) and the logarithmically corrected scale below. Logarithmically corrected rates are treated in general in \cite[Remark~2.4]{MuruganLog}. For this specialization we compute the exact chain count and examine which critical exponents are attained.

Let
\[
 L(s)=2+\log^+(1/s),\qquad h(s)=s^3/L(s)\quad(s>0),\qquad h(0)=0 .
\]
For \(\lambda\ge1\) and \(s>0\),
\(L(\lambda s)\le L(s)\le L(\lambda s)+\log\lambda\).
It follows that
\begin{equation}\label{eq:ex-log-ratios}
 \lambda^3\le h(\lambda s)/h(s)
 \le \lambda^3(1+\tfrac12\log\lambda)
 \le C_\epsilon\lambda^{3+\epsilon}\qquad(\epsilon>0).
\end{equation}
Here one may take \(C_\epsilon=1+1/(2e\epsilon)\), since
\(\sup_{\lambda\ge1}\lambda^{-\epsilon}\log\lambda=1/(e\epsilon)\).
Also \(\lambda^3(1+\tfrac12\log\lambda)\le\lambda^4\).

The geometric calculation below works on any nontrivial proper geodesic
space with cost \(h(D(x,y))\). To realize the scale by an unbounded strongly local
diffusion, apply \cite[Theorem~2.7]{MuruganLog} to \(V_0\) and \(h\). The required bounds hold
because \(\lambda^2\le h(\lambda s)/h(s)\le\lambda^4\) and
\((\lambda s)V_0(\lambda s)/(sV_0(s))=\lambda^4\).
The resulting Laakso-type construction uses trees and comes with a
regular strongly local symmetric Dirichlet form, a continuous kernel
satisfying full radial bounds, and ball volumes comparable to \(s^3\)
for all radii. Its metric is complete and quasiconvex by
\cite[Proposition~3.18(a),(c)]{MuruganLog}. The uniform ball estimates give
metric doubling by packing, and completeness makes closed balls compact.
The length metric \(D\) is proper geodesic and is bi-Lipschitz equivalent
to that metric by \cite[Proposition~A.1]{KM20}. The form and measure are
unchanged by this replacement. We use \(d=D\), \(\bar R=\infty\) and
\(W(x,r)=h(r)/2\), so \(H_W(x,y)=h(D(x,y))\).

Write \(G(s)=h(s)/s=s^2/L(s)\) for \(s>0\) and \(G(0)=0\).
Both \(G\) and \(h\) are increasing homeomorphisms, and \(G\) has
weak lower exponent \(2\) by \eqref{eq:ex-log-ratios}.
For \(\ell=D(x,y)>0\) and \(t>0\), put \(s_t=G^{-1}(t/\ell)\).
The positive part of \(\ell/s-t/h(s)\) vanishes for \(s\le s_t\)
and is bounded above by \(\ell/s_t\) at the other radii.
At \(s=2s_t\) it is at least \(\ell/(4s_t)\), since
\(G(2s_t)\ge 2G(s_t)\). Thus the exponent in the radial bounds of \cite[Definition~2.3]{MuruganLog}
is comparable to \(\ell/G^{-1}(t/\ell)\). Fixed dilations of \(\ell\)
or \(t\) are absorbed by the weak scaling of \(G^{-1}\), including the
bi-Lipschitz change of metric. The volume prefactor
\((h^{-1}(t))^{-3}\) is comparable to \(V(x,W^{-1}(x,t))^{-1}\).
Meanwhile geodesic subdivision gives, for \(n\ge1\),
\[
 A_n^{H_W}=h(\ell/n),\qquad n A_n^{H_W}=\ell G(\ell/n),\qquad
 N_{H_W}(t)=1+\left\lfloor\frac{\ell}{G^{-1}(t/\ell)}\right\rfloor.
\]
At equal endpoints \(N_{H_W}=1\). Hence the full kernel bounds are
matching bounds for every \(t>0\), and \(\mathrm{UR}_3\) holds with
constant one by \eqref{eq:ex-log-ratios}. The positive-time kernel of
\cite[Remark~5.5(b)]{MuruganLog} has a continuous Markovian version.
The radial comparands with volume \((h^{-1}(t))^3\) are continuous and
full support extends the bounds to every pair. For a fixed time,
the estimate gives an integrable and square-integrable majorant for
rows with centers in any fixed ball: at large \(\ell\),
\(G^{-1}(t/\ell)\le1\), and the bound is exponential in \(\ell\) against
polynomial volume growth. Dominated convergence therefore gives the
required continuity of \(P_tf\) for \(f\in L^2\), and \(F_k=M\) is a
regular nest.

Volume doubling follows from \(V(x,r)\asymp r^3\) for \(r>0\).
Theorem~\ref{thm:heat-characterization} therefore gives the diagonal, near-diagonal and
survival conditions. Proposition~\ref{prop:mean-lifetime} identifies
\(W(x,r)\) with the mean lifetime in \(B(x,r)\), uniformly for
\(r>0\) and almost every starting point in the quarter ball.

The radial representation in Theorem~\ref{thm:geodesic-reconstruction} has \(\Psi=h\) and
\[
 F(s)=\int_0^s\frac{u}{L(u)}\,du\asymp\frac{s^2}{L(s)}
 \qquad(s>0).
\]
For the upper bound use \(L(u)\ge L(s)\) on \((0,s)\). For the lower bound
integrate over \([s/2,s]\), using \(L(s/2)\le L(s)+\log 2\).
The count formula verifies the equal-time test for all \(t>0\), since
comparable \(h(\ell)\) implies comparable \(\ell\) and \(G^{-1}\) has
positive weak scaling. At any fixed \(\ell>0\),
\[
 n^3 A_n^{H_W}=\ell^3/L(\ell/n)\longrightarrow0,\qquad
 n^{3+\epsilon}A_n^{H_W}\longrightarrow\infty
 \quad(\epsilon>0).
\]
Thus \(q_*(H_W)=3\), realized by \(\mathrm{UR}_3\).
The first limit excludes the polynomial chain bound at \(b=3\)
and hence at every \(b<3\). Conversely \eqref{eq:ex-log-ratios}
gives \(h(\ell)\le C_{b-3}n^b h(\ell/n)\) for every \(b>3\), so
\(b_{\rm ch}(H_W)=3\) with no bound at the endpoint.
Proposition~\ref{prop:power-clock-metric} gives \(b_{\mathrm{met}}(W)=3\).
A metric representation at this value would give the polynomial chain
bound there by the triangle inequality, so this infimum is not attained.

The failure of a common profile can also be checked directly. Fix
\(0<\ell_0\le1\) realized by a pair of endpoints and write \(L_0=L(\ell_0)\).
For a pair of distance \(\ell\le1\), at time \(t=h(\ell)/\sigma\) the
budget condition is
\[
 n^2\left(1+\frac{\log n}{L(\ell)}\right)>\sigma .
\]
At \(\ell=\ell_0\), for \(\sigma\) large the least such integer has order
\(\sqrt{\sigma/(1+\log\sigma)}\). For the lower bound consider
\(n\) less than a sufficiently small fixed multiple of this expression,
so \(\log n\le\log\sigma\). For the upper bound take a sufficiently
large fixed multiple, yielding \(\log n\ge(\log\sigma)/4\) for large
\(\sigma\). Both multiples can depend on \(L_0\).
In contrast, for \(\ell=\ell_0 e^{-\sigma}\), realized by geodesic
subdivision, \(L(\ell)=L_0+\sigma\); the least integer has order
\(\sqrt\sigma\), because the factor in parentheses is between \(1\)
and \(2\) for \(1\le n\le\sqrt\sigma\).
Both times tend to zero and \(H_W/t=\sigma\) in both cases.
The counts have an unbounded ratio. Thus the profile in
Theorem~\ref{thm:power-law} fails on every window \(0<t<T\), \(T>0\).
This example shows why equality of the critical exponents alone
does not suffice.

\subsection{A triadic interval with a position-dependent scale}
\label{subsec:triadic-rigidity}

The speed measure in this example is the rescaled double convolution of the standard middle-thirds Cantor measure studied by Fan, Lau and Ngai \cite[Proposition~3.1 and (3.3)]{FLN2000}. Fujita studied the corresponding class of generalized diffusions with self-similar speed measures \cite[Theorems~4.3 and~4.5]{Fujita1990}. The reflecting time change used here is the one-dimensional instance of Kigami's cube model \cite[Example~3.4.7]{KigamiVD}. The heat kernel estimates of Gu, Lau, Qiu and Ruan also apply after identifying their cell-chain metric \cite[Theorems~1.6 and~1.8]{GLQR}.

Let \(M=[0,1]\) with its Euclidean metric. Write \(\kappa\) for the standard Cantor probability measure and \(T(u)=u/2\). Take \(\mu=T_\#(\kappa*\kappa)\). This rescaling gives \(S_i(x)=(x+i)/3\), \(i=0,1,2\), with weights
\[
 p_0=p_2=\tfrac14,\qquad p_1=\tfrac12.
\]
It is nonatomic and has full support, since the weight of any level-\(n\)
interval is positive and at most \(2^{-n}\). The form and the scale are
\begin{equation}\label{eq:triadic-form-clock}
 \begin{aligned}
 \mathcal F&=H^1([0,1]),&
 \mathcal E(u,v)&=\int_0^1u'(z)v'(z)\,dz,\\
 W(x,r)&=rV(x,r),&
 V(x,r)&=\mu(B(x,r)).
 \end{aligned}
\end{equation}
The form is on \(L^2(M,\mu)\). We identify each element of \(H^1([0,1])\)
with its absolutely continuous representative, and use reflecting
endpoints. The structural radius is \(\bar R=1\).

\paragraph{Volumes and the geodesic coordinate.}
For a word \(w\in\{0,1,2\}^n\), write \(I_w=S_{w_1}\circ\cdots\circ
S_{w_n}([0,1])\). Two adjacent level-\(n\) intervals have addresses of
the form \(v\,i\,2\cdots2\) and \(v\,(i+1)\,0\cdots0\), where \(i=0\)
or \(1\). Nonatomicity removes any overlap at endpoints from their
masses. Since \(p_0=p_2\), the ratio of the two masses is
\(p_i/p_{i+1}\in[1/2,2]\). For \(0<r\le1\), choose \(n\ge1\) such that
\[
 \ell=3^{-n}\le r/3<3\ell .
\]
The relative ball \(B(x,r)\) contains a level-\(n\) interval up to
endpoints, since its length is at least \(r\ge3\ell\).
The ball \(B(x,2r)\) meets at most \(40\) consecutive level-\(n\)
intervals, since its length is at most \(4r\) and \(r/\ell<9\).
Their masses are all bounded by \(2^{40}\) times the mass of the
included interval. This proves \(\mathrm{VD}\) for \(r\le1\). For
\(r\ge1\), the volume is one. Write \(C_V\) for a resulting doubling
constant. For fixed \(x\), nonatomicity implies continuity of \(V(x,r)\)
in \(r\), and \(rV(x,r)\) is a strictly increasing homeomorphism of
\([0,\infty)\) onto itself. In fact \(V\) is also continuous in the
center because the measure of the two moving endpoints tends to zero.
If \(0<r\le R\) and \(|x-y|\le R\), ball inclusion gives
\(V(y,r)\le C_VV(x,R)\) and \(V(x,R)\le V(y,2R)\).
Iterating doubling in the second inequality gives
\[
 V(x,R)\le C_V^2(R/r)^{\log_2 C_V}V(y,r).
\]
Thus \eqref{eq:W} holds at all positive radii with
\(C_W=C_V^2\), \(\beta_1=1\), and \(\beta_2=1+\log_2 C_V\).

Let \(\theta\) be the unique solution in \((0,1/2)\) of
\begin{equation}\label{eq:triadic-gamma}
 2(1/12)^\theta+(1/6)^\theta=1,\qquad \gamma=\theta^{-1}.
\end{equation}
The left side is continuous and strictly decreasing, with value
\(3\) at zero and value strictly below \(1\) at \(1/2\) by
Cauchy--Schwarz, since \(\sum_i p_i/3=1/3\) and the weights are unequal.
In particular \(\gamma>2\). Define a second self-similar probability
measure \(\nu\) by the weights \(a_i=(p_i/3)^\theta\) on the same
maps. It too is nonatomic and has full support. Its distribution function
\(s(x)=\nu([0,x])\) is a homeomorphism of \([0,1]\) onto itself, so
\(d_*(x,y)=|s(x)-s(y)|\) is proper geodesic and compatible with \(d\).
On every triadic interval the exact relation is
\begin{equation}\label{eq:triadic-cell}
 \nu(I_w)^\gamma
 =\prod_{j=1}^n(p_{w_j}/3)
 =|I_w|\mu(I_w).
\end{equation}
Adjacent level-\(n\) intervals have uniformly comparable \(\nu\)-masses
by the same address computation, since \(a_0=a_2\).

For \(x<y\), put \(r=y-x\) and choose \(\ell\) as above. A level-\(n\)
interval \(Q\) contained in \([x,y]\) up to endpoints suffices to estimate
both measures. Indeed, \(B(x,r)\), \(B(y,r)\), and \([x,y]\) are each
contained in a fixed block of at most \(30\) consecutive level-\(n\)
intervals surrounding \(Q\), and each contains \(Q\) up to endpoints.
Their \(\mu\)-masses are comparable to \(\mu(Q)\), and the
\(\nu\)-mass of \([x,y]\) is comparable to \(\nu(Q)\). Using
\(\ell\le r\le9\ell\) and \eqref{eq:triadic-cell}, we obtain
\begin{equation}\label{eq:triadic-cost}
 W(x,r)\asymp W(y,r)\asymp r\mu(Q)
       \asymp\nu(Q)^\gamma\asymp d_*(x,y)^\gamma .
\end{equation}
Thus \(H_W(x,y)\asymp d_*(x,y)^\gamma\) uniformly also near the
endpoints. This representation has \(\Psi(u)=u^\gamma\) and
\(F(u)=u^{\gamma-1}/(\gamma-1)\). In the recovered coordinate the
model cost \(J=d_*^\gamma\) has \(A_n^J=d_*^\gamma n^{-\gamma}\)
by subdivision. Comparing \(H_W\) and \(J\) gives
\(A_n^{H_W}\asymp H_W n^{-\gamma}\) for every \(n\ge1\). Thus
\(\mathrm{UR}_\gamma\) holds and the count has the single-ratio profile
\(1+(H_W/t)^{1/(\gamma-1)}\) for all \(t>0\).
To identify the endpoints, fix any distinct pair. The estimate for
\(A_n^{H_W}\) then rules out \(\mathrm{UR}_q\) when \(q>\gamma\).
The same estimate gives the polynomial chain bound at \(\gamma\),
and excludes every exponent \(b<\gamma\) by applying that bound
to a chain approaching \(A_n^{H_W}\) and letting \(n\to\infty\). It follows that
\(q_*(H_W)=b_{\rm ch}(H_W)=b_{\mathrm{met}}(W)=\gamma\), with all
three extrema attained, as in Theorem~\ref{thm:power-law} and
Proposition~\ref{prop:power-clock-metric}.
The original clock is position dependent even up to uniform comparison.
For \(r_n=3^{-n}\) one has \(W(0,r_n)=12^{-n}\), while the central
interval of length \(r_n\) has mass \(2^{-n}\) and the adjacent masses
are comparable. Hence \(W(1/2,r_n)\asymp6^{-n}\) and the ratio diverges.
The corresponding local dimensions of the speed measure at \(0\) and \(1/2\)
were computed by Hu and Lau \cite[Proposition~3.1 and Theorem~3.6]{HuLau2001}.

\paragraph{The form and the exit scale.}
For the measure above, the estimate
\[
 \|u\|_\infty\le\|u\|_{L^2(\mu)}+\|u'\|_{L^2(dx)}
\]
follows by bounding \(|u(x)-u(z)|\) by \(\|u'\|_{L^2(dx)}\) and
integrating in \(z\). Together with the Sobolev inequality on
\([0,1]\), it shows that the form norm is equivalent to the usual
\(H^1\) norm. Piecewise linear functions approximate continuous
functions uniformly. Thus the form is closed and regular. Normal
contractions decrease the energy, and the defining integral is
strongly local. Constants belong to the form domain and have zero
energy, giving a conservative semigroup. The displayed uniform
evaluation bound also gives positive \(1\)-capacity to each singleton.
Indeed \(u\ge1\) almost everywhere on an open neighborhood of a
point implies \(u\ge1\) at that point by continuity and full support,
and the evaluation bound gives \(\mathcal E(u,u)+\|u\|_2^2\ge1/2\).
Consequently the associated diffusion has no exceptional starting
points.

Fix \(x\in M\), \(0<r<1\) and \(B=B(x,r)\). If \(B=M\), survival is
one. Otherwise the open relative interval \(B\) has at least one
killed endpoint. Set \(a=\max\{0,x-r\}\) and \(b=\min\{1,x+r\}\).
An endpoint excluded from \(B\) is killed, including when \(x-r=0\)
or \(x+r=1\). An endpoint of \(M\) contained in \(B\) is reflecting.
The part Green kernels are
\begin{equation}\label{eq:triadic-green}
 g_B(z,w)=
 \begin{cases}
 \displaystyle\frac{(\min\{z,w\}-a)(b-\max\{z,w\})}{b-a},
                  &\text{both endpoints killed},\\[6pt]
 b-\max\{z,w\}, &\text{left endpoint reflecting},\\
 \min\{z,w\}-a, &\text{right endpoint reflecting}.
 \end{cases}
\end{equation}
For interior \(w\), the function \(g_B(\cdot,w)\) has zero value
at each killed endpoint, zero derivative at a reflecting endpoint,
and a downward derivative jump of one at \(w\).
Integration by parts against a function in the part domain gives
\(\mathcal E(g_B(\cdot,w),u)=u(w)\). A part-domain function vanishes at a
killed endpoint, so \(\|u\|_2^2\le(b-a)\mu(B)\mathcal E(u,u)\).
Consequently its Green operator is the time integral of the part
semigroup, and \(\mathbb E_z\tau_B=\int_Bg_B(z,w)\,d\mu(w)\), where
\(\tau_B\) is the exit time \cite[Sections~4.4 and~7.2]{FOT}. This identity follows first in \(L^2\)
from the part generator inverse and then in the quasi-continuous
versions. There is no nonempty exceptional set by the capacity bound.

The kernels in \eqref{eq:triadic-green} are bounded above by
\(b-a\le2r\). If \(z,w\in B(x,r/4)\), their distances to every
killed endpoint are at least \(3r/4\). Thus \(g_B(z,w)\ge9r/32\)
in all cases. Doubling yields
\begin{equation}\label{eq:triadic-exit}
 \mathbb E_z\tau_B\le2W(x,r)\quad(z\in B),\qquad
 \mathbb E_z\tau_B\ge c_*W(x,r)\quad(z\in B(x,r/4)),\qquad
 c_*=\frac{9}{32C_V^2}.
\end{equation}
In particular the clock is the mean exit scale whenever the ball has
a killed endpoint and the starting point is in its quarter ball.
In the range \(r<1/2\), every ball has such an endpoint.
For survival put \(u=G_B\mathbf1_B\). By the semigroup property
and the Green identity,
\[
 0\le u-P_s^Bu=\int_0^s P_v^B\mathbf1_B\,dv\le s .
\]
Also \(0\le u\le2W(x,r)\) and \(u\ge c_*W(x,r)\) in the quarter
ball. Positivity of \(P_s^B\) now gives
\[
 2W(x,r)P_s^B\mathbf1_B
 \ge P_s^Bu\ge u-s\ge \tfrac12 c_*W(x,r)
 \qquad(0<s\le \tfrac12 c_*W(x,r))
\]
there. Thus \(\mathrm S\) holds with \(\delta_S=c_*/2\),
\(\varepsilon_S=c_*/4\) for every \(0<r<1\), including \(B=M\).

\paragraph{On-diagonal and near-diagonal estimates.}
Write \(r_t(x)=W^{-1}(x,t)\), \(V_t(x)=V(x,r_t(x))\), and let \(P_t\)
be the form semigroup. The resistance inequality
\begin{equation}\label{eq:triadic-resistance}
 |u(x)-u(y)|^2\le |x-y|\mathcal E(u,u)
\end{equation}
follows by Cauchy--Schwarz on \([x,y]\). Averaging over the ball at \(x\)
and using \(|u(x)|^2\le2|u(z)|^2+2|u(x)-u(z)|^2\) gives
\[
 |u(x)|^2\le\frac{2}{V(x,r)}\|u\|_2^2+2 r\mathcal E(u,u).
\]
By spectral calculus
\(\mathcal E(P_{t/2}f,P_{t/2}f)\le(et)^{-1}\|f\|_2^2\).
Applying the last display with \(r=r_t(x)\), and using
\(r_t(x)V_t(x)=t\), gives
\begin{equation}\label{eq:triadic-evaluation}
 |P_{t/2}f(x)|^2\le (2+2/e)V_t(x)^{-1}\|f\|_2^2
 \qquad(t>0).
\end{equation}
This also constructs a pointwise kernel. At each positive time \(a\)
let \(k_a(x,\cdot)\in L^2(\mu)\) be the Riesz representative of
\(f\mapsto P_af(x)\) evaluated in the continuous version.
By \eqref{eq:triadic-resistance} and the same energy bound,
\(\|k_a(x,\cdot)-k_a(y,\cdot)\|_2^2\le |x-y|/(2ea)\).
Put \(p_t(x,y)=\langle k_{t/2}(x,\cdot),k_{t/2}(y,\cdot)\rangle\).
By symmetry of \(P_{t/2}\), integration against \(f\) gives \(P_tf(x)\).
The kernel is nonnegative because evaluation of \(P_af\) preserves
nonnegativity for \(f\ge0\), including in its continuous version by
full support. Symmetry and semigroup identities extend from
almost-everywhere identities by continuity, and
\(k_{a+s}(x,\cdot)=P_sk_a(x,\cdot)\) gives continuity in positive time.
For each \(t>0\) this kernel is continuous in both spatial variables,
so \(F_k=M\) is a regular nest. Now
\(p_t(x,x)=\|k_{t/2}(x,\cdot)\|_2^2\) and
\eqref{eq:triadic-evaluation} give \(\mathrm{DUE}\).

For a uniform lower bound on this diagonal, first let
\(0<t<t_*:=2\delta_S\inf_x W(x,1/2)>0\) and set
\(r=W^{-1}(x,t/(2\delta_S))<1/2\). The survival estimate and domination
of the part semigroup yield \(P_{t/2}\mathbf1_{B(x,r)}(x)\ge\varepsilon_S\).
The same-center lower bound \(W(x,R)/W(x,r)\ge R/r\) gives
\(r/r_t(x)\le(2\delta_S)^{-1}\). Thus by doubling and the kernel
Cauchy--Schwarz inequality
\[
 p_t(x,x)\ge\frac{\varepsilon_S^2}{V(x,r)}
                   \gtrsim \frac1{V_t(x)}.
\]
The kernel has mass one for every \(x\), because the continuous
representative of \(P_t\mathbf1_M\) is one almost everywhere and
\(\mu\) has full support. Thus \(p_t(x,x)\ge1\) by Cauchy--Schwarz
when \(t\ge t_*\), since \(\mu(M)=1\). Also \(r_t(x)\ge t\) since \(W(x,r)\le r\), giving
\(\inf_{t\ge t_*,x}V_t(x)>0\) by compactness and full support.
This proves a bound \(p_t(x,x)\ge c/V_t(x)\) for all \(t>0\).
Finally, \(p_t(x,\cdot)=P_{t/2}k_{t/2}(x,\cdot)\), so
\[
 \mathcal E(p_t(x,\cdot),p_t(x,\cdot))
 \le(et)^{-1}p_t(x,x)
 \le\frac{C}{tV_t(x)}
\]
by \(\mathrm{DUE}\). By \eqref{eq:triadic-resistance}, for
\(|x-y|\le\eta r_t(x)\) the difference
\(|p_t(x,x)-p_t(x,y)|\) is at most \(\sqrt{C\eta}/V_t(x)\).
Taking \(\eta=\min\{1/2,c^2/(4C)\}\) gives \(\mathrm{NLE}\).
Both estimates hold in each required structural time window.

Theorem~\ref{thm:heat-characterization} now gives the matching heat kernel bounds for
\eqref{eq:triadic-form-clock}. The profile above transforms their
exponential factor to
\(\exp[-c(d_*(x,y)^\gamma/t)^{1/(\gamma-1)}]\), where the two
bounds allow different positive constants. In \eqref{eq:triadic-cost},
\(W(x,d(x,y))\asymp d_*(x,y)^\gamma\) also gives
\[
 B_d(x,r_{c_1t}(x))\subset B_{d_*}(x,t^{1/\gamma})
                         \subset B_d(x,r_{C_1t}(x))
\]
for fixed \(0<c_1\le1\le C_1\). The same-center scaling properties and
doubling compare the volumes of these two \(d\)-balls to \(V_t(x)\).
The prefactor is therefore comparable to
\(\mu(B_{d_*}(x,t^{1/\gamma}))^{-1}\). In this example \(W(x,1)=1\);
the structural time range is \(0<t<C_0\) for each \(C_0\ge1\).

For fixed \(t>0\), this volume factor is continuous in \(x\), since in the \(s\)-coordinate its denominator is the mass of a relative interval under the nonatomic measure \(s_\#\mu\). The exponential bounds in \(d_*\), together with continuity of the heat kernel and full support, therefore extend from almost all pairs to every \(x,y\in[0,1]\).

\paragraph{Relation to the self-similar diffusion literature.}
For these parameters, Fujita's fixed-pair logarithmic asymptotics apply to \(0<x<y<1\), with the reflecting boundary conditions chosen above \cite[Theorems~4.3 and~4.5]{Fujita1990}. His time exponent is \(\sigma=1/(\gamma-1)\), and the companion measure in his asymptotic formula has weights
\((p_i/3)^{\sigma/(1+\sigma)}=a_i\). The nonlattice hypothesis of his Theorem~4.5 holds in this example: a rational ratio of \(\log(1/12)\) and \(\log(1/6)\) would give \(12^m=6^n\) for positive integers \(m,n\), incompatible with the prime exponents of \(2\) and \(3\). Thus his formula identifies the same off-diagonal spatial factor \(\nu([x,y])^{1+\sigma}=d_*(x,y)^{\gamma/(\gamma-1)}\) for fixed interior pairs, with a slowly varying normalization. The estimates above keep the volume factor and hold uniformly over the two endpoints, including on the diagonal.

The uniform two-sided estimate also follows from the earlier metric constructions.
In Kigami's p.c.f.\ formulation of the one-dimensional model \cite[Example~3.4.7]{KigamiVD}, the resistance factors of the interval form are \(r_i=1/3\), and the gauge of a cell \(I_w\) is \(\sqrt{|I_w|\mu(I_w)}\) \cite[Theorem~3.2.3 and Section~3.3]{KigamiVD}. By \eqref{eq:triadic-cell} this equals \(\nu(I_w)^{\gamma/2}\). At gauge threshold \(v\in(0,1)\) the stopping cells have lengths in the \(s(x)=\nu([0,x])\) coordinate between \(a_{\min}v^{2/\gamma}\) and \(v^{2/\gamma}\), where \(a_{\min}=\min_i a_i\). Unions of the stopping cells containing or adjacent to a point are therefore comparable to \(d_*\)-balls at radius \(v^{2/\gamma}\). Thus \(d_*^{\gamma/2}\) is an adapted quasidistance for the gauge. The volume doubling needed there follows from the ball comparisons above. The form assumptions are verified by \cite[Proposition~3.3.1]{KigamiVD}. Theorem~3.2.3 there gives the estimate for \(0<t\le1\), with its lower bound valid for every pair because the metric obtained by taking the power \(2/\gamma\) is \(d_*\). For \(t\ge1\), the bounds at time \(1\) bound \(p_1\) above and away from zero. The semigroup identity and conservation extend those constant bounds to all \(t\ge1\), when the volume factor has saturated and the exponential factor is bounded above and below.

The same identification can be made directly in the setting of Gu, Lau, Qiu and Ruan \cite[Definition~2.1 and Theorems~1.6 and~1.8]{GLQR}. The interval is a nested fractal in their sense: the level-one intervals have disjoint interiors, meet only at images of the two essential fixed points \(0,1\), and the reflection interchanges the outer cells. The measure is symmetric because \(p_0=p_2\). Their weights at \(\lambda=1/\gamma\) are exactly \(a_i\). Their cell-chain metric \(D_g\) then equals \(d_*\): the union of an intersecting chain of cells joining \(x<y\) contains \([x,y]\), so its total \(\nu\)-weight is at least \(\nu([x,y])\). Conversely consecutive level-\(n\) cells covering \([x,y]\) have total weight at most \(\nu([x,y])+2(\max_i a_i)^n\). It follows that \(D_g=d_*\) satisfies the metric chain condition, and their boundary-weight theorem gives the uniform two-sided estimate at this very exponent.

The role of the example here is to compute \(A_n^{H_W}\) up to uniform factors and to identify the attained refinement and metric exponents for the time scale written in the original Euclidean distance. The proof above obtains the analytic hypotheses directly from the interval form.

\subsection{The product of an interval and the Sierpi\'nski gasket}
\label{sec:interval-gasket}

The two factors in this product are classical diffusions. For the reflecting interval we use the folding construction of the Neumann heat kernel \cite[Section~2.5]{GallavottiMcKean}. On the gasket, the standard Brownian motion goes back to Goldstein and Kusuoka \cite{Goldstein1987,Kusuoka1987}. Barlow and Perkins proved its sub-Gaussian bounds on the infinite gasket \cite[Theorem~1.5]{BP}. The compact version is stated in \cite[Theorem~2.23(g)]{Barlow98}. Herrmann studies the interval--gasket cylinder with energy-dominant measures on the gasket, including the Kusuoka measure \cite[Section~5.4]{Herrmann2025}. For graph products with different walk dimensions, Feneuil uses the maximum of the powered coordinate distances \cite[Appendix~A, Definition~A.2 and Propositions~A.4 and~A.6]{Feneuil2016}. Telcs discusses the unequal diffusion exponents of independent Brownian motions on the line and on the gasket \cite[Section~2]{Telcs2006}. We take a reflecting interval and the uniform self-similar gasket measure. The metric below gives a common ball time scale. We compute the direction-dependent heat kernel rate and test the equal-time comparison in Theorem~\ref{thm:geodesic-reconstruction}.

Let \(K\) be the standard compact Sierpi\'nski gasket of Euclidean
side length one, and let \(d_K\) be its shortest-path metric.
Take the uniform self-similar probability measure \(\nu\) and the
standard reflecting form. More precisely, at level \(j\) take the vertex
set given by the three corners of each of the \(3^j\) level-\(j\) cells.
The energy is the limit of \((5/3)^j\) times the sum of squared differences
over the unordered sides of these cells. The form domain consists of
continuous functions of finite limiting energy, without a restriction
at the boundary corners. These are the regular strongly local resistance
and Dirichlet forms of the usual gasket Brownian motion
\cite{KajinoSG,KIGsurvey}. Constants have zero energy, so the form is
conservative.

Put \(\alpha=\log_2 3\) and \(\beta=\log_2 5\), and let
\(D_K=\operatorname{diam}(K,d_K)\). The shortest-path metric is
bi-Lipschitz equivalent to restricted Euclidean distance \cite[Lemmas~2.11--2.12]{Barlow98}. Its path
lengths agree with Euclidean path lengths, since each \(d_K\)-chord is
bounded below by the Euclidean chord and above by the Euclidean length
of the intervening path. It is a compact length metric, hence geodesic.
The volume satisfies \(\nu(B_{d_K}(x,r))\asymp r^\alpha\) for
\(0<r\le D_K\), and global doubling follows by saturation at larger
radii \cite[Lemma~2.1]{Barlow98}. The classical two-sided estimate for its continuous kernel is
\begin{equation}\label{eq:ex-sg-hk}
 \frac{c_1}{t^{\alpha/\beta}}
   e^{-c_2(d_K(x,y)^\beta/t)^{1/(\beta-1)}}
 \le p_t^K(x,y)\le
 \frac{c_3}{t^{\alpha/\beta}}
   e^{-c_4(d_K(x,y)^\beta/t)^{1/(\beta-1)}}
 \qquad(0<t\le1)
\end{equation}
for positive constants \(c_1,c_2,c_3,c_4\); see \cite[(1.1)]{KajinoSG}.
The pointwise kernel uses \(F_k=K\).

For the gasket component let \(W_K(x,r)=r^\beta/2\).
For a direct verification of survival, put \(p=\beta/(\beta-1)\).
The upper bound in \eqref{eq:ex-sg-hk} gives, for
\(0<r\le D_K\) and \(0<s\le\min\{1,(r/4)^\beta\}\), the uniform tail
\begin{equation}\label{eq:ex-sg-tail}
 \sup_w\mathbb P_w\{d_K(X_s,w)\ge r/4\}
 \le A\exp\!\left[-b(r/s^{1/\beta})^p\right]
\end{equation}
for constants \(A,b>0\). Indeed, integrate over the annuli with inner
radii \(2^j r/4\), \(j\ge0\), bound their volumes by a constant times
\((2^jr)^\alpha\), and sum
\(C\sum_{j\ge0}(2^jr/s^{1/\beta})^\alpha
\exp[-c(2^jr/s^{1/\beta})^p]\).
A fixed fraction of the exponential absorbs the polynomial factor and
another fraction makes the sum finite, uniformly for \(r/s^{1/\beta}\ge4\).
Fix
\[
 \delta_K=\min\left\{
 \tfrac12,\ D_K^{-\beta},\ 4^{-\beta},
 \left(\frac b{\max\{1,\log(8A)\}}\right)^{\beta-1}\right\}>0 .
\]
Then \eqref{eq:ex-sg-tail} is at most \(1/8\) for every
\(0<s\le t\le\delta_K r^\beta\). Starting at \(z\in B_{d_K}(x,r/4)\),
let \(\tau\) be the first exit from \(B_{d_K}(x,r)\).
At an exit before time \(t\), continuity gives
\(d_K(X_\tau,z)\ge3r/4\). By the strong Markov property and
\eqref{eq:ex-sg-tail}, with conditional probability at least \(7/8\)
the remaining displacement is less than \(r/4\). Consequently
\(\mathbb P_z(\tau\le t)\le
(8/7)\mathbb P_z(d_K(X_t,z)\ge r/2)\le1/7\).
The part semigroup corresponds to killing at this exit. Taking
\(0<t\le\delta_K W_K(x,r)\) for \(0<r<D_K\) therefore verifies survival,
with \(6/7\) as a lower bound.

Let \(I=[0,1]\) carry Lebesgue measure and the reflecting form with
domain \(H^1(I)\) and energy \(\int_I |u'|^2\). Use \(K,d_K,\nu\) and
its reflecting form as above. Set \(t_0=\min\{1/4,D_K^\beta/4\}\).
On \(M=I\times K\) take product measure,
the product form, and
\[
 d\big((a,x),(b,y)\big)=\max\{|a-b|^{2/\beta},d_K(x,y)\},\qquad
 W(z,r)=r^\beta/2\quad(z\in M,\ r\ge0).
\]
The maximum is a metric because \(0<2/\beta<1\). It induces the compact
connected product topology, and
\(\bar R=\max\{1,D_K\}=D_K\), since two corner points of \(K\) have
distance one. The regular strongly local product form is obtained by
closing the sum of the two coordinate energies on the tensor core, each
energy integrated against the measure in the other variable
\cite[Section~3.1]{KimKusuoka2020}. On product functions the semigroup is
the tensor product of the two factor semigroups, giving the
conservative continuous pointwise kernel
\(p_t((a,x),(b,y))=p_t^I(a,b)p_t^K(x,y)\), with the regular nest \(F_k=M\).
The balls are products of a relative interval of radius \(r^{\beta/2}\)
and a gasket ball of radius \(r\). Each factor gives volume doubling and
\[
 V((a,x),W^{-1}((a,x),t))\asymp t^{1/2+\alpha/\beta}
 \qquad(0<t<t_0),
\]
including interval centers at \(0\) and \(1\). In fact an interval of
radius \(\sqrt{2t}\le1\) cut by \(I\) has length between
\(\sqrt{2t}\) and \(2\sqrt{2t}\).

For \(z=(a,x)\) and \(w=(b,y)\) put \(U=|a-b|^2\) and
\(V_0=d_K(x,y)^\beta\). The cost is \(H_W(z,w)=\max\{U,V_0\}\).
Apply the triangle inequality in each coordinate to get a lower bound
on the largest link of any \(n\)-link chain. Subdivide the interval and
gasket geodesics simultaneously to attain it. For \(n\ge1\) and \(t>0\)
this gives
\begin{align}
 A_n^{H_W}(z,w)&=\max\{U/n^2,V_0/n^\beta\},\notag\\
 N_{H_W}(t;z,w)&=1+\left\lfloor
     \max\{ U/t,(V_0/t)^{1/(\beta-1)}\}\right\rfloor .\label{eq:product-count}
\end{align}
In particular \(\mathrm{UR}_2\) holds with constant one.

The interval kernel is given by the method of images, with time doubled from the normalization in \cite[Section~2.5]{GallavottiMcKean}.
\[
 p_t^I(a,b)=\frac1{\sqrt{4\pi t}}
  \sum_{j\in\mathbb Z}
   \left(e^{-(a-b+2j)^2/(4t)}+e^{-(a+b+2j)^2/(4t)}\right).
\]
The first \(j=0\) term gives the lower bound. Each image displacement
has absolute value at least \(|a-b|\), and both have absolute value at
least \((2|j|-2)_+\). Extracting \(e^{-|a-b|^2/(8t)}\) therefore gives
an upper bound with a uniformly convergent Gaussian series for
\(0<t\le1\). Define the rate
\begin{equation}\label{eq:product-lambda}
 \Lambda(t;z,w)=\max\{U/t,(V_0/t)^{1/(\beta-1)}\}.
\end{equation}
Multiplying the factor estimates gives the rate
\(U/t+(V_0/t)^{1/(\beta-1)}\), which is between \(\Lambda\) and \(2\Lambda\).
This is the product mechanism in \cite[Remark~3.43 and (3.48)]{Barlow98}.
For \(0<t<t_0\) the product volume factor is comparable to \(V_t(z)^{-1}\).
Consequently there are positive constants \(c_1,c_2,c_3,c_4\) such that
\begin{equation}\label{eq:product-sharp}
 c_1 e^{-c_2\Lambda(t;z,w)}
   \le V_t(z)\,p_t(z,w)
   \le c_3 e^{-c_4\Lambda(t;z,w)}
 \qquad (z,w\in M,\ t>0).
\end{equation}
For \(t\ge t_0\), this follows because the two factor estimates at
\(t_0<1\) bound \(p_{t_0}\) above and away from zero. The semigroup identity
and conservation propagate these bounds. Also \(V_t(z)\ge V_{t_0/2}(z)\)
has a uniform positive lower bound, \(V_t(z)\le1\), and \(\Lambda\) is
uniformly bounded on this time range.
Equivalently the prefactor \(V_t(z)^{-1}\) in the kernel bounds is comparable
to \((1\wedge t)^{-(1/2+\alpha/\beta)}\).
Formula~\eqref{eq:product-count} gives
\(N_{H_W}(t;z,w)=1+\lfloor\Lambda(t;z,w)\rfloor\), so
\eqref{eq:product-sharp} yields \(\mathrm{HK}_W\) on each prescribed time
window. At coincident endpoints the count is one, giving the diagonal
upper estimate. If \(d(z,w)\le4^{-1/\beta}W^{-1}(z,t)\), then
\(H_W(z,w)\le t/2\) and a single link suffices, giving the near-diagonal
lower estimate.

For \(0<r<D_K\) an initial point in the quarter product ball has interval
displacement from the center less than
\(4^{-\beta/2}r^{\beta/2}\le r^{\beta/2}/4\) and is in the quarter gasket
ball. The reflecting interval process is obtained by folding a Brownian
path through the endpoints. The folding map is \(1\)-Lipschitz, so
leaving the interval factor requires a Brownian displacement at least
\(3r^{\beta/2}/4\) from the initial point. The free Brownian motion has variance \(2t\) in this normalization.
The maximal inequality bounds the exit probability by
\(2t/(3r^{\beta/2}/4)^2\), giving survival probability at least \(3/4\) for
\(0<t\le(9/64)W(z,r)\). The gasket component survives with probability
at least \(6/7\) for \(0<t\le\delta_K W(z,r)\), by the preceding proof.
The components are independent, and exit from the product ball is
the minimum of the two exit times. Thus their product gives a uniform
survival bound for \(0<t\le\min\{9/64,\delta_K\}W(z,r)\).
All conditions of Theorem~\ref{thm:heat-characterization} hold.

Fix \(0<h<\min\{1,D_K^\beta\}\). A pure interval displacement \(\sqrt h\)
and a pure gasket displacement \(h^{1/\beta}\) both have cost \(h\).
By \eqref{eq:product-count}, their short-time counts have respective
orders \(t^{-1}\) and \(t^{-1/(\beta-1)}\). Since \(\beta>2\), the ratio
diverges. Thus \(B_1(T,K_1)\) of Definition~\ref{def:count-comparison}
fails for every \(T>0\) and finite \(K_1\). By
Theorem~\ref{thm:geodesic-reconstruction}, the count admits no
representation of the form \eqref{eq:bc-rate} arising from a geodesic
radial representation of \(H_W\). The explicit rate in
\eqref{eq:product-sharp} retains the two coordinate displacements.

This dependence on the two coordinates persists in the almost-everywhere
formulation of the heat kernel bounds. Indeed, suppose a nonnegative
function \(G(h,t)\) gave uniform two-sided bounds of the form
\eqref{eq:product-sharp} with \(G(H_W(z,w),t)\) in place of \(\Lambda\)
for almost every pair at each fixed time in \(0<t<T\). Comparison of the
two bounds after taking logarithms yields
\(1+\Lambda(t;z,w)\asymp 1+G(H_W(z,w),t)\).
By Fubini's theorem take one gasket pair \((x,y)\) with
\(h=d_K(x,y)^\beta\in(0,\min\{1,D_K^\beta\})\) for which this comparison
holds for almost every interval pair at all rational times in the window.
Such gasket pairs form a set of positive measure by full support.
For every sufficiently small rational \(t\), the two sets of interval pairs
given by \(h/4<U<h/2\) and \(0<U<t(h/t)^{1/(\beta-1)}\) have positive
measure. On both sets \(H_W=h\), and the respective orders of \(\Lambda\)
are \(t^{-1}\) and \(t^{-1/(\beta-1)}\). This contradicts the uniform
comparison with \(1+G(h,t)\).

The space is compact and \(H_W=d^\beta\). The pure interval formula
excludes refinement exponents \(q>2\), so \(q_*(H_W)=2\) with attainment.
The pure gasket formula excludes \(H_W\lesssim n^b A_n^{H_W}\) when
\(b<\beta\), while \eqref{eq:product-count} gives the polynomial
chain bound at \(b=\beta\). Hence
\(b_{\rm ch}(H_W)=b_{\mathrm{met}}(W)=\beta\), both attained.
The different exponents also imply the failure of the profile
in Theorem~\ref{thm:power-law}.

\appendix
\section{Ranges of the estimates}\label{app:check}

Throughout Sections~\ref{sec:prelim}--\ref{sec:heat-proof}, \(\bar R=\operatorname{diam}M\) and \(\tau(x)=W(x,\bar R)\). The volume doubling inequality \eqref{eq:vd-def} holds at all finite radii. The survival estimate \eqref{eq:S-def} uses \(0<r<\bar R\) and \(0<s\le\delta_SW(x,r)\); \eqref{eq:DUE-def} and \eqref{eq:NLE-def} use \(0<t<C_0\tau(x)\); \eqref{eq:hk} uses \(0<t<C_0(\tau(x)\wedge\tau(y))\). For the fixed-threshold tail in Lemma~\ref{lem:fixed-tail}, the restriction \(0<u<U\) is on the edge threshold. The semigroup time \(v>0\) and the integer level \(m\ge1\) are arbitrary.

The geometric comparison in Definition~\ref{def:count-comparison} is initially made on \(0<t<T\). Theorem~\ref{thm:geodesic-reconstruction} extends it to all \(t>0\) through the geodesic representation. The exponent assertion in Theorem~\ref{thm:power-law} concerns distances realized in the reconstructed metric. On a bounded space a power continuation beyond its diameter can be chosen as in Section~\ref{sec:rigidity}.


\begin{thebibliography}{99}
\bibitem{Baudoin}
F. Baudoin, \emph{Gradient structures on metric measure spaces: Sobolev spaces, heat kernels and examples}, Hexagon 2611.00669v2, 25 November 2026. \url{https://hexagonmath.org/2611.00669v2}.

\bibitem{Barlow98}
M. T. Barlow, Diffusions on fractals, in \emph{Lectures on Probability Theory and Statistics} (Saint-Flour, 1995), Lecture Notes in Math. 1690, Springer, 1998, 1--121. \url{https://doi.org/10.1007/BFb0092537}.

\bibitem{BB2}
M. T. Barlow and R. F. Bass,
Transition densities for Brownian motion on the Sierpi\'nski carpet,
\emph{Probability Theory and Related Fields} \textbf{91} (1992), 307--330.

\bibitem{BBI}
D. Burago, Y. Burago and S. Ivanov, \emph{A Course in Metric Geometry}, Graduate Studies in Mathematics 33, Amer. Math. Soc., Providence, RI, 2001. \url{https://doi.org/10.1090/gsm/033}.

\bibitem{BM}
M. T. Barlow and M. Murugan, Stability of the elliptic Harnack inequality, \emph{Ann. of Math.} (2) \textbf{187} (2018), 777--823.

\bibitem{BP}
M. T. Barlow and E. A. Perkins,
Brownian motion on the Sierpi\'nski gasket,
\emph{Probability Theory and Related Fields} \textbf{79} (1988), 543--623.

\bibitem{ChangLiu}
D. Chang and G. Liu, \emph{Inhomogeneous scaling function and heat kernel estimates on fractals satisfying some resistance conditions}, arXiv:2604.03915, 2026.

\bibitem{ChenYu2026}
A. Chen and Z. Yu, Spectral bounds and heat kernel upper estimates for Dirichlet forms, \emph{Math. Nachr.} \textbf{299} (2026), 2566--2589. \url{https://doi.org/10.1002/mana.70207}.

\bibitem{Feneuil2016}
J. Feneuil, \emph{Boundedness of Riesz transform on $H^1$ under sub-Gaussian estimates}, arXiv:1505.07001v2, 2016. \url{https://arxiv.org/pdf/1505.07001v2}.

\bibitem{FLN2000}
A.-H. Fan, K.-S. Lau and S.-M. Ngai, Iterated function systems with overlaps, \emph{Asian J. Math.} \textbf{4} (2000), 527--552. \url{https://doi.org/10.4310/AJM.2000.v4.n3.a3}.

\bibitem{FOT}
M. Fukushima, Y. Oshima and M. Takeda, \emph{Dirichlet Forms and Symmetric Markov Processes}, second revised and extended ed., De Gruyter Studies in Mathematics 19, De Gruyter, 2011.

\bibitem{Fujita1990}
T. Fujita, Some asymptotic estimates of transition probability densities for generalized diffusion processes with self-similar speed measures, \emph{Publ. Res. Inst. Math. Sci.} \textbf{26} (1990), no.~5, 819--840. \url{https://doi.org/10.2977/prims/1195170736}.

\bibitem{GallavottiMcKean}
G. Gallavotti and H. P. McKean, Boundary conditions for the heat equation in a several-dimensional region, \emph{Nagoya Math. J.} \textbf{47} (1972), 1--14. \url{https://doi.org/10.1017/S0027763000014872}.

\bibitem{GH08}
A. Grigor'yan and J. Hu, Off-diagonal upper estimates for the heat kernel of the Dirichlet forms on metric spaces, \emph{Invent. Math.} \textbf{174} (2008), 81--126.

\bibitem{GHHdue}
A. Grigor'yan, E. Hu and J. Hu, Parabolic mean value inequality and on-diagonal upper bound of the heat kernel on doubling spaces, \emph{Math. Ann.} \textbf{389} (2024), 2411--2467. \url{https://doi.org/10.1007/s00208-023-02699-3}.

\bibitem{GHHlower}
A. Grigor'yan, E. Hu and J. Hu, Off-diagonal lower estimates and H\"older regularity of the heat kernel, \emph{Asian J. Math.} \textbf{27} (2023), no.~5, 675--770. \url{https://doi.org/10.4310/ajm.2023.v27.n5.a3}.

\bibitem{GHHtail}
A. Grigor'yan, E. Hu and J. Hu, \emph{Tail estimates and off-diagonal upper bounds of the heat kernel}, author preprint, revision dated December 2025. \url{https://www.math.uni-bielefeld.de/~grigor/tp-ueq.pdf}.

\bibitem{GLQR}
Q. Gu, K.-S. Lau, H. Qiu and H.-J. Ruan, Geodesic metrics on fractals and applications to heat kernel estimates, \emph{Sci. China Math.} \textbf{66} (2023), 907--934. \url{https://doi.org/10.1007/s11425-021-1989-3}.

\bibitem{Goldstein1987}
S. Goldstein, Random walks and diffusions on fractals, in \emph{Percolation Theory and Ergodic Theory of Infinite Particle Systems}, H. Kesten (ed.), IMA Vol. Math. Appl. 8, Springer, 1987, 121--129. \url{https://doi.org/10.1007/978-1-4613-8734-3_8}.

\bibitem{GT}
A. Grigor'yan and A. Telcs, Two-sided estimates of heat kernels on metric measure spaces, \emph{Ann. Probab.} \textbf{40} (2012), 1212--1284.

\bibitem{HaKu99}
B. M. Hambly and T. Kumagai,
Transition density estimates for diffusion processes on post critically finite
self-similar fractals,
\emph{Proceedings of the London Mathematical Society} (3) \textbf{78} (1999),
431--458.

\bibitem{Heinonen}
J. Heinonen, \emph{Lectures on Analysis on Metric Spaces}, Universitext, Springer, New York, 2001.

\bibitem{Herrmann2025}
S. M. Herrmann, \emph{Diffusions on products of fractals and SDEs in coordinates}, doctoral dissertation, Bielefeld University, 2025. \url{https://pub.uni-bielefeld.de/record/3007417}.

\bibitem{HuLau2001}
T.-Y. Hu and K.-S. Lau, Multifractal structure of convolution of the Cantor measure, \emph{Adv. Appl. Math.} \textbf{27} (2001), 1--16. \url{https://doi.org/10.1006/aama.2000.0683}.

\bibitem{Hyers1941}
D. H. Hyers, On the stability of the linear functional equation, \emph{Proc. Natl. Acad. Sci. USA} \textbf{27} (1941), 222--224. \url{https://doi.org/10.1073/pnas.27.4.222}.

\bibitem{KajinoSG}
N. Kajino, On-diagonal oscillation of the heat kernels on post-critically finite self-similar fractals, \emph{Probab. Theory Related Fields} \textbf{156} (2013), 51--74.

\bibitem{Kechris}
A. S. Kechris, \emph{Classical Descriptive Set Theory}, Graduate Texts in Mathematics 156, Springer, New York, 1995. \url{https://doi.org/10.1007/978-1-4612-4190-4}.

\bibitem{KigamiVD}
J. Kigami, \emph{Volume doubling measures and heat kernel estimates on self-similar sets}, Mem. Amer. Math. Soc. \textbf{199} (2009), no.~932. \url{https://doi.org/10.1090/memo/0932}.

\bibitem{KIGsurvey}
J. Kigami, \emph{Resistance forms, quasisymmetric maps and heat kernel estimates}, Mem. Amer. Math. Soc. \textbf{216} (2012), no.~1015, vi+132.

\bibitem{KimKusuoka2020}
D. Kim and S. Kusuoka, Recurrence of direct products of diffusion processes in random media having zero potentials, \emph{Electron. J. Probab.} \textbf{25} (2020), no.~139. \url{https://doi.org/10.1214/20-EJP540}.

\bibitem{KM20}
N. Kajino and M. Murugan, On singularity of energy measures for symmetric diffusions with full off-diagonal heat kernel estimates, \emph{Ann. Probab.} \textbf{48} (2020), 2920--2951.

\bibitem{Kusuoka1987}
S. Kusuoka, A diffusion process on a fractal, in \emph{Probabilistic Methods in Mathematical Physics}, K. It\^o and N. Ikeda (eds.), Kinokuniya, Tokyo, 1987, 251--274.

\bibitem{LiYau}
P. Li and S.-T. Yau,
On the parabolic kernel of the Schr\"odinger operator,
\emph{Acta Mathematica} \textbf{156} (1986), 153--201.

\bibitem{LiuWeakChain}
G. Liu, Heat kernel estimates on local and non-local Dirichlet spaces satisfying a weak chain condition, \emph{J. Math. Anal. Appl.} \textbf{539} (2024), 128477. \url{https://doi.org/10.1016/j.jmaa.2024.128477}.

\bibitem{Murugan}
M. Murugan, On the length of chains in a metric space, \emph{J. Funct. Anal.} \textbf{279} (2020), no.~6, 108627. \url{https://doi.org/10.1016/j.jfa.2020.108627}.

\bibitem{MuruganLog}
M. Murugan, \emph{Diffusions and random walks with prescribed sub-Gaussian heat kernel estimates}, arXiv:2410.15611v3, 1 December 2025.

\bibitem{Telcs2006}
A. Telcs, Sub-Gaussian short time asymptotics for measure metric Dirichlet spaces, \emph{J. Theoret. Probab.} \textbf{19} (2006), 631--645. \url{https://doi.org/10.1007/s10959-006-0031-4}. See also arXiv:math/0608615.

\bibitem{Telcs2008}
A. Telcs, Random walk on graphs with regular resistance and volume growth, \emph{Ann. Inst. Henri Poincar\'e Probab. Stat.} \textbf{44} (2008), 143--169. \url{https://doi.org/10.1214/AIHP114}.

\end{thebibliography}
\end{document}